\documentclass[11pt]{article}

\usepackage{amsmath,amssymb,amsthm}

\usepackage[bookmarks=true,bookmarksnumbered=true,breaklinks=true,
 pdfstartview=FitH,colorlinks=true,linkcolor=blue,citecolor=red,
 urlcolor=blue]{hyperref}

\newtheorem{theorem}{Theorem}[section]
\newtheorem{definition}[theorem]{Definition}
\newtheorem{lemma}[theorem]{Lemma}
\newtheorem{corollary}[theorem]{Corollary}
\newtheorem{remark}[theorem]{Remark}
\newtheorem{proposition}[theorem]{Proposition}
\newtheorem{problem}[theorem]{Problem}

\numberwithin{equation}{section}

\def\LC{{\mathrm{LC}}_n}
\def\sphere{S^{n-1}}
\def\R{\mathbb{R}}
\def\Rn{\mathbb{R}^n}
\def\Is{{\mathcal I}_s}
\def\Ia{\mathcal I_{\alpha}}

\begin{document}

\title{The first variation of the nonlocal energy of log-concave functions and its Minkowski problem\footnote{Keywords:
fractional perimeter; log-concave functions; Minkowski problem; nonlocal energy; variational formula.}}

\author{Niufa Fang, Deping Ye and Zengle Zhang}

\date{}

\maketitle

\begin{abstract} For $0<s<1$, let $\mathcal I_s(f)$ be the nonlocal energy of a log-concave
function $f$. In this paper, we will calculate the first  variation of $\mathcal I_s(f)$ with respect to the Asplund sum. This variational formula gives two Borel
measures of $f$: $\mathcal F_s(f,\cdot)$ defined on $\mathbb R^n$ and
$\mathcal B_s(f,\cdot)$ defined on $S^{n-1}$. The related nonlocal
energy Minkowski problem is posed, which aims to find necessary and
sufficient conditions on Borel measures $\mu$ and $\nu$ defined on
$\mathbb R^n$ and $S^{n-1}$, respectively, such that
$(\mu,\nu)=(\mathcal F_s(f,\cdot),\mathcal B_s(f,\cdot))$ for some
log-concave function $f$. We provide necessary and sufficient
conditions for this problem. Consequently, our results provide
weak solutions to some newly introduced Monge-Amp\`ere type
equations involving the fractional mean curvature of the level sets
of $f$.
\end{abstract}

\textbf{Mathematics Subject Classification (2020):} 52A40, 52A20, 26B25, 35J96, 46E35.

\section{Introduction}\label{sec:introduction}  The geometry of log-concave functions has attracted increasing attention due to its
connections with convex geometry, functional inequalities, information
theory, etc. Through the characteristic function $\mathbf1_K$, which
takes $1$ on $K$ and $0$ outside $K$, a convex body $K$ can be
embedded in the class $\LC$ of upper semicontinuous log-concave
functions on $\Rn$ with positive finite integral. Under this
identification, there is a dictionary between the notions in convex
geometry and those in the geometry of log-concave functions, such as
the volume versus the integral, the Minkowski addition versus the
Asplund sum, and the support function versus the Legendre-Fenchel
conjugate. The class $\LC$ contains many more functions, and many of
them could be difficult to analyze. Moreover, a
geometric measure of a log-concave function may have a part in the
interior of its support, and the boundary of the support may
contribute independently; see e.g.,
\cite{CF13,FalahRotem,FXY22,FYZ,Rotem,Rot22}.

A natural way to derive the geometric measures of a log-concave
function is through the variational formula. This is motivated by its
geometric counterpart. For example, we can differentiate the volume in
terms of the Minkowski addition as follows:
\begin{equation}\label{eq:intro-volume-variation}
 \left.\frac d{dt}\right|_{t=0^+}|K+tL|
 =\int_{\sphere}h_L(u)\,dS(K,u).
\end{equation}
This formula gives the surface area measure $S(K,\cdot)$, and leads to
the famous Minkowski problem \cite{Min1897,Min1903}; see also
Schneider~\cite{Schneider}. Using the dictionary mentioned above, one
can define the perturbation for log-concave functions $f=e^{-\varphi}$
and $g=e^{-\psi}$ as follows:
$$f\oplus t\bullet g=e^{-(\varphi^*+t\psi^*)^*},$$ where $\varphi^*$
denotes the Legendre-Fenchel conjugate of $\varphi$. Hence, the first variation of the total mass $J(f)=\int_{\Rn}f\,dx$ can be
defined by
$$
 \delta J(f,g)=\left.\frac d{dt}\right|_{t=0^+}J(f\oplus t\bullet g).
$$

Finding the explicit integral formula for $\delta J(f,g)$ is not easy,
due to the large class $\LC$ with functions with little regularity and the
singularities it may involve. Colesanti and Fragal\`a~\cite{CF13}
initiated the study of this first variation under some regularity
assumptions. The measure on $\Rn$ appearing in their formulas is the
moment measure studied independently by Cordero-Erausquin and
Klartag~\cite{CK15}, who characterized it for essentially continuous
convex functions. See \cite{CKW,HS21,Klartag14,Kol20,KK17,San16} for
related work. It took some time to remove the regularity assumed in \cite{CF13},
thanks to the beautiful works of Rotem~\cite{Rotem,Rot22}. See
also \cite{Rot21, SZ,Ulivelli} for related first variation formulas. Falah and Rotem~\cite{FalahRotem} solved the related functional
Minkowski problem for two measures, one defined on $\Rn$ and the other
defined on $\sphere$. Variants of Minkowski type problems for
log-concave functions have been studied for many other geometric
measures, such as the $L_p$ surface area measures by Fang, Xing and
Ye~\cite{FXY22} (see also \cite{Fang24}), the dual curvature measures
by Huang, Liu, Xi and Zhao~\cite{HLXZ} (see also \cite{FZ21}), and the
dual Orlicz curvature measures by Fang, Ye, Zhang and
Zhao~\cite{FYZZ}. We refer to \cite{BHL,LNY,LY} for more
contributions.

Nonlocal functionals have been crucial in many areas of mathematics. A
good example is the Riesz $\alpha$-energy
\begin{equation}\label{eq:intro-riesz-energy}
 \Ia(f)=\int_{\Rn}\int_{\Rn}\frac{ f(x)f(y)}{|x-y|^{n-\alpha}}\,dx\,dy
 \ \ \text{for }\alpha>0.
\end{equation}
In \cite{FYZ}, the authors established the first variation of $\Ia(f)$
with respect to the Asplund sum. For $f=e^{-\varphi},g=e^{-\psi}\in\LC$,
let $K_f=\overline{\{f>0\}}$. The assumptions therein are
\begin{equation}\label{eq:intro-riesz-assumptions}
 o\in\operatorname{int}K_f,\ \
 -\infty<\inf\psi^*
 \ \ \mathrm{and}\ \
 \psi^*\le\beta_1\varphi^*+\beta_2
 \ \ \text{for some }\beta_1>0\ \text{and}\ \beta_2\in\R.
\end{equation} Neither the smoothness of $f$ and $g$ nor the compactness of the
support of $g$ is needed.  Note that the last inequality is equivalent
to $$g(x)\le e^{\beta_2}f\Big(\frac{x}{\beta_1}\Big)^{\beta_1},$$ which compares $g$
with a rescaled copy of $f$ and extends the inclusion
$L\subset\beta_1K$ for convex bodies.  The first variation formula in \cite{FYZ} gives
two measures, one on $\Rn$ and the other on $\sphere$, and the related
Minkowski problem for the measure on $\Rn$ was solved for even data.  When $f=\mathbf1_K$, the energy \eqref{eq:intro-riesz-energy} is a
constant multiple of the chord integral of order $q=\alpha+1>1$ of
Lutwak, Xi, Yang and Zhang~\cite{LXYZ}, whose theory provides
variational formulas and chord Minkowski problems for all $q>0$.
 The chord Minkowski problems and their extensions have attracted much
attention; see e.g.,
\cite{CLL,GXZ,HHL,HHLW,HQ,YLi24-1,YLi24-2,Qin,XYZZ}, and
\cite{LWZ,LLS} for related Brunn-Minkowski type inequalities.

The results in \cite{FYZ} for $\alpha>0$ do not give a first variation
formula in the fractional case. Let $0<s<1$. The main object of this
paper is the nonlocal energy
\begin{equation}\label{eq:intro-energy}
 \Is(f)=\int_{\Rn}\int_{\Rn}
 \frac{|f(x)-f(y)|}{|x-y|^{n+s}}\,dx\,dy,
\end{equation} i.e., the Gagliardo seminorm of $f$ in the fractional Sobolev space
$W^{s,1}(\Rn)$ (see e.g., \cite{DPV12,Leo}). After suitable normalizations, it converges to the total variation of
$f$ as $s\to1^-$ \cite{BBM,Davila} and to
$J(f)$  as $s\to0^+$ \cite{MS02}.  If we let $f=\mathbf1_E$ for a measurable set $E\subset\Rn$, then
$\Is(f)$ becomes twice the fractional perimeter $\Is(E)$ of $E$, which
is fundamental in the theory of nonlocal minimal
surfaces~\cite{CR10,CV11} and satisfies a sharp isoperimetric
inequality together with its stability~\cite{FFMMM15,FS08,FMM11}. The
first variation of the fractional perimeter is the fractional mean
curvature, and hypersurfaces with constant or prescribed fractional
mean curvature have been studied in, e.g.,
\cite{CCC,CFSW18,CFMN18,HWXY26}. The fractional perimeter also has
close connections with affine geometry; see
\cite{HL24,HL25,HL25+,LudwigPerimeter,LudwigSobolev}, and
\cite{Cai, Zhang26} for related measures and Minkowski problems. For a convex body $K$, the fractional perimeter $\Is(K)$ is a constant
multiple of the chord integral of order $q=1-s\in(0,1)$, which is
included in the theory of Lutwak, Xi, Yang and Zhang~\cite{LXYZ}; see
also Qin~\cite{Qin}. Functional chord integrals and their Euclidean
and affine Sobolev inequalities have recently been developed by
Ba\^eta and Cai~\cite{BCAffine,BCChord}, whose construction via level
sets includes $\Is$.

Our goal is to establish the first variation of $\Is(f)$ with respect
to the Asplund sum, and to solve the Minkowski problem for the two
measures arising from this variation. Note that, if we let $\alpha=-s$
in \eqref{eq:intro-riesz-energy}, the kernel $|x-y|^{-n-s}$ is not
locally integrable near the diagonal. In \eqref{eq:intro-energy}, the required cancellation is provided by $|f(x)-f(y)|$. However, the absolute value function is not differentiable
at the origin, and the set of pairs $(x,y)$ with $f(x)=f(y)$
may have positive measure. This can be seen, for
example, when $f$ attains its maximum on a set of positive Lebesgue
measure. From the geometric point of view, the derivative of the chord
power $X^{1-s}$ is a multiple of $X^{-s}$, and for short chords it may
be singular. Another issue we may encounter is the possible change of
the superlevel sets of $f$ and its support. Hence, calculating the
first variation of $\Is(f)$ is far from trivial.

In Sections~\ref{sec:energy} and \ref{nonlocal-logconcave}, we provide
some properties of the fractional perimeter of sets and the nonlocal energy of log-concave functions,
which will be needed in later sections. For a measurable set
$E\subset\Rn$, let $$\Is(E)=\int_E\int_{E^c}\frac{1}{|x-y|^{n+s}}\,dy\,dx.$$  Then,
one has
\begin{equation}\label{eq:intro-coarea}
 \Is(\mathbf1_E)=2\Is(E)
 \ \ \mathrm{and}\ \
 \Is(f)=2\int_0^\infty\Is(\{f\ge t\})\,dt.
\end{equation} Moreover, it is proved in
Proposition~\ref{prop:density-is-level-curvature} that, for almost
every $x\in\operatorname{int}K_f$ with $f(x)<\max f$,
$$
 I_s(f,x)=H_s\big(\{f\ge f(x)\},x\big),
$$
where $I_s(f,x)$ is defined in \eqref{V-s} below and $H_s$ is the
fractional mean curvature given in
Definition~\ref{def:level-fractional-curvature}. We also show that $I_s(f,x)\geq0$ for almost every
$x\in\operatorname{int}K_f$ and that
$$
 2\int_{\operatorname{int}K_f}f(x)I_s(f,x)\,dx=\Is(f).
$$

We now state the first variation formula
of $\Is(f)$ with respect to the Asplund sum. Let $\nu_{K_f}$ be the
unit outer normal vector of $K_f$, and
\begin{align}
 I_s(f,x)&=\operatorname{p.v.}\int_{\Rn}
 \frac{\operatorname{sgn}(f(x)-f(y))}{|x-y|^{n+s}}\,dy
 \ \ \text{with }\operatorname{sgn}(0)=0,\label{V-s}\\
 b_s(f,x)&=2\int_0^{f(x)}
 H_s(\{f\ge t\},x)\,dt.\label{eq:intro-boundary-density}
\end{align}
Our first main result is stated as follows.

\begin{theorem}\label{thm:general-variation}
Let $f=e^{-\varphi},g=e^{-\psi}\in\LC$. Suppose that there are
$\beta_1>0$ and $\beta_2\in\R$ such that
\begin{equation}\label{Riesz-condition}
  -\infty<\inf_{x\in\Rn}\psi^*(x)
  \leq\psi^*(z)
  \leq\beta_1\varphi^*(z)+\beta_2
  \ \ \text{for all }z\in\Rn.
\end{equation}
Then $I_s(f,x)$ is finite for almost every
$x\in\operatorname{int}K_f$ and $b_s(f,x)$ is finite for
$\mathcal H^{n-1}$-almost every $x\in\partial K_f$. Moreover, the two
integrals below converge absolutely and
\begin{align}\label{eq:general-main}
  \delta\Is(f,g)
  &=\lim_{t\to0^+}
  \frac{\Is(f\oplus t\bullet g)-\Is(f)}{t}\nonumber\\
  &=2\int_{\operatorname{int}K_f}
  \psi^*(\nabla\varphi(x))\,f(x)\,I_s(f,x)\,dx
  +\int_{\partial K_f}
  h_{K_g}(\nu_{K_f}(x))\,b_s(f,x)\,d\mathcal H^{n-1}(x).
\end{align}
When $K_f=\Rn$, the second integral over the boundary of
\eqref{eq:general-main} is absent.
\end{theorem}

Note that, up to translations of $f$ and $g$ (see
Remark~\ref{rem:translated-form}), condition \eqref{Riesz-condition}
holds if $g=f$, or if $g$ has compact support. Unlike in \eqref{eq:intro-riesz-assumptions}, the condition $o\in\operatorname{int}K_f$ is not needed.

 The proof of Theorem~\ref{thm:general-variation} is rather technical
and will be given in Section~\ref{sec:proof}. Our approach is based on
\eqref{eq:intro-coarea}, which reduces the first variation of $\Is(f)$
to the first variation of the fractional perimeter of the superlevel
sets of $f$. The latter one is obtained in Lemma~\ref{body}, where a
variational formula for the fractional perimeter of convex bodies is
established. Condition \eqref{Riesz-condition} is needed when the
dominated convergence theorem is applied.
 Note that the set where $f$
attains its maximum needs to be treated separately. We would like to mention that
neither the smoothness nor the strict convexity of $f$ is assumed in Theorem~\ref{thm:general-variation}.
As applications of Theorem~\ref{thm:general-variation}, we prove in
Proposition~\ref{prop:density-moment-centroid} that, for every
$f\in\LC$,
\begin{align*}
 &2\int_{\operatorname{int}K_f}|\nabla\varphi(x)|f(x)I_s(f,x)\,dx
 +\int_{\partial K_f}b_s(f,x)\,d\mathcal H^{n-1}(x)<\infty,\\
 &2\int_{\operatorname{int}K_f}\nabla\varphi(x)f(x)I_s(f,x)\,dx
 +\int_{\partial K_f}\nu_{K_f}(x)b_s(f,x)\,d\mathcal H^{n-1}(x)=o.
\end{align*}
Moreover, a Minkowski-type identity for $\Is(f)$ is obtained in
Corollary~\ref{cor:functional-minkowski-identity}, which extends the
one for chord integrals in \cite{LXYZ}.

Motivated by \eqref{eq:general-main}, we define two Borel measures of
$f$ in Definition~\ref{def:nonlocal-energy-measure}:
$\mathcal F_s(f,\cdot)$ defined on $\Rn$ and $\mathcal B_s(f,\cdot)$
defined on $\sphere$. Then, \eqref{eq:general-main} can be rewritten
as
$$
 \delta\Is(f,g)
 =\int_{\Rn}\psi^*(z)\,d\mathcal F_s(f,z)
 +\int_{\sphere}h_{K_g}(u)\,d\mathcal B_s(f,u).
$$
This leads to the following nonlocal energy Minkowski problem (see
Problem~\ref{prob:nonlocal-minkowski-2}): find necessary and
sufficient conditions on Borel measures $\mu$ and $\nu$ defined on
$\Rn$ and $\sphere$, respectively, such that
$(\mu,\nu)=(\mathcal F_s(f,\cdot),\mathcal B_s(f,\cdot))$ for some
$f\in\LC$. Our second main result provides a solution to this problem.

\begin{theorem}\label{thm:weak-two-measure-existence}
Let $\mu$ be a nonzero finite Borel measure on $\Rn$, and let $\nu$
be a finite Borel measure on $\sphere$ (possibly zero). Then there
exists $f\in\LC$ such that
\begin{equation}\label{eq:weak-two-measure-solution}
 \mathcal F_s(f,\cdot)=\mu
 \ \ \mathrm{and}\ \
 \mathcal B_s(f,\cdot)=\nu
\end{equation}
if and only if
\begin{align}\label{centered}
 &\int_{\Rn}|z|\,d\mu(z)<\infty
 \ \ \mathrm{and}\ \
 \int_{\Rn}z\,d\mu(z)+\int_{\sphere}u\,d\nu(u)=o,\\
 \label{eq:pair-nondegeneracy}
 &c_{\mu,\nu}=\min_{v\in\sphere}
 \left\{
  \int_{\Rn}|\langle z,v\rangle|\,d\mu(z)
  +\int_{\sphere}|\langle u,v\rangle|\,d\nu(u)
 \right\}>0.
\end{align}
Moreover, every such $f$ satisfies $\Is(f)=|\mu|=\mu(\Rn)$.
\end{theorem}

Note that $\mu$ and $\nu$ in
Theorem~\ref{thm:weak-two-measure-existence} are not assumed to be
even. If $\mu$ and $\nu$ are even, then $f$ can be chosen to be even,
as discussed in Remark~\ref{rem:even-uniqueness}. The conditions
\eqref{centered} and \eqref{eq:pair-nondegeneracy} are of the same
form as those for the surface area measures of log-concave functions
in \cite{FalahRotem}. The proof of
Theorem~\ref{thm:weak-two-measure-existence} will be given in
Section~\ref{sec:minkowski}. The necessity is proved in
Proposition~\ref{prop:mass-centroid}, and the sufficiency is obtained
by studying the optimization problem \eqref{eq:pair-optimization}. As
applications, we show in Corollary~\ref{cor:zero-boundary-minimizer}
that there exists $f\in\LC$ such that $\mathcal F_s(f,\cdot)=\mu$ and
$\mathcal B_s(f,\cdot)=0$ if and only if
$$
 \int_{\Rn}|z|\,d\mu(z)<\infty,\ \
 \int_{\Rn}z\,d\mu(z)=o
 \ \ \mathrm{and}\ \
 \int_{\Rn}|\langle z,v\rangle|\,d\mu(z)>0
 \ \ \text{for all }v\in\sphere.
$$
Moreover, it is proved in
Corollary~\ref{cor:single-measure-existence} that there exists
$f\in\LC$ such that $\mathcal F_s(f,\cdot)=\mu$ if and only if
$\int_{\Rn}|z|\,d\mu(z)<\infty$. If $\mu$ and $\nu$ have smooth
density functions, Problem~\ref{prob:nonlocal-minkowski-2} reduces to
the Monge-Amp\`ere type equations \eqref{eq:nonlocal-ma} involving
the fractional mean curvature of the level sets of $f$. Hence, our
results provide weak solutions to these equations.

\section{Preliminaries and notation}\label{Pre}
In this section, we will state some necessary background about convex bodies and convex functions. For more details, see \cite{Leo, Roc70, RockafellarWets, Schneider}.

Let $n\ge1$ and $0<s<1$. By $\langle \cdot , \cdot \rangle$ and $|\cdot |$, we mean the  Euclidean inner product and norm  on $\Rn.$ Denote  $o$, $B_2^n$, and $\sphere$ the origin, the closed unit ball, and the unit sphere. Let  $B_\varepsilon(x)$ denote the ball of radius $\varepsilon$ centered at $x$.  Write $dx$ or $\mathcal L^n$ for Lebesgue measure, and $\mathcal H^k$ for $k$-dimensional Hausdorff measure with $k\leq n$ an integer. For nonempty $E\subset\Rn$, its closure,
interior, boundary, and complement are denoted by $\overline E$,
$\operatorname{int}E$, $\partial E$, and $E^c$. Its characteristic function is denoted by $\mathbf1_E$, namely,  $\mathbf1_E(x)=1$ if  $x\in E$, while $\mathbf1_E(x)=0$ otherwise. The function $\chi_E=-\log \mathbf1_E$ is called the indicator of $E.$ By $|E|$, we mean the volume of $E$, if $E$ is measurable.  For $u\in \sphere$ and  $E \subset  \Rn$, let $E|u^{\perp}$ denote the projection of  $E$ onto  $u^{\perp}=\{x\in \Rn: \langle x,  u\rangle =0\}.$  Set $$\omega_q=\frac{\pi^{q/2}}{\Gamma(1+q/2)} \ \ \mathrm{for}\ \ q\ge0.$$

For a nonempty closed convex set $K$, define its support function to be
$$ h_K(z)=\sup_{x\in K}\langle x,z\rangle\ \ \mathrm{for} \ \  z\in\Rn.$$
It may take the value $+\infty$ when $K$ is unbounded.
For $A\subset\partial K$, its Gauss image is
$$
 \nu_K(A)=\Big\{u\in\sphere:
   \langle x,u\rangle=h_K(u)\ \text{for some }x\in A\Big\}.
$$
For $\omega\subset\sphere$, the inverse Gauss image is
$$
 \nu_K^{-1}(\omega)=\Big\{x\in\partial K:
   \langle x,u\rangle=h_K(u)\ \text{for some }u\in\omega\Big\}.
$$
If $ \operatorname{int} K \neq \emptyset$, its outer unit normal vector is unique
at $\mathcal H^{n-1}$-almost every $x\in \partial K$ and will be
denoted by $\nu_K(x)$.

By $\mathcal K^n$, we mean the class of convex bodies (i.e., compact convex sets in $\Rn$ with nonempty interior). For $K\in \mathcal{K}^n$, its surface area measure is defined by
$$ S_K(\omega) =\mathcal H^{n-1}\bigl(\nu_K^{-1}(\omega)\bigr)\ \text{for  Borel sets  } \omega\subset\sphere.
$$  For $K,L\in \mathcal K^n$ and $t>0$, the Minkowski sum $K+tL$ satisfies
$h_{K+tL}=h_K+th_L$, and their Hausdorff distance is
\begin{equation}\label{eq:prelim-hausdorff}
 d_H(K,L)=\max_{u\in\sphere}|h_K(u)-h_L(u)|.
\end{equation}
For a continuous function $f:\sphere\to\R$, let
$$
 [f]=\bigcap_{u\in\sphere}\Big\{x:\langle x,u\rangle\le f(u)\Big\}.
$$
If $f>0$, then $[f]\in \mathcal K^n$ and $o\in\operatorname{int}[f]$. In particular, $[h_K]=K$ for every convex body $K$. For $K,L\in\mathcal K^n$ and $t>0$, the inner parallel set of $K$ relative to $L$ is
\begin{equation}\label{eq:inner-parallel}
 K\ominus tL=\Big\{x:x+tL\subset K\Big\}=[h_K-th_L].
\end{equation}

 For a finite positive measure $\mu$ on $\Rn$,
let $|\mu|=\mu(\Rn)$. We say that $\mu$ is even if $\mu(E)=\mu(-E)$ for every
Borel set $E\subset \Rn$. It is said to have finite first moment if  $\int_{\Rn}|z|\,d\mu(z)<\infty$. Under this assumption, the following inequality $$\min_{u\in\sphere}\int_{\Rn}|
\langle z, u\rangle|\,d\mu(z)>0$$ is equivalent to the fact that $\mu$ is not concentrated on a proper linear subspace. The push-forward of $\mu$ under a measurable map $T$ is denoted by $T_{\#}\mu$ and is defined by
\begin{equation}\label{eq:prelim-pushforward}
 \int_{\Rn} h\,d(T_\#\mu)=\int_{\Rn} (h\circ T)\,d\mu,
\end{equation}
where $h:\Rn\to\R$ is a nonnegative Borel function or an
integrable function and $h\circ T$ is the composition of $h$ and $T$.

We say $\varphi:\Rn\to\R\cup\{+\infty\}$ is proper if $\operatorname{dom}\varphi\neq \emptyset,$ where
$$\operatorname{dom}\varphi=\{x:\varphi(x)<\infty\}$$ denotes the effective domain of $\varphi.$
 The  Legendre-Fenchel conjugate of $\varphi$ is defined by
\begin{equation}\label{eq:prelim-conjugate}
 \varphi^*(z)=\sup_{x\in\Rn}
 \Big\{\langle x,z\rangle-\varphi(x)\Big\}.
\end{equation}
 The Legendre-Fenchel conjugate reverses order, and  satisfies that $\varphi^{**}\le \varphi$ and $(\varphi^{**})^*=\varphi^*$. In particular,   $\varphi^{**}=\varphi$ for
$\varphi\in\mathcal C(\Rn)$, where $\mathcal C(\Rn)$ denotes the class of proper lower
semicontinuous convex functions from $\Rn$ to $\R\cup\{+\infty\}$.

Let $\varphi\in\mathcal C(\Rn)$.  Its subdifferential at  $x\in\operatorname{dom}\varphi$ is
$$
 \partial\varphi(x)=
 \Big\{z:\varphi(y)\ge\varphi(x)+\langle z,y-x\rangle
       \text{ for all }y\in\Rn\Big\}.
$$ Together with \eqref{eq:prelim-conjugate}, one gets Fenchel's inequality and its equality condition as follows:
\begin{equation}\label{eq:prelim-fenchel}
 \varphi(x)+\varphi^*(z)\ge\langle x,z\rangle\ \ \mathrm{and}\ \
 z\in\partial\varphi(x)
 \Longleftrightarrow
 \varphi(x)+\varphi^*(z)=\langle x,z\rangle.
\end{equation} Note that, in $\operatorname{int}(\operatorname{dom} \varphi)$, $\varphi\in\mathcal C(\Rn)$  is locally Lipschitz  and is differentiable almost everywhere.  At a differentiability
point, its subdifferential contains only $\nabla \varphi$, the gradient of $\varphi$. For  a closed convex set $K$, it can be checked that  $(\chi_K)^*=h_K$.
We shall also use the following consequence of lower semicontinuity
\cite[Theorem~7.5]{Roc70}: if $\varphi\in\mathcal C(\Rn)$,
$x_0\in\operatorname{int}(\operatorname{dom}\varphi)$, and $x\in\Rn$, then
\begin{equation}\label{eq:prelim-segment-limit}
 \lim_{\lambda\to1^-}\varphi\bigl((1-\lambda)x_0+\lambda x\bigr)
 =\varphi(x)\in\R\cup\{+\infty\}.
\end{equation}

Let  $\LC$  denote the class of upper semicontinuous log-concave functions on $\Rn$
with positive finite integral. For $f=e^{-\varphi}\in\LC$, the closed support is
$K_f=\overline{\operatorname{dom}\varphi}$. As $0<\int f\,dx<+\infty,$ one has $\operatorname{int} K_f \neq \emptyset$  and   $\varphi<\infty$  throughout
$\operatorname{int}K_f$. Moreover, for $f=e^{-\varphi}\in\LC$,   there exist $b>0$ and $c\in\R$ (see e.g., \cite[Lemma~2.5]{CF13}) with \begin{equation}\label{In.CF13-11}
 \varphi(x)\ge b|x|+c\ \ \mathrm{for} \ \ x\in\Rn. \end{equation} A function $\phi: \Rn\rightarrow \R\cup\{+\infty\}$ is said to be coercive if
$\phi(x)\to+\infty$ as $|x|\to\infty$. For proper lower semicontinuous convex functions, coercivity
is equivalent to the existence of a linear lower bound
of the form \eqref{In.CF13-11}.

For $f=e^{-\varphi},g=e^{-\psi}\in\LC$ and $t>0$, let
$$ (t\bullet g)(x)=g\left(\frac{x}{t}\right)^t. $$ We shall need the following Asplund sum:
\begin{align}\label{eq:prelim-asplund}
 (f\oplus t\bullet g)(x)
 &=\sup_y \Big\{f(x-y)g\left(\frac{y}{t}\right)^t\Big\}.
\end{align} The infimal convolution of $\varphi$ and $\psi$ is defined by
\begin{align}\label{inf-conv-1}
 (\varphi\mathbin\Box\psi)(x)
 =\inf_{y\in\Rn}\{\varphi(x-y)+\psi(y)\} \ \ \mathrm{for} \ \   x\in\Rn.
\end{align} For $t>0$, let $\psi_t(y)=t\psi(y/t)$. Then
$$f\oplus t\bullet g
 =e^{-(\varphi\mathbin\Box\psi_t)}.$$
By \eqref{In.CF13-11}, one has
$ \varphi\mathbin\Box\psi_t
 =(\varphi^*+t\psi^*)^*.$
Moreover,
\begin{equation}\label{eq:prelim-asplund-dual}
 K_{f\oplus t\bullet g}=\overline{K_f+tK_g}.
\end{equation}
Indeed, let $A=\{f>0\}$ and $B=\{g>0\}$. For $t>0$,
$(f\oplus t\bullet g)(x)>0$ if and only if
$f(x-y)g(y/t)^t>0$ for some $y\in\Rn$, or equivalently,
$x\in A+tB$. Hence,
$$
 K_{f\oplus t\bullet g}
 =\overline{A+tB}
 =\overline{\overline A+t\overline B}
 =\overline{K_f+tK_g}.
$$ In particular, if $f=\mathbf1_K$ and $g=\mathbf1_L$ for $K,L\in\mathcal K^n$, then $f\oplus t\bullet g=\mathbf1_{K+tL}$.

 We will need the following lemma proved in
\cite[Proposition~2.1]{Rotem}.

\begin{lemma}\label{rotem}
Let $\phi,\eta:\Rn\to\R\cup\{+\infty\}$ be lower semicontinuous
functions. Assume that $\eta$ is bounded from below and that
$\phi(o),\eta(o)<\infty$. Then, at every point $x\in\Rn$ where
$\phi^*$ is differentiable,
\begin{equation}\label{eq:rotem-derivative}
 \lim_{t\to0^+}\frac{(\phi+t\eta)^*(x)-\phi^*(x)}{t}
 =-\eta(\nabla\phi^*(x)).
\end{equation}
\end{lemma}

If, in addition, $\eta$ is bounded and continuous, then
Lemma~\ref{rotem} also applies to $-\eta$. Hence, the two-sided limit
exists and
\begin{equation}\label{eq:rotem-two-sided}
 \lim_{t\to0}\frac{(\phi+t\eta)^*(x)-\phi^*(x)}{t}
 =-\eta(\nabla\phi^*(x)).
\end{equation}

\section{The \texorpdfstring{$s$}{s}-fractional perimeter}\label{sec:energy} In this section, we will collect 	some basic facts about the $s$-fractional perimeter of convex bodies and prove a  first variation of the $s$-fractional perimeter under outer
deformations of a convex body.

   Let  $0<s<1$ throughout this section. For a measurable set $E\subset\Rn$, its nonlocal energy is
\begin{align}
    \label{s-per-def-1}
 \Is(E)=\int_E\int_{E^c}\frac{dy\,dx}{|x-y|^{n+s}},
\end{align}
which is also called the $s$-fractional perimeter of $E$. It is translation  invariant and satisfies
$\Is(\lambda E)=\lambda^{n-s}\Is(E)$ for $\lambda>0$. Denote $\mathcal A(n,1)$  the affine
Grassmannian of unoriented lines in $\Rn$. Let $\,d\ell$ be its normalized invariant measure. Then $$\,d\ell =\frac{1}{n\omega_n}\,dz\,du,$$
where $du=d\mathcal H^{n-1}(u)$ and $dz$ is Lebesgue measure
on $u^\perp=\{z\in \Rn: \langle z, u\rangle=0\}$. Hence, for any  integrable  function $F:\mathcal A(n,1)\rightarrow \R$, one has
$$
 \int_{\mathcal A(n,1)}F(\ell)\,d\ell
 =\frac1{n\omega_n}\int_{\sphere}\int_{u^\perp}
 F(z+\R u)\,dz\,du.
$$

 For a compact convex set $K$, let
$$
 X_K(x,u)=\mathcal H^1\bigl(K\cap(x+\R u)\bigr) \ \ \mathrm{for} \ \  x\in\Rn \ \ \mathrm{and} \ \ u\in\sphere.
$$  This is the chord length of $K$. It is well known (see e.g., \cite{LXYZ,Qin}) that, for a convex body $K$,
  \begin{align}
 \Is(K)
 &=\frac1{s(1-s)}
   \int_{\sphere}\int_{u^\perp}
   X_K(z,u)^{1-s}\,dz\,du =\frac{n\omega_n}{s(1-s)}
   \int_{\mathcal A(n,1)}|K\cap\ell|^{1-s}\,d\ell.\label{eq:perimeter-chord-identity}
 \end{align}  If $\operatorname{int}K=\emptyset$, both sides of \eqref{eq:perimeter-chord-identity} vanish. Indeed,
by $|K|=0$ and Fubini's theorem, one has
$$
 \int_{u^\perp}X_K(z,u)\,dz=|K|=0
 \ \ \mathrm{for\ every\ }u\in\sphere,
$$
and hence $X_K(z,u)=0$ almost everywhere. For compact convex sets $K,L\subset\Rn$, the inclusion
$K\subseteq L$ implies that $X_K(z,u)\leq X_L(z,u)$
for all $u\in\sphere$ and $z\in u^\perp$.
As $1-s>0$, it follows from \eqref{eq:perimeter-chord-identity} that
\begin{equation}\label{eq:perimeter-monotone}
 K\subseteq L
 \quad\Longrightarrow\quad
 \Is(K)\leq\Is(L).
\end{equation}
Moreover, $\Is$ is continuous on compact convex sets with respect to the Hausdorff metric, due to \eqref{eq:perimeter-chord-identity} and the dominated convergence theorem.

\begin{definition}\label{def:level-fractional-curvature}
For a measurable set $E\subset\Rn$ and $x\in\partial E$, put
 \begin{align} \label{eq:fractional-mean-curvature}
 H_{s,\varepsilon}(E,x)
  =\int_{\Rn\setminus B_\varepsilon(x)}
   \frac{\mathbf1_{E^c}(y)-\mathbf1_E(y)}
        {|x-y|^{n+s}}\,dy \ \ \mathrm{and}\ \
 H_s(E,x)
  =\lim_{\varepsilon\to0^+}H_{s,\varepsilon}(E,x),
 \end{align}
whenever the limit exists in $[-\infty,+\infty]$.
We call $H_s(E,x)$ the fractional
mean curvature of $E$ at $x$.
\end{definition}

We shall need the following lemma.
\begin{lemma}\label{lem:halfspace-curvature}
Let $K\subset\Rn$ be a closed convex set with nonempty
interior. Let $x\in\partial K$, and $\mathbb{H}^{-}$
be a closed supporting halfspace of $K$ at $x$.
Then, for every $\varepsilon>0$,
\begin{equation}\label{eq:convex-curvature-truncated}
 H_{s,\varepsilon}(K,x)
 =2\int_{(\mathbb{H}^{-}\setminus K)\setminus B_\varepsilon(x)}
 \frac{dy}{|x-y|^{n+s}}\geq 0.
\end{equation}
Consequently, as
$\varepsilon\to0^{+}$, $H_{s,\varepsilon}(K,x)$ increases to
\begin{equation}\label{eq:convex-curvature-positive}
 H_s(K,x)
 =2\int_{\mathbb{H}^{-}\setminus K}
 \frac{dy}{|x-y|^{n+s}}\in[0,+\infty].
\end{equation}
If, in addition, $K$ is a convex body, then
\begin{equation}\label{eq:nonsmooth-ray-curvature}
 H_s(K,x)
 =\frac{1}{s}\int_{\sphere}X_K(x,u)^{-s}\,du,
\end{equation}
where we adopt the convention $0^{-s}=+\infty$.
\end{lemma}

\begin{proof} As $x\in\partial\mathbb{H}^{-}$, both $B_\varepsilon(x)$ and $\Rn\setminus B_\varepsilon(x)$ remain
unchanged under the  reflection across the hyperplane
$\partial\mathbb{H}^{-}$. Together with \eqref{eq:fractional-mean-curvature}, one has
\[
 H_{s,\varepsilon}(\mathbb{H}^{-},x)=0
 \quad\text{for every }\varepsilon>0.
\]
On the other hand, it is easy to check that, as $K\subset\mathbb{H}^{-}$,
\[
 (\mathbf{1}_{K^c}-\mathbf{1}_K)
 -(\mathbf{1}_{(\mathbb{H}^{-})^c}
 -\mathbf{1}_{\mathbb{H}^{-}})
 =2\mathbf{1}_{\mathbb{H}^{-}\setminus K}.
\] Then, \eqref{eq:convex-curvature-truncated} follows easily:
\begin{align*}
 H_{s,\varepsilon}(K,x)
  =H_{s,\varepsilon}(K,x)
   -H_{s,\varepsilon}(\mathbb{H}^{-},x)\ =2\int_{(\mathbb{H}^{-}\setminus K)
           \setminus B_\varepsilon(x)}
   \frac{dy}{|x-y|^{n+s}}\geq0.
\end{align*} Formula \eqref{eq:convex-curvature-positive} is an immediate consequence after applying the monotone convergence theorem.

Now let $K$ be a convex body and $v$ be the outer unit normal
of $\mathbb{H}^{-}$. Let
\[
 S_v^-=\Big\{u\in\sphere:\langle u,v\rangle<0\Big\}.
\]
For $u\in S_v^-$, it follows from
$x\in K\cap\partial\mathbb{H}^{-}$,
$K\subseteq\mathbb{H}^{-}$ and the convexity of $K$ that
\[
 K\cap(x+\R u)
 =\{x+tu:0\leq t\leq X_K(x,u)\}.
\] By \eqref{eq:convex-curvature-positive} and
polar coordinates, one gets,
\begin{align*}
 H_s(K,x)
  =2\int_{S_v^-}
   \int_{X_K(x,u)}^\infty\frac{dr}{r^{1+s}}\,du =\frac{2}{s}\int_{S_v^-}X_K(x,u)^{-s}\,du.
\end{align*} The desired formula  \eqref{eq:nonsmooth-ray-curvature} follows easily from  $X_K(x,u)=X_K(x,-u)$ and the fact that the spherical measure of
$\{u\in\sphere:\langle u,v\rangle=0\}$ is zero.
\end{proof}
It follows from  \eqref{eq:nonsmooth-ray-curvature}  and \cite[Theorem~4.3]{LXYZ} for
$q=1-s$ that
\begin{equation}\label{eq:nonsmooth-minkowski-identity}
(n-s)\Is(K)
 =\int_{\partial K}
 \langle x-z_0,\nu_K(x)\rangle H_s(K,x)\,
 d\mathcal H^{n-1}(x),
\end{equation}
where $z_0$ is any point of $\operatorname{int}K$.
As $\langle x-z_0,\nu_K(x)\rangle$ is bounded below
by a positive constant and $\Is(K)<+\infty$, it follows
that $H_s(K,\cdot)\in L^1(\partial K,\mathcal H^{n-1})$.

To prove Theorem~\ref{thm:general-variation}, we shall need the following lemma, computing
the first variation of the $s$-fractional perimeter under outer
deformations of a convex body. Let $K_0=K$, $t_0>0$, and $K_\bullet=\{K_t:0\le t<t_0\}$, where each $K_t$ is a convex body and satisfies \begin{align}
    \label{one-side-deformation}
 K\subseteq K_t\subseteq K+t\lambda B_2^n
\end{align} for some constant $\lambda>0$.  Let $x\in\partial K$ and $u\in \sphere$ be such that $\nu_K(x)$ is unique and $\langle u,\nu_K(x)\rangle\ne0$.  If the endpoint of the chord
$K_t\cap(x+\mathbb Ru)$ corresponding to $x$ is
$x_t=x+\alpha_tu$, define its first-order outward boundary
displacement coefficient by
\begin{align}\label{coefficient}
 \mathcal D[K_\bullet](x)
 :=
\langle u,\nu_K(x)\rangle
 \lim_{t\to0^{+}}\frac{\alpha_t}{t},
\end{align}
provided the limit exists and is independent of the chosen direction
$u$. Note that two points on the
same flat face of $K$ have the same outer normal, but they may move at
different speeds, while the derivative of the support function provides only
one value for that normal direction. This is the reason to use the
pointwise definition \eqref{coefficient}. With this notation, we are in a position to prove the following lemma. A closely related variational formula has been proved in \cite{LXYZ} for the  Wulff shape  of $h_K+tg$, where $g:\sphere\to\R$ is a continuous function. However, as explained above, this formula is not enough for our purpose.

\begin{lemma}\label{body}
Let $K\in\mathcal K^n$ and let $K_t\in\mathcal K^n$ satisfy \eqref{one-side-deformation}.  If $ \mathcal D[K_\bullet](x)$ is well-defined for almost every $x\in\partial K$, then
\begin{equation}\label{eq:nonsmooth-transport-general0}
\lim_{t\to0^+}\frac{\Is(K_t)-\Is(K)}{t}
 = \int_{\partial K}\mathcal D[K_\bullet](x)H_s(K,x)\,
 d\mathcal H^{n-1}(x).
\end{equation}
\end{lemma}

\begin{proof}
Write $D(x)=\mathcal D[K_\bullet](x)$. First let $n=1$, i.e.,
$K=[a,b]$ and $K_t=[a_t,b_t]$. Moreover, $D$ is defined at both endpoints, and by   \eqref{coefficient}, one has
$$
 D(a)=\lim_{t\to0^+}\frac{a-a_t}{t},
 \ \ \mathrm{and} \ \
 D(b)=\lim_{t\to0^+}\frac{b_t-b}{t},
$$
and hence the length $\ell_t=b_t-a_t$ has right derivative $D(a)+D(b)$ at
$t=0$. By \eqref{eq:perimeter-chord-identity} and
\eqref{eq:nonsmooth-ray-curvature},  we have
$$
\Is(K_t)=\frac{2\ell_t^{1-s}}{s(1-s)},
 \ \ \mathrm{and} \ \
 H_s(K,a)=H_s(K,b)=\frac{2}{s\ell_0^s}.
$$
 Therefore,
$$
 \lim_{t\to0^+}\frac{\Is(K_t)-\Is(K)}{t}
 =\frac{2}{s\ell_0^s}\bigl(D(a)+D(b)\bigr)
 =\int_{\partial K}D(x)H_s(K,x)\,d\mathcal H^0(x),
$$
which is  \eqref{eq:nonsmooth-transport-general0} for $n=1$.

Assume now that $n\ge2$. Without loss of generality, assume $\rho B_2^n\subset K$ for some
$\rho>0$ and hence,  $h_K\ge\rho$. Let $c=\frac{\lambda}{\rho}$. Then, for $0\leq t<t_0$,
$$
 K\subset K_t\subset K+t\lambda B_2^n\subset (1+ct)K.
$$  For $u\in\sphere$,
$z\in u^\perp$, and sufficiently small $t>0$, let
\begin{align*}
 Q_t(z,u) =\frac{X_{K_t}(z,u)^{1-s}-X_K(z,u)^{1-s}}{t} \ \ \mathrm{and} \ \
 G_t(z,u) =\frac{X_{(1+ct)K}(z,u)^{1-s}-X_{(1-ct)K}(z,u)^{1-s}}{t}.
\end{align*} Clearly,  $0\le Q_t\le G_t$. By \cite[Lemma~5.4 and (5.9)]{LXYZ}, there is an integrable
function $G$ such that $G_t(z,u)\to G(z,u)$ as $t\to0^+$
for almost every $u\in\sphere$ and almost every $z\in u^\perp$.
Moreover,
\begin{align}
    \label{dom-part-G}  \lim_{t\to0^+}\int_{\sphere}\int_{u^\perp}
 G_t(z,u)\,dz\,du  = \int_{\sphere}\int_{u^\perp}G(z,u)\,dz\,du.
\end{align}

We now compute the limit of $Q_t$. Let $u\in\sphere$. A boundary point of $K$ is said to be {\it good}
if it has a unique outer normal and $D$ is defined there. Let $N$ be the set of boundary points of $K$ which are not good. Then
$\mathcal H^{n-1}(N)=0$, and hence $\mathcal H^{n-1}(N|u^\perp)=0$. That is, for almost every $z\in u^\perp$, the line
$z+\R u$ does not intersect $N$. For $z\in \operatorname{int}(K|u^\perp)$,  one has
$$ (z+\R u)\cap K=[x_z^-,x_z^+]\ \ \mathrm{and} \ \ x_z^+-x_z^-=X_K(z,u)\,u.
$$ For almost every such $z$, both $x_z^{-}$ and $x_z^+$ are {\it good}, with outer
normals $\nu_z^-$ and $\nu_z^+$. Moreover, both
$\langle u,\nu_z^+\rangle$ and $\langle u,\nu_z^-\rangle$ are
nonzero, as $z\in \operatorname{int}(K|u^\perp)$.  Note that the  endpoints of the chord of $K_t$ are
$x_z^++\alpha_{t,z}^+u$ and $x_z^-+\alpha_{t,z}^-u$. By \eqref{coefficient},  one has
\begin{align*}
 \lim_{t\to0^+}\frac{\alpha_{t,z}^+}{t}
  =\frac{D(x_z^+)}{\langle u,\nu_z^+\rangle}\ \ \mathrm{and} \ \
 \lim_{t\to0^+}\frac{\alpha_{t,z}^-}{t}
  =\frac{D(x_z^-)}{\langle u,\nu_z^-\rangle}.
\end{align*}
Together with  $X_K(z,u)>0$,  $X_{K_t}(z,u)-X_K(z,u)= \alpha_{t,z}^+-\alpha_{t,z}^-$, and the chain rule, one gets
\begin{align}
  \label{def-Q-z-u}
 \lim_{t\to0^+}Q_t(z,u)
 =(1-s) X_K(z,u)^{-s}
 \left(
 \frac{D(x_z^+)}{\langle u,\nu_z^+\rangle}
 -\frac{D(x_z^-)}{\langle u,\nu_z^-\rangle}
 \right)
 =:Q(z,u).
\end{align} Assume now that $z\notin K|u^\perp$. As $K|u^\perp$ is compact and
$$\big((1+ct)K\big)|u^\perp=(1+ct)\,(K|u^\perp)\longrightarrow K|u^\perp
$$ in the Hausdorff metric as $t\to0^+$, there exists
$t_z>0$ such that $z\notin \big((1+ct)K\big)|u^\perp$ for all $0<t<t_z$. Hence, $Q_t(z,u)=0$ for $0<t<t_z$, and we let $Q(z, u)=0$ for $z\notin K|u^\perp$. As the boundary of $K|u^\perp$
has measure zero in $u^\perp$, one gets that, for each $u$, $Q_t(z,u)\to Q(z,u)$ for almost every
$z\in u^\perp$. Letting $t\to0^+$ in $0\le Q_t\le G_t$, one gets $0\le Q\le G$ almost everywhere. It then follows from \eqref{dom-part-G} and the
generalized dominated convergence theorem that
$$ \lim_{t\to0^+}\int_{\sphere}\int_{u^\perp} Q_t(z,u)\,dz\,du =
 \int_{\sphere}\int_{u^\perp}Q(z,u)\,dz\,du.$$

Note that both $x_z^+$ and $x_z^-$ are projected onto $z$.
It follows from \eqref{def-Q-z-u} and the area formula for
orthogonal projection that, for almost every $u\in\sphere$,
\begin{align*}
 \int_{u^\perp}Q(z,u)\,dz
 &=(1-s)
 \int_{\{x\in\partial K:\,\langle u,\nu_K(x)\rangle\ne0\}}
 D(x)X_K(x,u)^{-s}\,d\mathcal H^{n-1}(x)\\
 &=(1-s)
 \int_{\partial K}D(x)X_K(x,u)^{-s}\,d\mathcal H^{n-1}(x),
\end{align*}
where the second equality follows from Tonelli's theorem,
since, for each $x\in\partial K$ with a unique outer normal,
the directions $u$ satisfying $\langle u,\nu_K(x)\rangle=0$
form a set of spherical measure zero. Together with
\eqref{eq:perimeter-chord-identity}, \eqref{eq:nonsmooth-ray-curvature},  the convergence of the
integrals of $Q_t$, and Tonelli's theorem,  we have
\begin{align*}
 \lim_{t\to0^+}\frac{\Is(K_t)-\Is(K)}{t} &= \lim_{t\to0^+} \frac{1}{s(1-s)}
   \int_{\sphere}\int_{u^\perp}Q_t(z,u)\,dz\,du \\
 &=\frac{1}{s(1-s)}
   \int_{\sphere}\int_{u^\perp}Q(z,u)\,dz\,du\\
 &=\frac1s \int_{\sphere} \left(\int_{\partial K}D(x)
   X_K(x,u)^{-s} \,d\mathcal H^{n-1}(x) \right) \,du\\ &=\frac1s\int_{\partial K}D(x)
   \left(\int_{\sphere}X_K(x,u)^{-s}\,du\right)
   \,d\mathcal H^{n-1}(x)\\
 &=\int_{\partial K}\mathcal D[K_\bullet](x)H_s(K,x)\,d\mathcal H^{n-1}(x).
\end{align*} This completes the proof.
\end{proof}

\section{The nonlocal energy  of log-concave functions}
\label{nonlocal-logconcave}
 Let $0<s<1$ and  $f\in\LC$.  The  nonlocal  energy of $f$ is defined as
\begin{align*}
\Is(f)=\int_{\Rn}\int_{\Rn}\frac{|f(x)-f(y)|}{|x-y|^{n+s}}dxdy.
\end{align*} It is easily checked that, for any $c>0$ and $x_0\in\Rn$,
\begin{align}\label{scal}
\Is(cf)=c \Is(f)\quad \text{and}\quad \Is(f(\cdot+x_0))=\Is(f).
\end{align} It follows from the layer-cake representation and Tonelli's theorem that
\begin{align}\label{co-area}
\Is(f) =2\int_0^{\infty}\Is(\{f\geq \tau\})\, d\tau.
\end{align} See e.g., \cite[(16)]{HL25} and \cite{Vis90} for more details.

Applying \eqref{co-area} to $e^{-b|x|-c}$ for $b>0$ and $c\in\R$, we get
\begin{align}\label{gaussfunction}
 \Is(e^{-b|\cdot|-c})
 &=2e^{-c}\int_0^1\Is\left((b^{-1}\log(1/t))B_2^n\right)\,dt\nonumber\\
 &=2e^{-c}\Is(B_2^n)b^{s-n}   \int_0^1\bigl(\log(1/t)\bigr)^{n-s}\,dt\nonumber\\
 &=2e^{-c}\Is(B_2^n)b^{s-n}
   \int_0^\infty r^{n-s}e^{-r}\,dr\nonumber\\
 &=2e^{-c}\Is(B_2^n)b^{s-n}\Gamma(n-s+1).
\end{align}

We next list some basic properties of $\Is(f)$.

\begin{lemma}\label{mon}
Let $0<s<1$ and $f,g\in\LC$. Then
$\Is(f)\le\Is(g)$ whenever $f\le g$, and $0<\Is(f)<\infty$.
\end{lemma}

\begin{proof} Let  $f,g\in\LC$ and $t>0$. Then, both $\{f\ge t\}$ and $\{g\ge t\}$ are compact and convex. It follows from $f\leq g$ and \eqref{eq:perimeter-monotone} that  $\{f\ge t\}\subseteq\{g\ge t\}$ and $\Is(\{f\ge t\})\le\Is(\{g\ge t\})$. Formula \eqref{co-area} implies the monotonicity of $\Is$ on $\LC$. Together with \eqref{In.CF13-11} and \eqref{gaussfunction}, one gets
$$ \Is(f)\le\Is(e^{-b|\cdot|-c})<\infty.$$

We claim that $\Is(f)>0$. Otherwise, $\Is(f)=0$ and
$$
 f(x)=f(y) \ \  \text{for almost every }(x,y)\in\Rn\times\Rn.
$$  Fubini's theorem implies that, for almost every fixed $y\in\Rn$, $f(x)=f(y)$ holds for almost every $x\in\Rn$. Choosing one such $y_0$, one has
$$
 f(x)=f(y_0)
 \quad\text{for almost every }x\in\Rn.
$$  This means that  $f$ is a constant almost everywhere. As $f$ is
integrable on $\Rn$, this constant must be zero,
which contradicts $\int_{\Rn}f\,dx>0$. Therefore, $\Is(f)>0$.
\end{proof}

 \begin{lemma} \label{prop:basic-section3}
Let $f\in\LC$ and $a>0$. Define $(f\circ a)(x)=f(ax)$. Then
\begin{align}
\Is(f\circ a)&=a^{s-n}\Is(f). \label{eq:dilation-section3}
\end{align}
\end{lemma}
\begin{proof}
By the substitution $\tilde x=ax$ and $\tilde y=ay$, it yields
\begin{align*}
\Is(f\circ a)&=\int_{\Rn}\int_{\Rn}\frac{|f(ax)-f(ay)|}{|x-y|^{n+s}}\,dx\,dy\\
&=a^{s-n}\int_{\Rn}\int_{\Rn}\frac{|f(\tilde x)-f(\tilde y)|}{|\tilde x-\tilde y|^{n+s}}\,d\tilde x\,d\tilde y=a^{s-n}\Is(f).
\end{align*}
This proves \eqref{eq:dilation-section3}.
	\end{proof}

\begin{lemma} \label{lem:log-layer-section3}
Let $f=e^{-\varphi}\in\LC$. Then
\begin{equation}\label{eq:log-layer-section3}
\int_0^\infty \Is(\{f\geq t\})(1+|\log t|)\,dt<\infty.
\end{equation}
\end{lemma}
\begin{proof}
 By \eqref{In.CF13-11},  one has $f(x)\leq e^{-b|x|-c}$.  Hence,
$\{f\geq t\}=\emptyset$ for $t>e^{-c}$. For $0<t\leq e^{-c}$, we infer that
$$
\{f\geq t\}\subseteq \left\{x:|x|\leq b^{-1}\log\Big(\frac{e^{-c}}{t}\Big)\right\}.
$$
By \eqref{eq:perimeter-monotone} and $\Is(\lambda E)=\lambda^{n-s}\Is(E)$ for $\lambda>0$, one gets
$$
\Is(\{f\geq t\})\leq\Is(B_2^n)b^{-(n-s)}\left(\log \Big(\frac{e^{-c}}{t}\Big)\right)^{n-s}.
$$
Consequently,
$$
\int_0^\infty \Is(\{f\geq t\})(1+|\log t|)\,dt\leq\Is(B_2^n)b^{-(n-s)}\int_0^{e^{-c}}\left(\log \Big(\frac{e^{-c}}{t}\Big)\right)^{n-s}(1+|\log t|)\,dt.
$$
By the substitution $t=e^{-c-r}$, the last integral equals $e^{-c}$ times
the left-hand side of
\begin{align*}
\int_0^\infty r^{n-s}(1+|r+c|)e^{-r}\,dr\leq \int_0^\infty r^{n-s}(1+r+|c|)e^{-r}\,dr<\infty.
\end{align*}
This proves \eqref{eq:log-layer-section3}.
\end{proof}

We now introduce the density appearing in the first integral of \eqref{eq:general-main}. For $f\in\LC$, $x\in\Rn$ and $\varepsilon>0$,  let
\begin{align}\label{eq:truncated-densities}
 I_{s,\varepsilon}(f,x)
 =\int_{\Rn\setminus B_\varepsilon(x)}
 \frac{\operatorname{sgn}(f(x)-f(y))}{|x-y|^{n+s}}\,dy
 \ \ \mathrm{and}\ \
 \mathcal I_{s,\varepsilon}(f)
 =\iint_{\{|x-y|>\varepsilon\}}
 \frac{|f(x)-f(y)|}{|x-y|^{n+s}}\,dx\,dy,
\end{align} where $\operatorname{sgn}$ denotes the sign function, i.e., $\operatorname{sgn}(t)=\frac{|t|}{t}$ for $t\neq 0$ and $\operatorname{sgn}(0)=0$.  Let
\begin{align}\label{cauchy}
 I_s(f,x)=\lim_{\varepsilon\to0^+}I_{s,\varepsilon}(f,x)
 ={\rm p.v.} \int_{\Rn}\frac{{\rm sgn}(f(x)-f(y))}{|x-y|^{n+s}}\,dy,
\end{align}
whenever the limit exists in $[-\infty,+\infty]$.

We are in a position to prove the following proposition. For $f=e^{-\varphi}\in\LC$, let  \begin{align} \label{def-r-f-p-f} r_f=\min_{\Rn}\varphi \ \ \mathrm{and}\ \ P_f=\{x\in\Rn:\varphi(x)=r_f\}.\end{align} As  $r_f=\min_{\Rn}\varphi$ is finite, one has
$ P_f\subseteq K_f.$
Moreover, $P_f=\{\varphi\le r_f\}$ and is closed by the lower
semicontinuity of $\varphi$. Hence, $
 \operatorname{int}(K_f\setminus P_f)
 =(\operatorname{int}K_f)\setminus P_f.
$

\begin{proposition}
\label{prop:density-is-level-curvature}
The following statements hold for $f=e^{-\varphi}\in\LC$.

\vskip 2mm
\noindent i) Let $x\in\operatorname{int}(K_f)\setminus P_f$
be a point at which $\varphi$ is differentiable. Then
$\nabla\varphi(x)\ne o$ and
$$
 E_x=\Big\{y:f(y)\ge f(x)\Big\}=\Big\{y:\varphi(y)\le\varphi(x)\Big\}
$$
is a convex body with $x\in\partial E_x$. It is contained in the
supporting halfspace
$$\mathbb{H}^{-}_x=\Big\{y:\langle\nabla\varphi(x),y-x\rangle\le0 \Big\}.$$ Moreover, for every $\varepsilon>0$,
\begin{equation}\label{eq:radial-halfspace-identity}
 I_{s,\varepsilon}(f,x)=H_{s,\varepsilon}(E_x,x)
 =2\int_{(\mathbb{H}^{-}_x\setminus E_x)\setminus B_\varepsilon(x)}
 \frac{dy}{|x-y|^{n+s}}\ge0.
\end{equation}
Consequently,
\begin{equation}\label{eq:density-level-curvature}
 I_s(f,x)=H_s(E_x,x)
 =2\int_{\mathbb{H}^{-}_x\setminus E_x}
 \frac{dy}{|x-y|^{n+s}}\in[0,+\infty].
\end{equation}

\noindent ii) If $x\in\operatorname{int}P_f$, then for every
$\varepsilon>0$,
\begin{equation}\label{eq:radial-halfspace-identity-2}
 I_{s,\varepsilon}(f,x)
 =\int_{P_f^c\setminus B_\varepsilon(x)}
 \frac{dy}{|x-y|^{n+s}} \ \ \mathrm{and} \ \
 I_s(f,x)=\int_{P_f^c}\frac{dy}{|x-y|^{n+s}}\in(0,\infty).
\end{equation}

\noindent iii) For almost every $x\in\operatorname{int}K_f$,  one has
$0\le I_{s,\varepsilon}(f,x)\uparrow I_s(f,x)<\infty$  as
$\varepsilon\downarrow0$. Moreover,
\begin{equation}\label{eq:automatic-amplitude-density}  \Is(f)=
 2\int_{\operatorname{int}K_f} f(x)I_s(f,x)\,dx.
\end{equation}
\end{proposition}

\begin{proof} We first prove i). Let $x\in\operatorname{int}(K_f)\setminus P_f$
be a point at which $\varphi$ is differentiable. If $\nabla\varphi(x)=o$, the convexity yields that, for all $y\in \Rn$,
 \begin{align}
     \varphi(y)-\varphi(x)\geq
 \langle\nabla\varphi(x),y-x\rangle,\label{sub-gradient-inequality}
 \end{align}
  and hence
$\varphi(y)\ge\varphi(x)$.
Hence, $x\in P_f$ as $x$ minimizes $\varphi$. This is a contradiction, which implies  $\nabla\varphi(x)\ne o$. Moreover,  $\varphi(x)>r_f$.

Clearly, $E_x$ is closed and convex, and it is bounded by
\eqref{In.CF13-11}. We now show that $E_x$ has nonempty interior. Let
$x_f\in P_f$. As  $x\in\operatorname{int}K_f$,  there exists
$\delta>0$ such that $B_\delta(x)\subset K_f$. For $0<t<1$,
let $z_t=(1-t)x_f+tx$. By the convexity of $K_f$,  it holds
$$
 B_{t\delta}(z_t)=(1-t)x_f+tB_\delta(x)\subset K_f,
$$ and hence $z_t\in\operatorname{int}K_f$. As  $\varphi$ is convex, one gets
$$
 \varphi(z_t)\le (1-t)\varphi(x_f)+t\varphi(x)
 =(1-t)r_f+t \varphi(x)<\varphi(x).
$$ The continuity of  $\varphi$  on
$\operatorname{int}K_f$ implies the existence of a sufficiently small ball  centered
at $z_t$ contained in $\{\varphi<\varphi(x)\}\subset E_x$.
 Hence, $E_x$ has nonempty interior and is a convex body. Following the definition of $E_x$ and   \eqref{sub-gradient-inequality}, one has $E_x\subset\mathbb{H}^{-}_x$,   $x\in\partial E_x$, and $x\in\partial\mathbb{H}^{-}_x$.

We  claim that the level set $L_{\varphi}(x)=\{y: \varphi(y)=\varphi(x)\}$ has Lebesgue measure  zero. To this end, let
$x_f\in P_f$. If $\varphi(y)=\varphi(x)$ and $\eta>1$,  it follows from the convexity of $\varphi$ that
\begin{align*}
  \varphi\bigl(x_f+\eta(y-x_f)\bigr)
 &\ge \varphi(x)+(\eta-1)(\varphi(x)-r_f)>\varphi(x).
\end{align*}
Hence, every ray from $x_f$ meets $L_{\varphi}(x)$ at most once, and our claim follows from the polar coordinates centered at $x_f$.
For $y\notin L_{\varphi}(x)$, it is easy to see that
$$
 \operatorname{sgn}(f(x)-f(y))
 =\mathbf 1_{E_x^c}(y)-\mathbf 1_{E_x}(y).
$$ Hence, for every $\varepsilon>0$,
\begin{align*}
I_{s,\varepsilon}(f,x)
&=\int_{\Rn\setminus B_\varepsilon(x)}
  \frac{\operatorname{sgn}(f(x)-f(y))}{|x-y|^{n+s}}\,dy\\
&=\int_{\Rn\setminus B_\varepsilon(x)}
  \frac{\mathbf 1_{E_x^c}(y)-\mathbf 1_{E_x}(y)}{|x-y|^{n+s}}\,dy  =H_{s,\varepsilon}(E_x,x),
\end{align*}
where the last equality follows from Definition \ref{def:level-fractional-curvature}. This proves the first equality in
\eqref{eq:radial-halfspace-identity}. The second identity in \eqref{eq:radial-halfspace-identity} is a direct consequence of Lemma~\ref{lem:halfspace-curvature}
applied to $E_x$ and its supporting halfspace $\mathbb{H}^{-}_x$.
Finally, \eqref{eq:density-level-curvature} follows from the monotone convergence theorem.

We now prove ii). Let $x\in\operatorname{int}P_f$, which implies $f(x)=\max f$. If $y\in P_f^c$, one has $f(y)<f(x)$ and hence
$\operatorname{sgn}(f(x)-f(y))=\mathbf 1_{P_f^c}(y)$. Moreover, $\operatorname{sgn}(f(x)-f(y))=0$ for $y\in P_f$. Hence,
$$
I_{s,\varepsilon}(f,x)
=\int_{P_f^c\setminus B_\varepsilon(x)}
  \frac{dy}{|x-y|^{n+s}}.
$$ As $x\in\operatorname{int}P_f$, the distance from $x$ to $P_f^c$ satisfies
$d:=\operatorname{dist}(x,P_f^c)>0$. Hence,   $B_\varepsilon(x)\cap P_f^c=\emptyset$ for $0<\varepsilon<d$, and
\begin{align}\label{eq:kernel-tail}
I_s(f,x)=\int_{P_f^c}\frac{dy}{|x-y|^{n+s}}\leq \int_{\{|x-y|\ge d\}}\frac{dy}{|x-y|^{n+s}} =n\omega_n \int_d^\infty r^{-1-s}\,dr
=\frac{n\omega_n}{s\,d^s}<\infty.
\end{align} As $P_f$ is bounded, $P_f^c$ has positive Lebesgue measure, and hence $I_s(f,x)>0$.

To prove iii), we note that the set
$P_f\setminus\operatorname{int}P_f$ has Lebesgue measure zero, since $P_f$ is convex.  Together with the fact that  $\varphi$ is differentiable almost everywhere in
$\operatorname{int}K_f$, it follows from  parts i) and ii) that, for almost
every $x$ in $\operatorname{int}K_f$,   $I_{s,\varepsilon}(f,x)$ are
nonnegative and increase to $I_s(f,x)\in[0,+\infty]$ as
$\varepsilon\to0^{+}$.

Let $\varepsilon>0$ and $D_\varepsilon=\{(x,y)\in\Rn\times\Rn:|x-y|>\varepsilon\}$. By Tonelli's theorem and \eqref{eq:kernel-tail}, one has
\begin{align*}
\iint_{D_\varepsilon}
  \frac{f(x)}{|x-y|^{n+s}}\,dx\,dy=\iint_{D_\varepsilon}
  \frac{f(y)}{|x-y|^{n+s}}\,dx\,dy =\frac{n\omega_n}{s\varepsilon^s}
  \int_{\Rn}f(y)\,dy<\infty.
\end{align*}   Together with the symmetry in $x$ and $y$, one gets
\begin{align*}
 \iint_{D_\varepsilon}\!\!\!\!\!
  \frac{f(y)\operatorname{sgn}(f(x)\!-\!\!f(y))}{|x-y|^{n+s}}\,dx\,dy
\! =\! \!\! \iint_{D_\varepsilon}\!\!\!\!\!
  \frac{f(x)\operatorname{sgn}(f(y)\!-\! \!f(x))}{|x-y|^{n+s}}\,dx\,dy\! =\!\!  -\!\!\iint_{D_\varepsilon}\!\!\!\!\!
  \frac{f(x)\operatorname{sgn}(f(x)\!-\!\!f(y))}{|x-y|^{n+s}}\,dx\,dy.
\end{align*} It follows from  Fubini's theorem that
\begin{align*}
\mathcal I_{s,\varepsilon}(f)
 &=\iint_{D_\varepsilon}
  \frac{(f(x)-f(y))\operatorname{sgn}(f(x)-f(y))}
       {|x-y|^{n+s}}\,dx\,dy\\
&=2\iint_{D_\varepsilon}
  \frac{f(x)\operatorname{sgn}(f(x)-f(y))}{|x-y|^{n+s}}\,dx\,dy\\&=2\int_{\Rn} f(x)
  \left(\int_{\Rn\setminus B_\varepsilon(x)}
    \frac{\operatorname{sgn}(f(x)-f(y))}{|x-y|^{n+s}}\,dy\right)dx\\
&=2\int_{\operatorname{int}K_f} f(x)I_{s,\varepsilon}(f,x)\,dx,
\end{align*}
where the last equality follows from the facts that   $f=0$ on $K_f^c$ and $\partial K_f$ has Lebesgue measure zero. As $\varepsilon\to0^{+}$, the monotone
convergence theorem implies $\mathcal I_{s,\varepsilon}(f)\uparrow\Is(f)$. Hence, \eqref{eq:automatic-amplitude-density} follows after applying the monotone convergence theorem, due to the fact that
$0\le I_{s,\varepsilon}(f,x)\uparrow I_s(f,x)$ for almost every
$x\in\operatorname{int}K_f$.
\end{proof}

It follows from Proposition~\ref{prop:density-is-level-curvature}  part iii) and   $\Is(f)<\infty$
by Lemma~\ref{mon} that $fI_s(f,\cdot)$ is integrable on
$\operatorname{int}K_f$ and hence $I_s(f,\cdot)$ is finite
almost everywhere. That is, for
every $f\in\LC$,
$2fI_s(f,\cdot)\,dx$ is a finite positive measure on
$\operatorname{int}K_f$ with total mass $\Is(f)$.

We now discuss the level sets of $f$ and the
boundary density in the first variation. For $f=e^{-\varphi}\in\LC$,
write
\begin{equation}\label{eq:level-notation}
 E_r=\{x\in\Rn:\varphi(x)\le r\}\ \ \mathrm{for} \ \  r\in\R.
\end{equation} In this notation, the set $E_x$ in
Proposition~\ref{prop:density-is-level-curvature} is $E_{\varphi(x)}$.
Moreover, the proof of that proposition shows that $E_r$ is a convex
body for every $r>r_f$, where $r_f=\min_{\Rn}\varphi$. For $r>r_f$, define two disjoint subsets of $\partial E_r$ by
\begin{align}
\Gamma_r
&=\big\{x\in\operatorname{int}K_f:
    \varphi(x)=r,\ \varphi\text{ is differentiable at }x\big\},
\label{eq:interior-level-part}\\
\Sigma_r
&=\big\{x\in\partial K_f:\varphi(x)<r\big\}.
\label{eq:boundary-level-part}
\end{align}
Indeed, if $x\in\Gamma_r$, then
$x\in\operatorname{int}K_f\setminus P_f$ and $E_x=E_r$, where $P_f$ is defined in \eqref{def-r-f-p-f}. Since $\varphi$ is differentiable at $x$, part~i) of
Proposition~\ref{prop:density-is-level-curvature} yields
$x\in\partial E_r$ and $\nabla\varphi(x)\ne o$.
The inclusion $\Sigma_r\subset\partial E_r$ follows from
$\Sigma_r\subset E_r\cap\partial K_f$ and $E_r\subset K_f$.
On the set $E_{r_f}=P_f$,
$f$ attains its maximum. Note that the set $P_f$ may have positive Lebesgue measure
and will be treated separately.

We now define the boundary density. By \eqref{eq:prelim-segment-limit}, one has, for every
$x_0\in\operatorname{int}K_f$ and $x\in\partial K_f$,
 \begin{align} \label{bound}
\varphi(x)
 =\lim_{\lambda\to1^-}
  \varphi((1-\lambda)x_0+\lambda x) \ \ \mathrm{and} \ \
f(x)
=\lim_{\lambda\to1^-}
  f((1-\lambda)x_0+\lambda x).
\end{align}
For $x\in\partial K_f$, let
\begin{equation}\label{eq:level-boundary-density}
b_s(f,x)
=2\int_{\varphi(x)}^\infty e^{-r}H_s(E_r,x)\,dr
=2\int_0^{f(x)}H_s(\{f\geq\tau\},x)\,d\tau,
\end{equation}
where the second equality follows from the change of variables
$\tau=e^{-r}$. We also let $b_s(f,x)=0$ when $f(x)=0$. Here,
$H_s(E_r,x)\in[0,+\infty]$ is well defined by
Lemma~\ref{lem:halfspace-curvature}, as $x\in\Sigma_r\subset\partial E_r$
whenever $r>\varphi(x)$. To show that $b_s(f,\cdot)$ is Borel measurable on $\partial K_f$,
first note that, for each $\varepsilon>0$, the map
$(r,x)\mapsto H_{s,\varepsilon}(E_r,x)$ is Borel measurable.
On the Borel set
\[
A=\{(r,x)\in\R\times\partial K_f:\varphi(x)<r\},
\]
we have  $x\in\partial E_r$, and hence
\[
H_s(E_r,x)
=\lim_{j\to\infty}H_{s,\frac{1}{j}}(E_r,x)
\in[0,+\infty].
\] Let $\widetilde H(r,x)=H_s(E_r,x)$ on $A$ and $\widetilde H(r,x)=0$ elsewhere. Then the nonnegative Borel function $\widetilde H$ satisfies the following identity:
\[
b_s(f,x)=2\int_{\R}e^{-r}\widetilde H(r,x)\,dr
\ \ \text{for every }x\in\partial K_f.
\]
If $\varphi(x)=+\infty$, both sides are zero. By
Tonelli's theorem,  $b_s(f,\cdot)$ is  Borel measurable.

Similarly, $I_{s,\varepsilon}(f,\cdot)$ is Borel measurable for
every $\varepsilon>0$. Hence,
$\limsup_{j\to\infty}I_{s,1/j}(f,\cdot)$ is Borel measurable
and agrees with $I_s(f,\cdot)$ wherever the principal value exists.

\begin{proposition}\label{prop:level-form}
Let $f=e^{-\varphi}\in\LC$. The following statements hold.

\vskip 2mm
\noindent i) For almost every $r>r_f$, one has
 \begin{align} \label{eq:level-boundary-decomposition}
 & \mathcal H^{n-1}\bigl(\partial E_r\setminus
 (\Gamma_r\cup\Sigma_r)\bigr)=0, \\
 \label{eq:level-normals-G}
 &\nu_{E_r}(x)=\frac{\nabla\varphi(x)}{|\nabla\varphi(x)|}\ \ \text{for every }x\in\Gamma_r,\\
 &\nu_{E_r}(x)=\nu_{K_f}(x) \ \ \text{for $\mathcal H^{n-1}$-almost every }x\in\Sigma_r. \label{eq:level-normals-S}
 \end{align}

\vskip 2mm
\noindent ii) For every Borel function $h:\Rn\to[0,\infty]$,
\begin{align}\label{eq:level-form-interior} \int_{\operatorname{int}(K_f)\setminus P_f}
 h(\nabla\varphi(x))f(x)I_s(f,x)\,dx =\int_{r_f}^\infty e^{-r}\int_{\Gamma_r}
 \frac{h(\nabla\varphi(x))}{|\nabla\varphi(x)|}
 H_s(E_r,x)\,d\mathcal H^{n-1}(x)\,dr.
 \end{align}
For every Borel function $\vartheta:\sphere\to[0,\infty]$,
\begin{align}\label{eq:level-form-boundary} \int_{\partial K_f}\vartheta(\nu_{K_f}(x))b_s(f,x)\,
 d\mathcal H^{n-1}(x)=2\int_{r_f}^\infty e^{-r}\int_{\Sigma_r}
 \vartheta(\nu_{E_r}(x))H_s(E_r,x)\,d\mathcal H^{n-1}(x)\,dr.
 \end{align}

\vskip 2mm
\noindent iii) If $h:\Rn\to[0,\infty)$ is Borel and positively
homogeneous of degree one, then
\begin{align}
 &2\int_{\operatorname{int}K_f}
 h(\nabla\varphi(x))f(x)I_s(f,x)\,dx
 +\int_{\partial K_f}h(\nu_{K_f}(x))b_s(f,x)\,
 d\mathcal H^{n-1}(x)
 \nonumber\\
 &\qquad=2\int_{r_f}^\infty e^{-r}\int_{\partial E_r}
 h(\nu_{E_r}(x))H_s(E_r,x)\,d\mathcal H^{n-1}(x)\,dr.
 \label{eq:level-form-homogeneous}
\end{align}
\end{proposition}

\begin{proof} Let $N_\varphi=\big\{x\in \operatorname{int}(K_f):  \varphi \ \mathrm{is\ not\ differentiable}\big\},$ which has Lebesgue measure zero. By the fact that the function $\varphi$ is locally Lipschitz on $\operatorname{int}(K_f)$,   we can
apply the coarea formula on  open sets $\Omega_j$ with compact closure in $\operatorname{int}(K_f)$ for $j\geq 1$, where $\Omega_j\subset \Omega_{j+1}$ for each $j\geq 1$ and $\cup_{j=1}^{\infty} \Omega_j=\operatorname{int}(K_f). $
Together with the monotone convergence theorem, the following coarea formula holds for any nonnegative measurable function $g$ on $\operatorname{int}(K_f)$:
\begin{equation}\label{eq:coarea-local}
 \int_{\operatorname{int}(K_f)}g(x)|\nabla\varphi(x)|\,dx
 =
 \int_{\R}\int_{\operatorname{int}(K_f)\cap\{\varphi=r\}}g(x)\,
 d\mathcal H^{n-1}(x)\,dr.
\end{equation}
We first prove i). Let $r>r_f$ and $x\in\partial E_r$. As $E_r$ is closed and
$E_r\subset K_f$,  hence $x\in K_f$ and $\varphi(x)\le r$. If
$x\in\operatorname{int}(K_f)$, then $\varphi(x)=r$. Otherwise, $\varphi(x)<r$ and the continuity of $\varphi$ imply $x\in\operatorname{int}E_r$, a contradiction. From  \eqref{eq:interior-level-part},  we infer that    $x\in\Gamma_r$
unless $x\in N_\varphi$. If $x\in\partial K_f$ and $\varphi(x)<r$,
then $x\in\Sigma_r$ by \eqref{eq:boundary-level-part}. The remaining case is $x\in\partial K_f$ with $\varphi(x)=r$.
Therefore,
$$
 \partial E_r\setminus(\Gamma_r\cup\Sigma_r)
 \subset
 \bigl(N_\varphi\cap\{\varphi=r\}\bigr)
 \cup \big\{x\in\partial K_f:\varphi(x)=r \big\}.
$$
Indeed, both sets on the right-hand side have $\mathcal H^{n-1}$-measure zero for
almost every $r>r_f$. For the first set, applying the coarea formula
\eqref{eq:coarea-local} to $g=\mathbf 1_{N_\varphi}$,  it yields
\begin{align*}
    0 = \!\! \int_{\operatorname{int}(K_f)}\!\!
 \mathbf 1_{N_\varphi}(x)|\nabla\varphi(x)|\,dx =\!\! \int_{\R}\int_{\operatorname{int}(K_f)\cap\{\varphi=r\}}\!\!\!
 \mathbf 1_{N_\varphi}(x)\,d\mathcal H^{n-1}(x)\,dr
 =\!\! \int_{r_f}^{\infty} \!\! \mathcal H^{n-1}
 \bigl(N_\varphi\cap\{\varphi=r\}\bigr)\,dr,
\end{align*}
where we have used the fact that $N_\varphi$ has Lebesgue measure zero in the first equality, and $\{\varphi=r\}=\emptyset$ for $r<r_f$ in the last equality. Therefore,
$\mathcal H^{n-1}\bigl(N_\varphi\cap\{\varphi=r\}\bigr)=0$ for almost
every $r>r_f$. For the second set, it follows from Tonelli's theorem
that
\begin{align*}
    \iint_{\{(r,x)\in\R\times\partial K_f:\varphi(x)=r\}}  \,dr\,d\mathcal H^{n-1}(x)
 &= \int_{\R}\! \mathcal H^{n-1}
 \bigl(\{x\in\partial K_f:\varphi(x)\!=\! r\}\bigr)\,dr \\& =
    \int_{\partial K_f}  \int_{\{r\in\R:\ r=\varphi(x)\}}  \,dr\,
 d\mathcal H^{n-1}(x)=0,
\end{align*}
where the last equality follows from the fact that, for each
$x\in\partial K_f$, the set $\{r\in\R:r=\varphi(x)\}$ is the single
point $\varphi(x)$, or is empty when $\varphi(x)=+\infty$. Hence,
$$0=
 \int_{\R}\mathcal H^{n-1}
 \bigl(\{x\in\partial K_f:\varphi(x)=r\}\bigr)\,dr=\int_{r_f}^{\infty}\mathcal H^{n-1}
 \bigl(\{x\in\partial K_f:\varphi(x)=r\}\bigr)\,dr.
$$
This further implies that, for almost every $r>r_f$,
$$\mathcal H^{n-1}\bigl(\{x\in\partial K_f:\varphi(x)=r\}\bigr)=0.$$
This proves \eqref{eq:level-boundary-decomposition}.

For $x\in\Gamma_r$, Proposition~\ref{prop:density-is-level-curvature}~i)
implies $\nabla\varphi(x)\ne o$ and hence \eqref{eq:level-normals-G} holds, due to \cite[Theorem~23.7]{Roc70}. For $x\in\Sigma_r$, as $E_r\subset K_f$, a halfspace
supporting $K_f$ at $x$ also supports $E_r$, and their outer normal vectors coincide if both are unique. This holds at $\mathcal H^{n-1}$-almost every
point of $\Sigma_r$ and  implies \eqref{eq:level-normals-S}.

We now prove ii). Let $x\in\operatorname{int}(K_f)\setminus(P_f\cup N_\varphi)$.  By Proposition~\ref{prop:density-is-level-curvature}~i), one has $\nabla\varphi(x)\ne o$ and $I_s(f,x)=H_s(E_{\varphi(x)},x)$. Applying the coarea formula \eqref{eq:coarea-local} with
$$
 g(x)=
 \begin{cases}
 \dfrac{h(\nabla\varphi(x))f(x)I_s(f,x)}{|\nabla\varphi(x)|},
 & x\in\operatorname{int}(K_f)\setminus(P_f\cup N_\varphi),\\[4pt]
 0, & \text{otherwise},
 \end{cases}
$$ together with the fact that $N_\varphi$ has Lebesgue
measure zero, one gets
\begin{align*}
 \int_{\operatorname{int}(K_f)\setminus P_f}
 h(\nabla\varphi(x))f(x)I_s(f,x)\,dx
 &=\int_{\operatorname{int}(K_f)\setminus(P_f\cup N_\varphi)}
 h(\nabla\varphi(x))f(x)I_s(f,x)\,dx\\
 &=\int_{\operatorname{int}(K_f)}g(x)|\nabla\varphi(x)|\,dx\\
 &=\int_{\R}\int_{\operatorname{int}(K_f)\cap\{\varphi=r\}}g(x)\,
 d\mathcal H^{n-1}(x)\,dr\\
 &=\int_{r_f}^\infty e^{-r}\int_{\Gamma_r}
 \frac{h(\nabla\varphi(x))}{|\nabla\varphi(x)|}
 H_s(E_r,x)\,d\mathcal H^{n-1}(x)\,dr.
\end{align*} In the last equality, we have used
$$
 \Big\{x\in\operatorname{int}(K_f):\varphi(x)=r\Big\}
 \setminus(P_f\cup N_\varphi)
 =
 \begin{cases}
 \Gamma_r, & r>r_f,\\
 \emptyset, & r\le r_f,
 \end{cases}
$$
together with $f(x)=e^{-r}$ and
$I_s(f,x)=H_s(E_{\varphi(x)},x)=H_s(E_r,x)$ for $x\in\Gamma_r$. This
proves \eqref{eq:level-form-interior}.

Moreover, by \eqref{eq:boundary-level-part}, \eqref{eq:level-boundary-density}, and Tonelli's theorem,  we have
\begin{align*}
 \int_{\partial K_f}\vartheta(\nu_{K_f}(x))b_s(f,x)\,
 d\mathcal H^{n-1}(x)
 &=
 \int_{\partial K_f}\vartheta(\nu_{K_f}(x))
 \left(2\int_{\varphi(x)}^\infty
 e^{-r}H_s(E_r,x)\,dr\right)d\mathcal H^{n-1}(x)\\
 &=
 2\int_{r_f}^\infty e^{-r}\int_{\Sigma_r}
 \vartheta(\nu_{K_f}(x))H_s(E_r,x)\,
 d\mathcal H^{n-1}(x)\,dr\\
 &=
 2\int_{r_f}^\infty e^{-r}\int_{\Sigma_r}
 \vartheta(\nu_{E_r}(x))H_s(E_r,x)\,
 d\mathcal H^{n-1}(x)\,dr,
\end{align*} where the last equality follows from
\eqref{eq:level-normals-S}. This proves \eqref{eq:level-form-boundary}.

To  prove iii), we  note that $\nabla\varphi=o$ almost everywhere on
$P_f\cap\operatorname{int}(K_f)$, and $h(o)=0$ by the homogeneity of $h$. Hence,
$$
 \int_{P_f\cap\operatorname{int}(K_f)}
 h(\nabla\varphi(x))f(x)I_s(f,x)\,dx=0.
$$ It follows from the homogeneity of $h$ and \eqref{eq:level-normals-G} that
$$ \frac{h(\nabla\varphi(x))}{|\nabla\varphi(x)|}
 =h(\nu_{E_r}(x))\ \ \mathrm{on}\ \ \Gamma_r.$$
Taking $\vartheta$ to be the restriction of $h$ on $\sphere$ in \eqref{eq:level-form-boundary}
and adding twice \eqref{eq:level-form-interior},  it holds
\begin{align*}
 &2\int_{\operatorname{int}(K_f)}
 h(\nabla\varphi(x))f(x)I_s(f,x)\,dx
 +\int_{\partial K_f}h(\nu_{K_f}(x))b_s(f,x)\,
 d\mathcal H^{n-1}(x)\\
 &\quad=2\int_{r_f}^\infty e^{-r}
 \left(
 \int_{\Gamma_r}h(\nu_{E_r}(x))H_s(E_r,x)\,d\mathcal H^{n-1}(x)
 +\int_{\Sigma_r}h(\nu_{E_r}(x))H_s(E_r,x)\,d\mathcal H^{n-1}(x)
 \right)dr\\
 &\quad=2\int_{r_f}^\infty e^{-r}\int_{\partial E_r}
 h(\nu_{E_r}(x))H_s(E_r,x)\,d\mathcal H^{n-1}(x)\,dr,
\end{align*} where the last equality follows from \eqref{eq:level-boundary-decomposition}. \end{proof}

\section{The first variation formula}\label{sec:variation}

In this section, we define the first variation of the nonlocal energy
of $f$ along $g$ with respect to the Asplund sum, and discuss our main
result, Theorem~\ref{thm:general-variation}, whose proof will be given
in Section~\ref{sec:proof}.

\begin{definition}\label{def=delta-f-g}
Let $0<s<1$ and let $f,g\in\LC$. The first variation of the nonlocal
energy of $f$ along $g$ with respect to the Asplund sum, denoted by
$\delta\Is(f,g)$, is defined by
\begin{align*}
 \delta\Is(f,g)
 =\lim_{t\to0^{+}}\frac{\Is(f\oplus t\bullet g)-\Is(f)}{t},
\end{align*}
provided that the above limit exists.
\end{definition}

Recall that Theorem~\ref{thm:general-variation} provides the explicit
integral expression \eqref{eq:general-main} of $\delta\Is(f,g)$ under
the condition \eqref{Riesz-condition}, where $I_s(f,\cdot)$ and
$b_s(f,\cdot)$ are the densities defined in \eqref{cauchy} and
\eqref{eq:level-boundary-density}. Condition \eqref{Riesz-condition} is the one used in
\cite[(1.9)]{FYZ}. Theorem~\ref{thm:general-variation} also holds
under the following condition: there exist $\beta_1>0$, $y_0\in\Rn$,
and $\beta_2\in\R$ such that, for all $z\in\Rn$,
\begin{equation}\label{eq:condition-affine}
 \psi^*(z)\leq\beta_1\varphi^*(z)+\langle y_0,z\rangle+\beta_2.
\end{equation}
This is \eqref{Riesz-condition} up to independent translations of $f$
and $g$, as shown in the following remark.

\begin{remark}\label{rem:translated-form}
Let $f=e^{-\varphi},g=e^{-\psi}\in\LC$ satisfy
\eqref{eq:condition-affine}. Then the conclusions of
Theorem~\ref{thm:general-variation} hold. Indeed, let $x_2\in\Rn$ be such that $\psi(x_2)<\infty$, and $x_1=\frac{x_2-y_0}{\beta_1}$. Let
$$
 \widetilde\varphi(x)=\varphi(x+x_1),\ \
 \widetilde\psi(x)=\psi(x+x_2),\ \
 \widetilde f=e^{-\widetilde\varphi}
 \ \ \mathrm{and}\ \
 \widetilde g=e^{-\widetilde\psi}.
$$
Then, for all $z\in\Rn$,
\begin{align*}
 \widetilde\varphi^*(z)
 &=\varphi^*(z)-\langle x_1,z\rangle,\\
 \widetilde\psi^*(z)
 &=\psi^*(z)-\langle x_2,z\rangle
 \leq\beta_1\varphi^*(z)+\langle y_0-x_2,z\rangle+\beta_2
 =\beta_1\widetilde\varphi^*(z)+\beta_2.
\end{align*}
Moreover, $\inf\widetilde\psi^*=-\widetilde\psi(o)=-\psi(x_2)>-\infty$.
Hence, $(\widetilde f,\widetilde g)$ satisfies \eqref{Riesz-condition}.
On the other hand,
\[
 (\widetilde\varphi^*+t\widetilde\psi^*)^*(x)
 =(\varphi^*+t\psi^*)^*(x+x_1+tx_2),
\]
and hence $\widetilde f\oplus t\bullet\widetilde g$ is a translate
of $f\oplus t\bullet g$. Therefore,
\begin{align*}
 \delta\Is(f,g)
 &=\delta\Is(\widetilde f,\widetilde g)\\
 &=2\int_{\operatorname{int}(K_f)}
 \bigl[\psi^*(\nabla\varphi(y))-\langle x_2,\nabla\varphi(y)\rangle\bigr]
 f(y)I_s(f,y)\,dy\\
 &\quad\quad+\int_{\partial K_f}
 \bigl[h_{K_g}(\nu_{K_f}(y))-\langle x_2,\nu_{K_f}(y)\rangle\bigr]
 b_s(f,y)\,d\mathcal H^{n-1}(y)\\
 &=2\int_{\operatorname{int}(K_f)}
 \psi^*(\nabla\varphi(y))f(y)I_s(f,y)\,dy
 +\int_{\partial K_f}h_{K_g}(\nu_{K_f}(y))b_s(f,y)\,
 d\mathcal H^{n-1}(y),
\end{align*}
where we have used \eqref{scal} in the first equality,
Theorem~\ref{thm:general-variation} for $(\widetilde f,\widetilde g)$
and the change of variables $y=x+x_1$ in the second equality, and
\eqref{eq:density-moment} and \eqref{eq:density-centroid} in the last equality.
\end{remark}

Condition \eqref{eq:condition-affine} covers several cases of interest.
 Clearly, it holds for $f=g$ with $\beta_1=1$, $y_0=o$, and $\beta_2=0$. If
$\varphi=\chi_K$ and $\psi=\chi_L$ for convex bodies $K$ and $L$,
then \eqref{eq:condition-affine} holds for some $\beta_2$ if and
only if $L\subset\beta_1K+y_0$. This is the translated form of
the inclusion in \cite[(1.8)]{FYZ}. If $g$ has compact support, then \eqref{eq:condition-affine} always
holds. Indeed, let $K_g\subset RB_2^n$ and
$x_0+\rho_0B_2^n\subset\operatorname{int}K_f$ for some positive finite constants $R$ and $\rho_0$. Let
$C_0=\sup_{x_0+\rho_0B_2^n}\varphi<\infty$. Then, for all $z\in\Rn$, one has
\[
 \psi^*(z)\leq R|z|-\min\psi
 \ \ \mathrm{and}\ \
 \varphi^*(z)\geq\langle x_0,z\rangle+\rho_0|z|-C_0.
\] Hence,
\eqref{eq:condition-affine}  holds  with $$\beta_1=\frac{R}{\rho_0},\  \ y_0=- \beta_1 x_0, \ \ \mathrm{and}\ \  \beta_2=C_0\beta_1-\min\psi.$$

We first consider the case when
$g=f$, which can be computed directly from \eqref{co-area}.

\begin{proposition}\label{lem:self-variation}
Let $f=e^{-\varphi}\in\LC$, and write $E_{\kappa}=\{\varphi\le\kappa\}$.
Then
\begin{equation}\label{eq:self-variation-formula}
  \delta\Is(f,f)
  =(n-s+1)\Is(f)
  -2\int_{-\infty}^{\infty}\kappa\,\Is(E_{\kappa})e^{-\kappa}\,d\kappa.
\end{equation}
\end{proposition}

\begin{proof}
 It can be checked that $ \{f_t\geq e^{-r}\}=(1+t)E_{\frac{r}{1+t}},$
where
\[
  f_t(x):=(f\oplus t\bullet f)(x)
  =\exp\!\left[-(1+t)\varphi\!\left(\frac{x}{1+t}\right)\right]
  \  \ \mathrm{for\ }t>0.
\] By \eqref{co-area} with $\tau=e^{-r}$, the homogeneity
$\Is(\lambda E)=\lambda^{n-s}\Is(E)$ for $\lambda>0$, and the
substitution $\kappa=\frac{r}{1+t}$,  one gets
\begin{align*}
  \Is(f_t) =2\int_{-\infty}^{\infty}
    \Is\bigl((1+t)E_{\frac{r}{1+t}}\bigr)e^{-r}\,dr=2(1+t)^{n-s+1}
    \int_{-\infty}^{\infty}\Is(E_{\kappa})e^{-(1+t)\kappa}\,d\kappa.
\end{align*}
Let $G(\kappa,t)=(1+t)^{n-s+1}e^{-(1+t)\kappa}$. Then
\begin{align}\label{eq:layer-form}
  \delta\Is(f,f)
  &=\lim_{t\to0^+}\frac{2}{t}\biggl(
    (1+t)^{n-s+1}\int_{-\infty}^{\infty}
    \Is(E_{\kappa})e^{-(1+t)\kappa}\,d\kappa
    -\int_{-\infty}^{\infty}\Is(E_{\kappa})e^{-\kappa}\,d\kappa
    \biggr)\nonumber\\
  &=2\lim_{t\to0^+}\int_{\R}\Is(E_{\kappa})
    \frac{G(\kappa,t)-G(\kappa,0)}{t}\,d\kappa.
\end{align}

For $0\leq t\leq t_0<1$,
\[
  \partial_t G(\kappa,t)
  =G(\kappa,t)\left(\frac{n-s+1}{1+t}-\kappa\right).
\] As  $E_{\kappa}=\emptyset$ for $\kappa<m=\min\varphi$, we only
need to consider $\kappa\geq m$. Consequently, there exist
constants $C_{m,t_0}$ and $C_{n,s}$ such that
\[
  G(\kappa,t)\leq C_{m,t_0}e^{-\kappa} \ \ \mathrm{and} \ \
  \left|\frac{n-s+1}{1+t}-\kappa\right|
  \leq C_{n,s}(1+|\kappa|).
\] Together with the   mean-value theorem, one has, for  $0< t\leq t_0<1$,
\[
  \left|\frac{G(\kappa,t)-G(\kappa,0)}{t}\right|
  \leq  C_{m,t_0} C_{n,s}(1+|\kappa|)e^{-\kappa}.
\]
 By Lemma~\ref{lem:log-layer-section3} with $\tau=e^{-\kappa}$, one has
\[
  \int_{\mathbb R}(1+|\kappa|)e^{-\kappa}\Is(E_{\kappa})\,d\kappa
  =\int_0^\infty\Is(\{f\geq \tau \})(1+|\log \tau |)\,d\tau
  <\infty.
\]
For every $\kappa\in\R$, one has
\[
  \lim_{t\to0^+}\frac{G(\kappa,t)-G(\kappa,0)}{t}
  =\partial_tG(\kappa,0)
  =(n-s+1-\kappa)e^{-\kappa}.
\] Together with \eqref{eq:layer-form}  and  the dominated convergence theorem, one has
\begin{align*}
  \delta\Is(f,f)
  &=2\int_{\R}\Is(E_{\kappa})
    (n-s+1-\kappa)e^{-\kappa}\,d\kappa\\
  &=2(n-s+1)\int_{\R}\Is(E_{\kappa})e^{-\kappa}\,d\kappa
    -2\int_{\R}\kappa\,\Is(E_{\kappa})e^{-\kappa}\,d\kappa\\
  &=(n-s+1)\Is(f)
    -2\int_{\R}\kappa\,\Is(E_{\kappa})e^{-\kappa}\,d\kappa,
\end{align*} where the last equality follows from   \eqref{co-area}
with $\tau =e^{-\kappa}$:
\[
  \Is(f)
  =2\int_0^\infty\Is(\{f\geq \tau\})\,d\tau
  =2\int_{\R}\Is(E_{\kappa})e^{-\kappa}\,d\kappa.
\] This completes the proof. \end{proof}

 Comparing Proposition~\ref{lem:self-variation} with Theorem~\ref{thm:general-variation} for $g=f$, one gets the following Minkowski-type identity. To state it, recall the following
identities:
\begin{align}
    \label{two-identity} \varphi^*(\nabla\varphi(x))
 =\langle x,\nabla\varphi(x)\rangle-\varphi(x)
 \ \ \text{and} \ \
 h_{K_f}(\nu_{K_f}(x))=\langle x,\nu_{K_f}(x)\rangle,
\end{align}  where the first one holds at differentiability points $x\in\operatorname{int}K_f$
and the second one holds at points $x\in\partial K_f$ with a unique outer normal,
respectively.

\begin{corollary}
\label{cor:functional-minkowski-identity}
For every $f=e^{-\varphi}\in\LC$, one has
\begin{align}
 &2\int_{\operatorname{int}K_f}
 \bigl(\langle x,\nabla\varphi(x)\rangle-\varphi(x)\bigr)
 f(x)I_s(f,x)\,dx
 +\int_{\partial K_f}\langle x,\nu_{K_f}(x)\rangle
 b_s(f,x)\,d\mathcal H^{n-1}(x)\nonumber\\
 &\qquad=(n-s+1)\Is(f)
 -2\int_{-\infty}^{\infty}\kappa\,\Is(E_\kappa)e^{-\kappa}\,d\kappa,
 \label{eq:functional-minkowski-identity}
\end{align}
where both integrals on the left converge absolutely.
\end{corollary}

\begin{proof} As noted after  Remark~\ref{rem:translated-form}, the pair $(f,f)$
satisfies \eqref{eq:condition-affine}. By
Remark~\ref{rem:translated-form}, \eqref{eq:general-main} holds for
$g=f$. Hence, one gets
\begin{align*}
 &2\int_{\operatorname{int}(K_f)}
 \bigl(\langle x,\nabla\varphi(x)\rangle-\varphi(x)\bigr)
 f(x)I_s(f,x)\,dx
 +\int_{\partial K_f}\langle x,\nu_{K_f}(x)\rangle
 b_s(f,x)\,d\mathcal H^{n-1}(x)\\
 &\qquad=2\int_{\operatorname{int}(K_f)}
 \varphi^*(\nabla\varphi(x))f(x)I_s(f,x)\,dx
 +\int_{\partial K_f}h_{K_f}(\nu_{K_f}(x))
 b_s(f,x)\,d\mathcal H^{n-1}(x)\\
 &\qquad=\delta\Is(f,f)=(n-s+1)\Is(f)
 -2\int_{-\infty}^{\infty}\kappa\,\Is(E_\kappa)e^{-\kappa}\,d\kappa,
\end{align*}
 where we have used \eqref{two-identity} in the first equality, \eqref{eq:general-main} with $g=f$ in the second equality, and \eqref{eq:self-variation-formula} in the last equality. This proves
\eqref{eq:functional-minkowski-identity}.
\end{proof}

 Let $f=\mathbf1_K$ with $K\in\mathcal K^n$. Then $\varphi=\chi_K$,
$K_f=K$, and, by \eqref{eq:level-notation},
$$
 E_\kappa=
 \begin{cases}
 K, & \kappa\ge0,\\
 \emptyset, & \kappa<0.
 \end{cases}
$$
For $x\in\partial K$,  one has  $f(x)=1$ and $\{f\ge\tau\}=K$ for
$0<\tau\le1$.  Hence, it follows from \eqref{eq:level-boundary-density} that
$$ b_s(f,x)=2\int_0^1 H_s(K,x)\,d\tau=2H_s(K,x).$$
Note that  $\varphi(x)=\chi_K(x)=0$ and
$\nabla\varphi(x)=o$ for every $x\in\operatorname{int}K$. Therefore,
$$  \langle x,\nabla\varphi(x)\rangle-\varphi(x)=0
 \ \ \text{for all }x\in\operatorname{int}K.$$ By \eqref{co-area},  one has  $\Is(\mathbf1_K)=2\Is(K)$. Hence, one gets
\begin{align*}
 \int_{\partial K}\langle x,\nu_K(x)\rangle
 H_s(K,x)\,d\mathcal H^{n-1}(x)
 &=\frac12\int_{\partial K_f}\langle x,\nu_{K_f}(x)\rangle
 b_s(f,x)\,d\mathcal H^{n-1}(x)\\
 &=\frac12\left((n-s+1)\Is(\mathbf1_K)
 -2\int_{-\infty}^{\infty}\kappa\,\Is(E_\kappa)e^{-\kappa}\,d\kappa
 \right)\\
 &=(n-s+1)\Is(K)-\Is(K)\int_0^\infty\kappa e^{-\kappa}\,d\kappa\\
 &=(n-s)\Is(K),
\end{align*}
 where we have used $b_s(f,x)=2H_s(K,x)$ in the first equality, \eqref{eq:functional-minkowski-identity} in the second equality, and $\Is(\mathbf1_K)=2\Is(K)$ in the third equality.  This is \eqref{eq:nonsmooth-minkowski-identity} with $z_0=o$. For $z_0\neq o$, applying the above formula to $K-z_0$ and changing
variables by $y=x-z_0$, one gets
\begin{align*}
 (n-s)\Is(K)&=(n-s)\Is(K-z_0)\\
 &=\int_{\partial (K-z_0)}\langle y,\nu_{K-z_0}(y)\rangle
 H_s(K-z_0,y)\,d\mathcal H^{n-1}(y)\\
 &=\int_{\partial K}\langle x-z_0,\nu_K(x)\rangle
 H_s(K,x)\,d\mathcal H^{n-1}(x),
\end{align*} where we have used the translation invariance of
$\Is$ in the first equality, and the following facts in the last equality:   $$\nu_{K-z_0}(x-z_0)=\nu_K(x) \ \ \mathrm{and} \ \  H_s(K-z_0,x-z_0)=H_s(K,x).$$ This recovers
\eqref{eq:nonsmooth-minkowski-identity} for all $z_0\in \Rn$.  That is,
Corollary~\ref{cor:functional-minkowski-identity} extends
\eqref{eq:nonsmooth-minkowski-identity} from convex bodies to all log-concave functions in
$\LC$.

\section{Proof of Theorem \ref{thm:general-variation}} \label{sec:proof}

The proof of Theorem~\ref{thm:general-variation} requires some
technical lemmas. For $f=e^{-\varphi}, g=e^{-\psi}\in\LC$, let
\begin{align*}
 f_t=f\oplus t\bullet g=e^{-\varphi_t}=e^{-(\varphi^*+t\psi^*)^*},
 \ \ E_r=\{\varphi\leq r\}
 \ \ \mathrm{and}\ \
 E_{t,r}=\{\varphi_t\leq r\}
 \ \ \mathrm{for}\ \ t\geq0.
\end{align*} Here, the function $\varphi_t$ is  \begin{align} \label{add-phi-psi}
    \varphi_t=(\varphi^*+t\psi^*)^* \ \ \mathrm{for} \ \ t\geq 0,
\end{align} and $\varphi_t^*=\varphi^*+t\psi^*$. For technical reasons, we assume the following
\emph{normalized comparison} until Section~\ref{sec:general-case}:
there exist $\beta_1>0$ and $\beta_2\in\R$ such that
\begin{equation}\label{eq:condition-19}
   \psi(o)=0
   \ \ \mathrm{and}\ \
   \psi^*(z)\leq \beta_1\varphi^*(z)+\beta_2
   \ \ \text{for all }z\in\Rn.
\end{equation}
The first condition implies $\psi^*\geq-\psi(o)=0$, and hence
$\varphi_t\leq\varphi$ and $E_r\subset E_{t,r}$. The second one yields
$\psi(x)\geq\beta_1\varphi(x/\beta_1)-\beta_2$, and hence
\begin{equation}\label{eq:support-inclusion}
 o\in K_g\subset\beta_1K_f.
\end{equation}
Under \eqref{Riesz-condition},  $\psi(o)=-\inf\psi^*<\infty$,
and $(\varphi,\psi-\psi(o))$ satisfies \eqref{eq:condition-19} with
$\beta_2$ replaced by $\beta_2+\psi(o)$.

By the coarea formula \eqref{co-area}, one has
\[
  \frac{\Is(f_t)-\Is(f)}{t}
  =\int_{\R}2e^{-r}\times \bigg(
    \frac{\Is(E_{t,r})-\Is(E_r)}{t}\bigg)\,dr.
\]
Hence, the proof reduces to computing
\begin{align}
   J_g(r)=\lim_{t\to0^+}\frac{\Is(E_{t,r})-\Is(E_r)}{t}  \label{def-j-g-t}
\end{align}
for almost every $r>r_f$, and to showing that
\begin{equation}\label{doc-final-res}
  \lim_{t\to0^+}\int_{\R}2e^{-r}\times \bigg(
    \frac{\Is(E_{t,r})-\Is(E_r)}{t}\bigg)\,dr
  =\int_{r_f}^{\infty}2e^{-r}J_g(r)\,dr
    +2e^{-r_f}\psi^*(o)\Is(P_f).
\end{equation}
The last term is due to the following fact:
$$\min\varphi_t=-(\varphi^*+t\psi^*)(o)=r_f-t\psi^*(o).$$
Indeed, for $r\in[r_f-t\psi^*(o),r_f)$, one has $E_r=\emptyset$, while
$E_{t,r}\neq\emptyset$ and $E_{t,r}$ approaches $P_f$ as $t\to0^+$.
We will compute $J_g(r)$ in Section~\ref{sec:one-level}, establish
\eqref{doc-final-res} in Section~\ref{sec:all-levels}, and remove the
normalization $\psi(o)=0$ in Section~\ref{sec:general-case}.

\subsection{The deformation of one level set}\label{sec:one-level}

In this subsection, we compute $J_g(r)$ for almost every $r>r_f$.
The main step is to calculate $\mathcal D[E_{\bullet,r}]$ defined in \eqref{coefficient}, which equals $$\frac{\psi^*(\nabla\varphi)}{|\nabla\varphi|} \ \ \mathrm{on} \ \ \Gamma_r \ \ \mathrm{and} \ \  h_{K_g}(\nu_{K_f}) \ \ \mathrm{on} \ \ \Sigma_r.$$ Together with Lemma~\ref{body}, one gets the formula for $J_g(r)$ in Proposition~\ref{lem:analytic-level-shape}.

\begin{lemma}\label{estimate}
Let $f=e^{-\varphi}, g=e^{-\psi}\in\LC$ satisfy
\eqref{eq:condition-19}, and let $r>r_f$. Then there exist constants
$C_{f,r}>0$ and $\delta_r>0$ such that
\begin{align}\label{hauss}
  d_H(E_{r+a},E_r)\le C_{f,r}|a|
  \ \  \text{for all }|a|\le\delta_r.
\end{align}
Moreover, there exists a constant $\lambda_r>0$ such that, for all
sufficiently small $t>0$,
\begin{align}\label{inclusion}
  E_r\subseteq E_{t,r}\subseteq E_r+t\lambda_r B_2^n.
\end{align}
\end{lemma}

\begin{proof} Let $r_0\in(r_f,r)$ and $x_0\in E_{r_0}$. Let
\[
  \delta_r=\frac{r-r_0}{2}
  \ \ \mathrm{and} \ \
  R_r=\sup_{y\in E_{r+\delta_r}}|y-x_0|,
\]
where $R_r<\infty$ as $E_{r+\delta_r}$ is bounded by
\eqref{In.CF13-11}. For $r_0<\rho_1<\rho_2\le r+\delta_r$ and  $y\in E_{\rho_2}$, let
\[
  z=(1-\lambda)y+\lambda x_0
  \ \ \mathrm{for} \ \
  \lambda=\frac{\rho_2-\rho_1}{\rho_2-r_0}\in(0,1).
\]
By the convexity of $\varphi$, one has $  \varphi(z)\le(1-\lambda)\rho_2+\lambda r_0=\rho_1.$
 Hence,  $z\in E_{\rho_1}$ and
\[
  |y-z|=\lambda|y-x_0|
  \le\frac{R_r}{\rho_1-r_0}(\rho_2-\rho_1).
\] This further implies that
\begin{align}\label{compare-level-1}
  E_{\rho_1}\subseteq E_{\rho_2}\subseteq
  E_{\rho_1}+\frac{R_r}{\rho_1-r_0}(\rho_2-\rho_1)B_2^n.
\end{align}  Clearly, \eqref{hauss} holds for $a=0$. Assume that  $0<|a|\le\delta_r$.   If $0<a\le\delta_r$, then \eqref{compare-level-1} with
$\rho_1=r$ and $\rho_2=r+a$  yields
\[
  E_r\subseteq E_{r+a}
  \subseteq E_r+\frac{R_r}{r-r_0}\,a\,B_2^n\subseteq  E_r+\frac{2R_r}{r-r_0}\,a\,B_2^n.
\] If $-\delta_r\le a<0$, then \eqref{compare-level-1} with
$ \rho_1=r+a$ and $\rho_2=r$  yields
\begin{align*}
  E_{r+a}\subseteq E_r
   \subseteq E_{r+a}+\frac{R_r}{r+a-r_0}\,|a|\,B_2^n  \subseteq E_{r+a}+\frac{2R_r}{r-r_0}\,|a|\,B_2^n.
\end{align*}   Hence, \eqref{hauss} holds with  $C_{f,r}=\frac{2R_r}{r-r_0}$.

 We now prove \eqref{inclusion}. Let
\begin{align}
    \label{def-varphi-hat-1} \widehat\varphi(x)
  =\beta_1\varphi\left(\frac{x}{\beta_1}\right)-\beta_2.
\end{align}
By \eqref{eq:condition-19}, one has $ \widehat\varphi^*=\beta_1\varphi^*+\beta_2\ge\psi^*\ge0.$ This implies
\begin{align*}
  \widehat\varphi_t(x) =(\varphi^*+t\widehat\varphi^*)^*(x) =\bigl((1+\beta_1t)\varphi^*+\beta_2t\bigr)^*(x) =(1+\beta_1t)\varphi\!\left(\frac{x}{1+\beta_1t}\right)-\beta_2t.
\end{align*}  Let  $\widehat E_{t,r}=\{\widehat\varphi_t\le r\}$.  Then
\[  \widehat E_{t,r}=(1+\beta_1t)E_{r+a_t} \ \ \mathrm{with} \ \
  a_t=\frac{(\beta_2-\beta_1r)t}{1+\beta_1t}.
\] Moreover,  $\widehat\varphi_t\le\varphi_t\le\varphi$  and hence
$E_r\subseteq E_{t,r}\subseteq\widehat E_{t,r}.$  Let $R_r^*=\sup_{x\in E_r}|x|$, which is finite by
\eqref{In.CF13-11}.  Hence,  $E_r\subseteq R_r^* B_2^n.$  As $a_t\to0$ as $t\to0^+$, one has $|a_t|\le\delta_r$ for sufficiently small $t>0$. By \eqref{hauss} and
$(1+\beta_1t)|a_t|=|\beta_2-\beta_1r|t$,  one gets
\begin{align*}
  E_{t,r} \subseteq\widehat E_{t,r}=(1+\beta_1t)E_{r+a_t} \subseteq(1+\beta_1t)E_r
      +C_{f,r}|\beta_2-\beta_1r|tB_2^n \subseteq E_r+t\lambda_r B_2^n,
\end{align*}  where $\lambda_r=\beta_1R_r^*+C_{f,r}|\beta_2-\beta_1r|$ and we have used $E_r\subseteq R_r^* B_2^n$ in the last inclusion.  This completes the proof.
\end{proof}

 By Lemmas~\ref{rotem} and \ref{estimate},  we shall compute  $\mathcal D[E_{\bullet,r}]$  in the following two lemmas.

\begin{lemma}\label{lem:interior-level-displacement}
Let $f=e^{-\varphi},g=e^{-\psi}\in\LC$ satisfy
\eqref{eq:condition-19}, and let $r>r_f$. Then
\begin{align}\label{eq:interior-boundary-displacement}
 \mathcal D[E_{\bullet,r}](x)
 =\frac{\psi^*(\nabla\varphi(x))}{|\nabla\varphi(x)|}
 \ \ \mathrm{for\ all}\ \ x\in\Gamma_r.
\end{align}
\end{lemma}

\begin{proof} Let $x\in\Gamma_r$. Recall that $$x\in\partial E_r, \nabla\varphi(x)\ne o, \ \ \mathrm{and}\ \ \nu_{E_r}(x)=\frac{\nabla\varphi(x)}{|\nabla\varphi(x)|},$$ where the last one is due to \eqref{eq:level-normals-G}. Without loss of generality,  we only consider $u\in\sphere$ with
$\langle\nabla\varphi(x),u\rangle>0$ and hence $\langle\nu_{E_r}(x),u\rangle>0$. Indeed, if $u$ is replaced by
$-u$, then $$x_t=x+\alpha_tu=x+(-\alpha_t)(-u).$$ Hence, both
$\langle u,\nu_{E_r}(x)\rangle$ and $\alpha_t$ change sign, and the
product in \eqref{coefficient} does not change.

As $x\in\partial E_r$ and $\langle\nu_{E_r}(x),u\rangle>0$, one has
$x+au\notin E_r$ for all $a>0$. Hence, $x$ is the endpoint of the chord
$E_r\cap(x+\R u)$ in the direction $u$. Let $x_t=x+\alpha_tu$ be the endpoint of the chord $E_{t,r}\cap(x+\R u)$ in the direction $u$, where
\begin{align}\label{max-a-t} \alpha_t=\max\big\{a\in\R:\ x+au\in E_{t,r}\big\}.\end{align}
 By \eqref{inclusion}, one
has $\alpha_t\ge0$ and $x_t\in E_r+t\lambda_rB_2^n$.
Hence,
$$
 \langle x,\nu_{E_r}(x)\rangle+\alpha_t\langle u,\nu_{E_r}(x)\rangle
 =\langle x_t,\nu_{E_r}(x)\rangle
 \le h_{E_r}(\nu_{E_r}(x))+t\lambda_r
 =\langle x,\nu_{E_r}(x)\rangle+t\lambda_r.
$$ This implies $0\le\alpha_t\le \frac{t\lambda_r}{\langle u,\nu_{E_r}(x)\rangle}$ and $x_t\to x$ as $t\to0^+$. By \eqref{eq:interior-level-part}, one has $x\in \operatorname{int}(K_f)$, and hence
$x_t\in\operatorname{int}(K_f)$ for sufficiently small $t$. As $\varphi_t\le\varphi<\infty$ on $\operatorname{int}(K_f)$, the
convex function $\varphi_t$ is continuous on $\operatorname{int}(K_f)$.
By \eqref{max-a-t}, one has $\varphi_t(x_t)\le r$ and
$\varphi_t(x+au)>r$ for all $a>\alpha_t$. Letting $a\to\alpha_t^+$, together with \eqref{eq:interior-level-part},
one gets
\begin{align}\label{eq:endpoint-level}
 \varphi_t(x_t)=r=\varphi(x).
\end{align} We claim that $\varphi_t\to\varphi$ pointwise on $\operatorname{int}(K_f)$. Indeed, let $y\in\operatorname{int}(K_f)$ and $z\in\Rn$ with
$\varphi^*(z)<\infty$. Then $\psi^*(z)<\infty$ by
\eqref{eq:condition-19}, and
$$
 \varphi(y)\ge\varphi_t(y)
 \ge\langle y,z\rangle-\varphi^*(z)-t\psi^*(z)
 \longrightarrow\langle y,z\rangle-\varphi^*(z)
 \ \ \text{as }t\to0^+,
$$ where we have used  \eqref{eq:prelim-fenchel} and \eqref{add-phi-psi} in the second inequality. Taking the supremum over $z$ and by \eqref{eq:prelim-fenchel}, one gets $\varphi_t(y)\to\varphi(y)$.

\vskip 2mm   Let $c_t=\frac{\varphi_t(x_t)-\varphi_t(x)}{\alpha_t}$ if
$\alpha_t>0$, and $c_t=\langle\nabla\varphi(x),u\rangle$ if
$\alpha_t=0$. Let $\delta'>0$ be such that
$x\pm\delta'u\in\operatorname{int}(K_f)$. If $0<\alpha_t<\delta'$, the
convexity of $a\mapsto\varphi_t(x+au)$ yields
$$ \frac{\varphi_t(x)-\varphi_t(x-\delta'u)}{\delta'}
 \le c_t\le \frac{\varphi_t(x+\delta'u)-\varphi_t(x)}{\delta'}.$$
Recall that $\alpha_t\to0$ and $\varphi_t\to\varphi$ pointwise on
$\operatorname{int}(K_f)$ as $t\to0^+$. Letting $t\to0^+$ in the
inequalities above, one gets
\begin{align*}
 \frac{\varphi(x)-\varphi(x-\delta'u)}{\delta'}
 \le\liminf_{t\to0^+}c_t
 \le\limsup_{t\to0^+}c_t
 \le\frac{\varphi(x+\delta'u)-\varphi(x)}{\delta'}.
\end{align*}  Note that the above inequalities also hold if $\alpha_t=0$. In this case,  $c_t=\langle\nabla\varphi(x),u\rangle$ and
$$
 \frac{\varphi(x)-\varphi(x-\delta'u)}{\delta'}
 \le c_t\le
 \frac{\varphi(x+\delta'u)-\varphi(x)}{\delta'},
$$ due to the convexity of $\varphi$.  It follows from \eqref{eq:interior-level-part} that $\varphi$ is differentiable at $x\in \Gamma_r.$  Hence,
\begin{align}\label{eq:ct-limit}
 \lim_{t\to0^+}c_t=\lim_{\delta'\to0^+}\frac{\varphi(x)-\varphi(x-\delta'u)}{\delta'}
 =\lim_{\delta'\to0^+}\frac{\varphi(x+\delta'u)-\varphi(x)}{\delta'}
 =\langle\nabla\varphi(x),u\rangle.
\end{align} Moreover, by
\eqref{eq:endpoint-level},
$$
 c_t\,\frac{\alpha_t}{t}
 =\frac{\varphi_t(x_t)-\varphi_t(x)}{t}
 =\frac{\varphi(x)-\varphi_t(x)}{t}.
$$ Again, this holds if $\alpha_t=0$,  as  $x_t=x$ and both sides
are $0$. Applying  \eqref{eq:rotem-derivative} to $\phi=\varphi^*$ and
$\eta=\psi^*$, one has
\begin{align*}
 \lim_{t\to0^+}\frac{\varphi_t(x)-\varphi(x)}{t}
 =-\psi^*(\nabla\varphi(x)).
\end{align*} Together with
\eqref{eq:ct-limit}, one gets
\begin{align}\label{alpha}
 \lim_{t\to0^+}\frac{\alpha_t}{t}
 =\lim_{t\to0^+}\frac{1}{c_t}\cdot\frac{\varphi(x)-\varphi_t(x)}{t}
 =\frac{\psi^*(\nabla\varphi(x))}{\langle\nabla\varphi(x),u\rangle}.
\end{align}
Finally,  by \eqref{coefficient},  \eqref{eq:level-normals-G}, and \eqref{alpha}, one gets
\begin{align*}
 \mathcal D[E_{\bullet,r}](x)
=\langle u,\nu_{E_r}(x)\rangle\lim_{t\to0^+}\frac{\alpha_t}{t}=\frac{\langle\nabla\varphi(x),u\rangle}{|\nabla\varphi(x)|}\cdot
 \frac{\psi^*(\nabla\varphi(x))}{\langle\nabla\varphi(x),u\rangle}=\frac{\psi^*(\nabla\varphi(x))}{|\nabla\varphi(x)|},
\end{align*} which does not depend on $u$, as
required in \eqref{coefficient}.
 This completes the proof.\end{proof}

\begin{lemma}\label{lem:support-boundary-displacement}
Let $f=e^{-\varphi},g=e^{-\psi}\in\LC$ satisfy
\eqref{eq:condition-19}, and let $r>r_f$. Then, for
$\mathcal H^{n-1}$-almost every $x\in\Sigma_r$, both $K_f$ and $E_r$
have a unique unit outer normal at $x$, and
\begin{align}
 \nu_{E_r}(x)=\nu_{K_f}(x)
 \ \ \mathrm{and} \ \
 \mathcal D[E_{\bullet,r}](x) =h_{K_g}(\nu_{K_f}(x))\in[0,\infty).
 \label{eq:support-boundary-displacement}
\end{align}
\end{lemma}

\begin{proof}
Recall that $\Sigma_r\subset\partial E_r\cap\partial K_f$. For
$\mathcal H^{n-1}$-almost every $x\in\Sigma_r$, both
$\nu_{K_f}(x)$ and $\nu_{E_r}(x)$ are unique. This follows directly
from the following well-known fact (see e.g.,
\cite[Theorem~2.2.5]{Schneider}): a closed convex set with nonempty
interior has a unique unit outer normal at
$\mathcal H^{n-1}$-almost every boundary point.  Let $x$ be such a
point. As $x\in E_r\subset K_f$, a supporting halfspace
of $K_f$ at $x$ also supports $E_r$ at $x$. This implies the first
identity in \eqref{eq:support-boundary-displacement}. Let
$\nu=\nu_{K_f}(x)=\nu_{E_r}(x)$. It follows from \eqref{eq:support-inclusion} that
$ 0\le h_{K_g}(\nu)\le\beta_1h_{K_f}(\nu)
 =\beta_1\langle x,\nu\rangle<\infty. $
Let $u\in\sphere$ be such that $\langle u,\nu\rangle>0$, and let $ x_t=x+\alpha_tu$ with $\alpha_t\geq 0$ given in \eqref{max-a-t}.   We shall
prove that
\begin{equation}\label{eq:support-alpha-limit}
 \lim_{t\to0^+}\frac{\alpha_t}{t}
 =\frac{h_{K_g}(\nu)}{\langle u,\nu\rangle}.
\end{equation}  By \eqref{eq:prelim-asplund-dual}, one has
$x_t\in E_{t,r}\subset\overline{K_f+tK_g}$. Hence,
$$
 \langle x,\nu\rangle+\alpha_t\langle u,\nu\rangle
 =\langle x_t,\nu\rangle
 \le h_{K_f}(\nu)+th_{K_g}(\nu)
 =\langle x,\nu\rangle+th_{K_g}(\nu). $$
This implies $\frac{\alpha_t}{t}\le\frac{h_{K_g}(\nu)}{\langle u,\nu\rangle}$ for all $t>0,$ and hence
\begin{align}\label{upp-a-t-1}
    \limsup_{t\to0^+}\frac{\alpha_t}{t}\le\frac{h_{K_g}(\nu)}{\langle u,\nu\rangle}.
\end{align} We now prove that
\begin{align}\label{low-a-t-1}
 \liminf_{t\to0^+}\frac{\alpha_t}{t}
 \ge\frac{h_{K_g}(\nu)}{\langle u,\nu\rangle}.
\end{align}
Clearly, \eqref{low-a-t-1} holds if $h_{K_g}(\nu)=0$, due to $\alpha_t\ge0$. Assume now that $h_{K_g}(\nu)>0$. Let $z\in\operatorname{dom}\psi\subset K_g$
and $a_0>0$ be such that
$a_0\langle u,\nu\rangle<\langle z,\nu\rangle$. Let $z_0=a_0u-z$. Then
$\langle z_0,\nu\rangle<0$. As $\nu$ is the unique unit outer normal vector
of $K_f$ at $x$,  there
exists $t_0>0$ such that $x+tz_0\in\operatorname{int}(K_f)$ for all
$0<t\le t_0$. By \eqref{bound} with $x_0=x+t_0z_0$ and \eqref{eq:boundary-level-part}, one has
\begin{align}
    \label{lim-varphi--11}  \lim_{t\to0^+}\varphi(x+tz_0)=\varphi(x)<r.
\end{align}  As $\varphi_t=(\varphi^*+t\psi^*)^*=\varphi\mathbin\Box\psi_t$, it
follows from \eqref{inf-conv-1} that
$$
 \varphi_t(y)=\inf_{\xi\in\Rn}\Big\{\varphi(y-\xi)+t\psi\Big(\frac{\xi}{t}\Big)\Big\}
 \ \ \text{for all }y\in\Rn.
$$ Letting  $y=x+ta_0u$ and $\xi=tz$, one gets, for sufficiently small
$t>0$,
$$
 \varphi_t(x+ta_0u)\le\varphi(x+tz_0)+t\psi(z)<r,
$$
where the last inequality follows from \eqref{lim-varphi--11}  and   $\psi(z)<\infty$.
Hence, $x+ta_0u\in E_{t,r}$ and $\alpha_t\ge ta_0$ for all $a_0< \frac{\langle z, \nu\rangle}{\langle u, \nu\rangle}$. Consequently,
$$
 \liminf_{t\to0^+}\frac{\alpha_t}{t}
 \ge\frac{\langle z,\nu\rangle}{\langle u,\nu\rangle}
 \ \ \text{for all }z\in\operatorname{dom}\psi
 \text{ with }\langle z,\nu\rangle>0.
$$ Together with $K_g=\overline{\operatorname{dom}\psi}$, one gets \eqref{low-a-t-1} by taking the supremum over $z$. By  \eqref{coefficient},  \eqref{upp-a-t-1},  \eqref{low-a-t-1} and $\nu=\nu_{K_f}(x)$, one gets \eqref{eq:support-alpha-limit} and
\begin{align*}
 \mathcal D[E_{\bullet,r}](x)
 =\langle u,\nu\rangle\lim_{t\to0^+}\frac{\alpha_t}{t}
 =\langle u,\nu\rangle\cdot\frac{h_{K_g}(\nu)}{\langle u,\nu\rangle}
 =h_{K_g}(\nu_{K_f}(x)).
\end{align*}  The right-hand side does not depend on $u$, as
required in \eqref{coefficient}. This proves the second identity in
\eqref{eq:support-boundary-displacement}, and completes the proof. \end{proof}

We are in a position to calculate $J_g(r)$ defined in \eqref{def-j-g-t}.

\begin{proposition}\label{lem:analytic-level-shape}
Let $f=e^{-\varphi},g=e^{-\psi}\in\LC$ satisfy
\eqref{eq:condition-19}. Then the limit
$$
 J_g(r)=\lim_{t\to0^+}\frac{\Is(E_{t,r})-\Is(E_r)}{t}
$$
exists for almost every $r>r_f$, and, for such $r$,
\begin{align}\label{eq:analytic-level-shape}
 J_g(r)
 =\int_{\Gamma_r}
 \frac{\psi^*(\nabla\varphi(x))}{|\nabla\varphi(x)|}
 H_s(E_r,x)\,d\mathcal H^{n-1}(x)
 +\int_{\Sigma_r}
 h_{K_g}(\nu_{K_f}(x))H_s(E_r,x)\,d\mathcal H^{n-1}(x).
\end{align}
\end{proposition}

\begin{proof}
Let $r>r_f$. By \eqref{inclusion}, the convex bodies $K=E_r$ and
$K_t=E_{t,r}$ satisfy \eqref{one-side-deformation} with
$\lambda=\lambda_r$. By \eqref{eq:level-boundary-decomposition}, for
almost every $r>r_f$, one has
$$
 \mathcal H^{n-1}\bigl(\partial E_r\setminus
 (\Gamma_r\cup\Sigma_r)\bigr)=0.
$$
For such $r$, Lemmas~\ref{lem:interior-level-displacement}
and~\ref{lem:support-boundary-displacement}  imply  that
$\mathcal D[E_{\bullet,r}](x)$ is well-defined for
$\mathcal H^{n-1}$-almost every $x\in\partial E_r$. Hence,
Lemma~\ref{body}  implies   the existence of $J_g(r)$, and
\begin{align*}
 J_g(r)
 &=\int_{\partial E_r}\mathcal D[E_{\bullet,r}](x)H_s(E_r,x)\,
 d\mathcal H^{n-1}(x)\\
 &=\int_{\Gamma_r}\mathcal D[E_{\bullet,r}](x)H_s(E_r,x)\,
 d\mathcal H^{n-1}(x)
 +\int_{\Sigma_r}\mathcal D[E_{\bullet,r}](x)H_s(E_r,x)\,
 d\mathcal H^{n-1}(x)\\
 &=\int_{\Gamma_r}
 \frac{\psi^*(\nabla\varphi(x))}{|\nabla\varphi(x)|}
 H_s(E_r,x)\,d\mathcal H^{n-1}(x)
 +\int_{\Sigma_r}
 h_{K_g}(\nu_{K_f}(x))H_s(E_r,x)\,d\mathcal H^{n-1}(x),
\end{align*}
 where we have used \eqref{eq:nonsmooth-transport-general0} in the first equality, \eqref{eq:level-boundary-decomposition} and
$\Gamma_r\cap\Sigma_r=\emptyset$ in the second equality, and
\eqref{eq:interior-boundary-displacement} and
\eqref{eq:support-boundary-displacement} in the last equality.  This proves \eqref{eq:analytic-level-shape} as desired. \end{proof}

\subsection{Integration over the levels}\label{sec:all-levels}

In this subsection, we establish \eqref{doc-final-res} and prove
\eqref{eq:general-main} under \eqref{eq:condition-19}. Let
$f=e^{-\varphi}\in\LC$, and let $\beta_1$ and $\beta_2$ be as in
\eqref{eq:condition-19}. As in the proof of Lemma~\ref{estimate}, let
$$
 \widehat g(x)=e^{-\beta_1\varphi(\beta_1^{-1}x)+\beta_2},
 \ \
 \widehat f_t=f\oplus t\bullet\widehat g=e^{-\widehat\varphi_t},
 \ \ \mathrm{and} \ \
 \widehat E_{t,r}=\{\widehat\varphi_t\le r\}.
$$
For $r\in\R$ and $t>0$, let
\begin{align}
 U(t,r)=2e^{-r}\times \bigg(\frac{\Is(E_{t,r})-\Is(E_r)}{t}\bigg)
 \ \ \mathrm{and}\ \
 W(t,r)=2e^{-r} \times \bigg(\frac{\Is(\widehat E_{t,r})-\Is(E_r)}{t}\bigg). \label{def-U-T--1}
\end{align}
 As  $E_r\subseteq E_{t,r}\subseteq\widehat E_{t,r}$,
\eqref{eq:perimeter-monotone}  implies  $0\le U(t,r)\le W(t,r)$.
Moreover, by \eqref{co-area},  one has
\begin{align}\label{eq:U-W-integrals}
 \int_\R U(t,r)\,dr=\frac{\Is(f_t)-\Is(f)}{t}
 \ \ \mathrm{and}\ \
 \int_\R W(t,r)\,dr=\frac{\Is(\widehat f_t)-\Is(f)}{t}.
\end{align}
 Let $\Lambda_{\widehat g}$ be the positive measure on $\R$ given by
\begin{equation}\label{eq:model-level-limit-measure}
 d\Lambda_{\widehat g}(r)
 =2e^{-r}J_{\widehat g}(r)\mathbf1_{(r_f,\infty)}(r)\,dr
 +2e^{-r_f}\bigl(\beta_1\varphi^*(o)+\beta_2\bigr)\Is(P_f)\,
 \delta_{r_f}(dr),
\end{equation}
where $\delta_{r_f}$ is the Dirac measure at $r_f$ and
\begin{align}
    \label{def=J-g-1}  J_{\widehat g}(r)
 =\lim_{t\to0^+}\frac{\Is(\widehat E_{t,r})-\Is(E_r)}{t}
 \ \ \text{for almost every }r>r_f.
\end{align}
The limit exists by \eqref{eq:model-J-derivative}.

\begin{lemma}
Let $f=e^{-\varphi}\in\LC$, and let $\beta_1>0$ and $\beta_2\in\R$ be
such that $\beta_1\varphi^*+\beta_2\ge0$. Then
\begin{equation}\label{eq:model-integral-convergence}
 \lim_{t\to0^+}\int_\R W(t,r)\,dr
 =\int_{\R}d\Lambda_{\widehat g}(r)
 =\beta_1\delta\Is(f,f)+\beta_2\Is(f)<\infty.
\end{equation}
Moreover, with $w(r)=2e^{-r}J_{\widehat g}(r)$ for $r>r_f$,  one has
\begin{equation}\label{eq:model-upper-band-L1}
 W(t,\cdot)\longrightarrow w\ \ \text{in }L^1((r_f,\infty))
 \ \ \text{as }t\to0^+.
\end{equation}
\end{lemma}

\begin{proof}
Let $\gamma(t)=1+\beta_1t$. As in the proof of Lemma~\ref{estimate},
 one has
\begin{equation}\label{eq:model-levels-explicit}
 \widehat E_{t,r}=\gamma(t)E_{\theta(t,r)}
 \ \ \mathrm{with}\ \
 \theta(t,r)=\frac{r+\beta_2t}{\gamma(t)}
 \ \ \mathrm{and}\ \
 \widehat f_t=e^{\beta_2t}\big(f\oplus(\beta_1t)\bullet f\big).
\end{equation}
By \eqref{scal} and \eqref{eq:U-W-integrals},  one has
\begin{align*}
 \int_\R W(t,r)\,dr
 =\frac{\Is(\widehat f_t)-\Is(f)}{t}=\beta_1e^{\beta_2t}\,
 \frac{\Is(f\oplus(\beta_1t)\bullet f)-\Is(f)}{\beta_1t}
 +\frac{e^{\beta_2t}-1}{t}\,\Is(f).
\end{align*}
Letting $t\to0^+$  and by Proposition~\ref{lem:self-variation}, one gets
\begin{equation}\label{eq:W-limit}
 \lim_{t\to0^+}\int_\R W(t,r)\,dr
 =\beta_1\delta\Is(f,f)+\beta_2\Is(f)<\infty.
\end{equation}

We now compute $\int_{\R}d\Lambda_{\widehat g}(r)$. Let
$[c,d]\subset(r_f,\infty)$, $r_f<a<c$, and $x_0\in E_a$. For
$c\le\rho_1<\rho_2\le d$,  it follows from the convexity of $\varphi$ that
$$E_{\rho_2}\subset x_0+\frac{\rho_2-a}{\rho_1-a}(E_{\rho_1}-x_0).$$
Together with \eqref{eq:perimeter-monotone} and the homogeneity of
$\Is$, one gets
\begin{align*}
 0\le\Is(E_{\rho_2})\!-\!\Is(E_{\rho_1})
 \le\bigg[\bigg(  \frac{\rho_2-a}{\rho_1-a}\!\bigg)^{n-s}\!\!\!\! -1\bigg]\Is(E_{\rho_1})
 \le\bigg[\bigg(\!1+\frac{\rho_2-\rho_1}{c-a}\!\bigg)^{n-s}\!\!\!\!  -1\bigg]\Is(E_d)
 \le C(\rho_2-\rho_1),
\end{align*}
where $C>0$ is a constant independent of $\rho_1$ and $\rho_2$, by
the mean value theorem for $x\mapsto(1+x)^{n-s}$ on
$\big[0,\frac{d-c}{c-a}\big]$.  Hence,  $r\mapsto\Is(E_r)$ is locally
Lipschitz on $(r_f,\infty)$, and hence differentiable for almost
every $r>r_f$. At such a point $r$,  it follows from  \eqref{eq:model-levels-explicit}
and $\Is(\lambda K)=\lambda^{n-s}\Is(K)$  that
\begin{align}\label{eq:model-J-derivative}
 J_{\widehat g}(r)
 =\left.\frac{d}{dt}\bigl(\gamma(t)^{n-s}
   \Is(E_{\theta(t,r)})\bigr)\right|_{t=0^+}
 =(n-s)\beta_1\Is(E_r)+(\beta_2-\beta_1r)\frac{d}{dr}\Is(E_r),
\end{align}
where we  have  used $\gamma'(0)=\beta_1$ and
$\frac{\partial\theta}{\partial t}(0,r)=\beta_2-\beta_1r$.  By integration by parts, one gets, for $r_f<\rho<R$,
\begin{align}\label{eq:model-mass-integration-parts}
 \int_\rho^R \!\! e^{-r}J_{\widehat g}(r)\,dr
 &=(n-s)\beta_1\int_\rho^R \!\! e^{-r}\Is(E_r)\,dr
 +\int_\rho^R \!\! e^{-r}(\beta_2-\beta_1r)\,\frac{d}{dr}\Is(E_r)\,dr\nonumber\\
 &=e^{-r}(\beta_2-\beta_1r)\Is(E_r)\Big|_\rho^R
 +\int_\rho^R \!\! e^{-r}\Is(E_r)
 \bigl(\beta_2+\beta_1(n-s+1)-\beta_1r\bigr)\,dr.
\end{align}
We now let $\rho\to r_f^+$ and $R\to\infty$. By $\tau=e^{-r}$ and
\eqref{eq:log-layer-section3}, one has
\begin{align}\label{eq:level-log-integrable}
 \int_{r_f}^\infty(1+|r|)e^{-r}\Is(E_r)\,dr
 =\int_0^{e^{-r_f}}(1+|\log\tau|)\Is(\{f\ge\tau\})\,d\tau<\infty.
\end{align}
As $r\mapsto\Is(E_r)$ is increasing,  one gets
$$0\leq \lim_{R\to\infty}(1+R)e^{-R}\Is(E_R)\le \lim_{R\to\infty} e\int_R^{R+1}(1+r)e^{-r}\Is(E_r)\,dr=0.$$ Moreover, $E_\rho$ decreases to $P_f$ as
$\rho\to r_f^+$, and $\Is$ is continuous under the Hausdorff metric.
Hence,
\begin{align}
 \lim_{R\to\infty}e^{-R}(\beta_2-\beta_1R)\Is(E_R)=0
 \ \ \mathrm{and}\
 \lim_{\rho\to r_f^+}e^{-\rho}(\beta_2-\beta_1\rho)\Is(E_\rho)
 =e^{-r_f}(\beta_2-\beta_1r_f)\Is(P_f). \label{eq:endpoint-limits}
\end{align}  Hence, one gets  \eqref{eq:model-integral-convergence} as follows:
\begin{align*}
 \int_{\R}d\Lambda_{\widehat g}(r)
 &=2\int_{r_f}^\infty e^{-r}J_{\widehat g}(r)\,dr
   +2e^{-r_f}(\beta_2-\beta_1r_f)\Is(P_f)\\
 &=2\int_{r_f}^\infty e^{-r}\Is(E_r)
   \bigl(\beta_2+\beta_1(n-s+1)-\beta_1r\bigr)\,dr\\
 &=\beta_2\Big(2\int_{r_f}^\infty e^{-r}\Is(E_r)\,dr\Big)
   +\beta_1\Big((n-s+1)\,2\int_{r_f}^\infty e^{-r}\Is(E_r)\,dr
   -2\int_{r_f}^\infty re^{-r}\Is(E_r)\,dr\Big)\\
 &=\beta_2\Is(f)+\beta_1\delta\Is(f,f)=\lim_{t\to0^+}\int_\R W(t,r)\,dr,
\end{align*}
 where we have used \eqref{eq:model-level-limit-measure} and
$\varphi^*(o)=-\inf\varphi=-r_f$ in the first equality,
\eqref{eq:model-mass-integration-parts} and
\eqref{eq:endpoint-limits} in the second equality, \eqref{co-area} and
\eqref{eq:self-variation-formula} in the fourth equality, and
\eqref{eq:W-limit} in the last equality.

 Finally, we prove \eqref{eq:model-upper-band-L1}. Recall that
$\beta_2-\beta_1r_f=\beta_1\varphi^*(o)+\beta_2\ge0$. It follows from  \eqref{def-varphi-hat-1} that $$\min\widehat\varphi_t=(1+\beta_1t)r_f-\beta_2t
 =r_f-t(\beta_2-\beta_1r_f).$$ This implies that $\widehat E_{t,r}=\emptyset$ for
$r<r_f-t(\beta_2-\beta_1r_f)$. Moreover, for $r<r_f$, one has $E_r=\emptyset$
and hence $W(t,r)=\frac2t e^{-r}\Is(\widehat E_{t,r})$. It follows from the substitution $r=r_f-ta$,
\eqref{eq:model-levels-explicit} and
$\Is(\lambda K)=\lambda^{n-s}\Is(K)$ that
\begin{align}\label{eq:model-lower-band-atom}
 \int_{-\infty}^{r_f}W(t,r)\,dr
 &=\frac2t\int_{r_f-t(\beta_2-\beta_1r_f)}^{r_f}
 e^{-r}\Is(\widehat E_{t,r})\,dr\nonumber\\
 &=2\int_0^{\beta_2-\beta_1r_f}e^{-r_f+ta}\,
 \Is(\widehat E_{t,r_f-ta})\,da\nonumber\\
 &=2\int_0^{\beta_2-\beta_1r_f}e^{-r_f+ta}\gamma(t)^{n-s}
 \Is\left(E_{r_f+\frac{t(\beta_2-\beta_1r_f-a)}{\gamma(t)}}\right)\,da.
\end{align}
For $0<t<1$ and $0\le a\le\beta_2-\beta_1r_f$, it follows from   \eqref{eq:perimeter-monotone} that the integrand in
\eqref{eq:model-lower-band-atom} is at most
$$ e^{-r_f+\beta_2-\beta_1r_f}(1+\beta_1)^{n-s}
 \Is(E_{r_f+\beta_2-\beta_1r_f}),
$$ and it converges to
$e^{-r_f}\Is(P_f)$ as $t\to0^+$. The dominated convergence theorem implies
\begin{equation}\label{eq:model-lower-band-limit}
 \lim_{t\to0^+}\int_{-\infty}^{r_f}W(t,r)\,dr
 =2e^{-r_f}(\beta_2-\beta_1r_f)\Is(P_f).
\end{equation}
On the other hand, by \eqref{def=J-g-1}, one gets
\begin{equation}\label{w}
 \lim_{t\to0^+}W(t,r)=w(r)
 \ \ \text{for almost every }r>r_f.
\end{equation} Consequently,  one gets
\begin{align}\label{eq:W-upper-limit}
 \lim_{t\to0^+}\int_{r_f}^\infty W(t,r)\,dr
 &=\lim_{t\to0^+}\Big(\int_{\R}W(t,r)\,dr
 -\int_{-\infty}^{r_f}W(t,r)\,dr\Big)\nonumber\\
 &=\int_{\R}d\Lambda_{\widehat g}(r)
 -2e^{-r_f}(\beta_2-\beta_1r_f)\Is(P_f)\nonumber\\
 &=\int_{r_f}^\infty2e^{-r}J_{\widehat g}(r)\,dr
 +2e^{-r_f}\bigl(\beta_1\varphi^*(o)+\beta_2\bigr)\Is(P_f)
 -2e^{-r_f}(\beta_2-\beta_1r_f)\Is(P_f)\nonumber\\
 &=\int_{r_f}^\infty2e^{-r}J_{\widehat g}(r)\,dr
  =\int_{r_f}^\infty w(r)\,dr,
\end{align}
 where we have used \eqref{eq:model-integral-convergence} and
\eqref{eq:model-lower-band-limit} in the second equality,
\eqref{eq:model-level-limit-measure} in the third equality, and
$\varphi^*(o)=-r_f$ in the fourth equality.   The desired convergence \eqref{eq:model-upper-band-L1} is a direct
consequence of Scheff\'e's lemma (see, e.g., \cite{Sch47} or
\cite[Theorem 3.3.12]{GR25}), together with $W(t,\cdot)\ge0$,
$w\ge0$, \eqref{w}, and \eqref{eq:W-upper-limit}. This completes the
proof.
\end{proof}

 \begin{lemma}
Let $f=e^{-\varphi},g=e^{-\psi}\in\LC$ satisfy
\eqref{eq:condition-19}. Then \eqref{doc-final-res} holds,  i.e.,
\begin{align}\label{eq:generalized-dct-levels}
 \lim_{t\to0^+}\int_\R U(t,r)\,dr
 &=\lim_{t\to0^+}\int_{\R}2e^{-r}\times \bigg(
    \frac{\Is(E_{t,r})-\Is(E_r)}{t}\bigg)\,dr\nonumber\\
 &=\int_{r_f}^\infty2e^{-r}J_g(r)\,dr+2e^{-r_f}\psi^*(o)\Is(P_f),
\end{align}
where $J_g(r)$ is given in \eqref{eq:analytic-level-shape}.
\end{lemma}

\begin{proof} Let $r>r_f$. By \eqref{def-U-T--1} and
Proposition~\ref{lem:analytic-level-shape}, one has
$$
 \lim_{t\to0^+}U(t,r)=2e^{-r}J_g(r)
 \ \ \text{for almost every }r>r_f.
$$
Moreover, $0\le U(t,r)\le W(t,r)$, and $W(t,\cdot)\to w$ in
$L^1((r_f,\infty))$ by \eqref{eq:model-upper-band-L1}.  Hence, the
generalized dominated convergence theorem implies
\begin{equation}\label{eq:general-upper-band-limit}
 \lim_{t\to0^{+}}\int_{r_f}^\infty U(t,r)\,dr
 =\int_{r_f}^\infty2e^{-r}J_g(r)\,dr.
\end{equation}

 Assume now that  $r<r_f$. Recall that
$\min\varphi_t=r_f-t\psi^*(o)$ with $\psi^*(o)\ge0$. As in
\eqref{eq:model-lower-band-atom},  by the substitution $r=r_f-ta$, one gets
\begin{equation}\label{eq:plateau-atom-limit}
 \int_{-\infty}^{r_f}U(t,r)\,dr
 =2\int_0^{\psi^*(o)}e^{-r_f+ta}\Is(E_{t,r_f-ta})\,da.
\end{equation} For $0<a<\psi^*(o)$, let $z_a\in\operatorname{dom}\psi$ be such
that $\psi(z_a)<-a$. We claim that, for all $t>0$,
\begin{equation}\label{eq:lower-level-sandwich}
 P_f+tz_a\subset E_{t,r_f-ta}\subset\widehat E_{t,r_f}
 =\gamma(t)E_{\theta(t,r_f)}.
\end{equation}
Indeed, let $x\in P_f$.  Letting  $y=tz_a$ in \eqref{inf-conv-1}, one
gets
$$
 \varphi_t(x+tz_a)\le\varphi(x)+t\psi(z_a)
 =r_f+t\psi(z_a)<r_f-ta.
$$ That is, $x+tz_a\in E_{t,r_f-ta}$ and hence $P_f+tz_a\subset E_{t,r_f-ta}$.
Moreover, by $r_f-ta<r_f$ and $\widehat\varphi_t\le\varphi_t$,  one has
$$E_{t,r_f-ta}\subset E_{t,r_f}=\{\varphi_t\le r_f\}
 \subset\{\widehat\varphi_t\le r_f\}=\widehat E_{t,r_f}.$$   Together with \eqref{eq:model-levels-explicit} for $r=r_f$,  one gets \eqref{eq:lower-level-sandwich}.
Both $P_f+tz_a$ and $\gamma(t)E_{\theta(t,r_f)}$ converge to $P_f$ in
the Hausdorff metric as $t\to0^+$. Hence,
$\Is(E_{t,r_f-ta})\to\Is(P_f)$. As $t\to0^+$, the integrand in \eqref{eq:plateau-atom-limit}
converges to $e^{-r_f}\Is(P_f)$. Moreover, it follows from   \eqref{eq:perimeter-monotone} and
\eqref{eq:lower-level-sandwich}
that the integrand is bounded uniformly in $t$ and $a$. By \eqref{eq:plateau-atom-limit} and the dominated convergence theorem, one gets  \begin{align}\label{eq:lower-band-limit}
 \lim_{t\to0^+}\int_{-\infty}^{r_f}U(t,r)\,dr
 &=\lim_{t\to0^+}2\int_0^{\psi^*(o)}e^{-r_f+ta}
 \Is(E_{t,r_f-ta})\,da\nonumber\\
 &=2\int_0^{\psi^*(o)}\lim_{t\to0^+}\Big(e^{-r_f+ta}
 \Is(E_{t,r_f-ta})\Big)\,da\nonumber\\
 &=2\int_0^{\psi^*(o)}e^{-r_f}\Is(P_f)\,da\nonumber\\
 &=2e^{-r_f}\psi^*(o)\Is(P_f).
\end{align} Together with \eqref{eq:general-upper-band-limit}, one gets
\begin{align*}
 \lim_{t\to0^+}\!\int_\R\!\! U(t,r)\,dr
 =\! \! \lim_{t\to0^+}\int_{r_f}^\infty \!\!\! U(t,r)\,dr
 +\! \lim_{t\to0^+}\int_{-\infty}^{r_f}\!\!\!  U(t,r)\,dr=\!\int_{r_f}^\infty \!\! \! 2e^{-r}J_g(r)\,dr+2e^{-r_f}\psi^*(o)\Is(P_f).
\end{align*}
This proves \eqref{eq:generalized-dct-levels} and completes the proof.  \end{proof}

We are now  in a position  to prove \eqref{eq:general-main} under the condition \eqref{eq:condition-19}.

\begin{proposition}\label{prop:normalized-case}
Let $f=e^{-\varphi},g=e^{-\psi}\in\LC$ satisfy
\eqref{eq:condition-19}. Then $\delta\Is(f,g)$ exists and is finite,
and \eqref{eq:general-main} holds. Moreover, the two integrands in
\eqref{eq:general-main} are nonnegative.
\end{proposition}

\begin{proof} Note that $\psi^*\geq-\psi(o)=0$ on $\Rn$ and
$h_{K_g}\geq0$ on $\sphere$ by \eqref{eq:support-inclusion}.  Hence,  the two integrands in \eqref{eq:general-main} are
nonnegative. It follows from \eqref{eq:U-W-integrals},
\eqref{eq:generalized-dct-levels}, and Definition \ref{def=delta-f-g} that
\begin{align}
  \delta\Is(f,g)
  =\lim_{t\to0^{+}}\int_{\R} U(t,r)\,dr =\int_{r_f}^\infty 2e^{-r}J_g(r)\,dr
    +2e^{-r_f}\psi^*(o)\Is(P_f)<\infty.\label{eq:general-coarea-limit}
\end{align} Applying \eqref{eq:level-form-interior}  to $h=\psi^*$ and \eqref{eq:level-form-boundary} to $\vartheta=h_{K_g}$, together with \eqref{eq:level-normals-S} and \eqref{eq:analytic-level-shape}, one has
\begin{align}\label{eq:J-integral}
\!\!\!  \int_{r_f}^\infty\!\! \! 2e^{-r}J_g(r)\,dr
 &=2\! \int_{r_f}^\infty\!\! e^{-r}\int_{\Gamma_r}\!
 \frac{\psi^*(\nabla\varphi(x))}{|\nabla\varphi(x)|}
 H_s(E_r,x)\,d\mathcal H^{n-1}(x)\,dr\nonumber\\
 &\quad+2\!\int_{r_f}^\infty\!\!  e^{-r}\int_{\Sigma_r}
 h_{K_g}(\nu_{K_f}(x))H_s(E_r,x)\,d\mathcal H^{n-1}(x)\,dr\nonumber\\
 &=2\!\!\int_{\operatorname{int}(K_f)\setminus P_f}\!\!\!
 \psi^*(\nabla\varphi(x))f(x)I_s(f,x)\,dx
 +\!\! \int_{\partial K_f}\!\!\!\!
 h_{K_g}\!(\nu_{K_f}\!(x))b_s(f,x)\,d\mathcal H^{n-1}(x).
\end{align}
On the other hand, if $P_f$ has positive Lebesgue measure, then
$f(x)=e^{-r_f}$ and $\nabla\varphi(x)=o$ for almost every $x\in P_f$.
Together with \eqref{s-per-def-1} and part ii) of
Proposition~\ref{prop:density-is-level-curvature}, one has
\begin{align}\label{m}
  2\int_{P_f}\psi^*(\nabla\varphi(x))f(x)I_s(f,x)\,dx
  =2e^{-r_f}\psi^*(o)\int_{P_f}\int_{P_f^c}
  \frac{dy\,dx}{|x-y|^{n+s}}=2e^{-r_f}\psi^*(o)\Is(P_f).
\end{align}
 Clearly, \eqref{m} also holds if $|P_f|=0$, as
both sides are $0$. Finally, by  \eqref{eq:general-coarea-limit},  \eqref{eq:J-integral} and \eqref{m},  one gets  \eqref{eq:general-main} as follows:
\begin{align*}
  \delta\Is(f,g)
  &=\int_{r_f}^\infty 2e^{-r}J_g(r)\,dr
    +2e^{-r_f}\psi^*(o)\Is(P_f)\\
  &=2\int_{\operatorname{int}(K_f)}
    \psi^*(\nabla\varphi(x))f(x)I_s(f,x)\,dx+\int_{\partial K_f}
    h_{K_g}(\nu_{K_f}(x))b_s(f,x)\,
    d\mathcal H^{n-1}(x).
\end{align*} This completes the proof. \end{proof}

\subsection{The general case}\label{sec:general-case}

In this subsection, we will remove
$\psi(o)=0$ and complete the proof of
Theorem~\ref{thm:general-variation}. We first prove the following proposition.

\begin{proposition}\label{prop:density-moment-centroid}
Let $f=e^{-\varphi}\in\LC$. Then
\begin{align}\label{eq:density-moment}
  &2\int_{\operatorname{int}K_f}|\nabla\varphi(x)|f(x)I_s(f,x)\,dx
  +\int_{\partial K_f}b_s(f,x)\,d\mathcal H^{n-1}(x)<\infty,\\
  \label{eq:density-centroid}
  &2\int_{\operatorname{int}K_f}\nabla\varphi(x)f(x)I_s(f,x)\,dx
  +\int_{\partial K_f}\nu_{K_f}(x)b_s(f,x)\,d\mathcal H^{n-1}(x)=o.
\end{align}
In particular, $b_s(f,\cdot)$ is finite $\mathcal H^{n-1}$-almost
everywhere on $\partial K_f$.
\end{proposition}

\begin{proof}
Let $x_1\in\operatorname{int}K_f$, $\widetilde\varphi(x)=\varphi(x+x_1)$
and $\widetilde f=e^{-\widetilde\varphi}$. Then
$$
 \nabla\widetilde\varphi(x)=\nabla\varphi(x+x_1),\ \
 I_s(\widetilde f,x)=I_s(f,x+x_1),\ \
 \nu_{K_{\widetilde f}}(x)=\nu_{K_f}(x+x_1)
 \ \ \mathrm{and}\ \
 b_s(\widetilde f,x)=b_s(f,x+x_1).
$$
Hence, the left-hand sides of \eqref{eq:density-moment} and
\eqref{eq:density-centroid} are the same for $f$ and $\widetilde f$.
That is, it is enough to prove \eqref{eq:density-moment} and \eqref{eq:density-centroid} for $f$ with
$\rho_0B_2^n\subset\operatorname{int}K_f$ for some $\rho_0>0$. Let
$C_0=\sup_{\rho_0B_2^n}\varphi<\infty$. By \eqref{eq:prelim-conjugate}, one has
\begin{equation}\label{eq:conjugate-linear-growth}
  \varphi^*(z)\ge\sup_{x\in\rho_0B_2^n}\langle x,z\rangle-C_0
  =\rho_0|z|-C_0
  \ \ \text{for all }z\in\Rn.
\end{equation}
Let $y\in\Rn$, $A>|y|$ and $L=AB_2^n$. Clearly, $o\in L$, $o\in L+y$, and
\[
  (\chi_L)^*(z)=h_L(z)=A|z|
  \ \ \mathrm{and}\ \
  (\chi_{L+y})^*(z)=h_{L+y}(z)=A|z|+\langle y,z\rangle.
\]
It follows from $|y|<A$ and \eqref{eq:conjugate-linear-growth} that,
for all $z\in\Rn$,
\[
  0\le h_{L+y}(z)\le2A|z|
  \le\frac{2A}{\rho_0}\varphi^*(z)+\frac{2AC_0}{\rho_0},
\]
Similarly, the above inequality holds for $h_L$. Together with
$\chi_L(o)=\chi_{L+y}(o)=0$, \eqref{eq:condition-19} holds
for $g=\mathbf1_L$ and for $g=\mathbf1_{L+y}$. By Proposition~\ref{prop:normalized-case}, one has \begin{align}\label{eq:ball-variation}
  \delta\Is(f,\mathbf1_L)
  =2A\int_{\operatorname{int}K_f}
  |\nabla\varphi(x)|f(x)I_s(f,x)\,dx
  +A\int_{\partial K_f}b_s(f,x)\,d\mathcal H^{n-1}(x)<\infty,
\end{align}
which implies \eqref{eq:density-moment}. On the other hand, one has
\[
  (\varphi^*+th_{L+y})^*(x)=(\varphi^*+th_L)^*(x-ty)
  \ \ \text{for all }x\in\Rn.
\]
This implies that $f\oplus t\bullet\mathbf1_{L+y}$ is a translate of
$f\oplus t\bullet\mathbf1_L$, and
$\delta\Is(f,\mathbf1_{L+y})=\delta\Is(f,\mathbf1_L)$ due to
\eqref{scal}. Consequently, one gets
\begin{align*}
  0&=\delta\Is(f,\mathbf1_{L+y})-\delta\Is(f,\mathbf1_L)\\
  &=2\int_{\operatorname{int}K_f}
  \langle y,\nabla\varphi(x)\rangle f(x)I_s(f,x)\,dx
  +\int_{\partial K_f}\langle y,\nu_{K_f}(x)\rangle
    b_s(f,x)\,d\mathcal H^{n-1}(x),
\end{align*} where we have used Proposition~\ref{prop:normalized-case} for $g=\mathbf1_{L+y}$ and
$g=\mathbf1_L$, and \eqref{eq:density-moment} in the second equality. The desired formula \eqref{eq:density-centroid} follows, as $y\in\Rn$ is
arbitrary. This completes the
proof.\end{proof}

\begin{proof}[Proof of Theorem~\ref{thm:general-variation}]  By Proposition~\ref{prop:normalized-case}, to prove the theorem under
\eqref{Riesz-condition}, it is enough to remove the normalization
$\psi(o)=0$. To this end, assume that \eqref{Riesz-condition} holds. Then
$\psi(o)=-\inf\psi^*<\infty$. Let $\widetilde\psi=\psi-\psi(o)$ and
$\widetilde g=e^{-\widetilde\psi}$. Clearly, $\widetilde\psi(o)=0$,
$K_{\widetilde g}=K_g$, and
\[
  \widetilde\psi^*(z)=\psi^*(z)+\psi(o)
  \le\beta_1\varphi^*(z)+\beta_2+\psi(o)
  \ \ \text{for all }z\in\Rn.
\]
Hence, \eqref{eq:condition-19} holds with $g$ replaced by
$\widetilde g$ and $\beta_2$ replaced by $\beta_2+\psi(o)$. Moreover, one has
\[
  f\oplus t\bullet\widetilde g=e^{t\psi(o)}(f\oplus t\bullet g)
  =e^{t\psi(o)}f_t.
\]
It follows from \eqref{scal} that
\[
  \frac{\Is(f_t)-\Is(f)}{t}
  =e^{-t\psi(o)}
  \bigg(\frac{\Is(f\oplus t\bullet\widetilde g)-\Is(f)}{t}\bigg)
  +\bigg(\frac{e^{-t\psi(o)}-1}{t}\bigg)\,\Is(f).
\]
Letting $t\to0^+$, one gets
\begin{align*}
  \delta\Is(f,g)
  &=\lim_{t\to0^+}\frac{\Is(f_t)-\Is(f)}{t}\\
  &=\lim_{t\to0^+}e^{-t\psi(o)}
  \bigg(\frac{\Is(f\oplus t\bullet\widetilde g)-\Is(f)}{t}\bigg)
  +\lim_{t\to0^+}\bigg(\frac{e^{-t\psi(o)}-1}{t}\bigg)\,\Is(f)\\
  &=\delta\Is(f,\widetilde g)-\psi(o)\Is(f).
\end{align*}
It follows from $\widetilde\psi^*=\psi^*+\psi(o)$,
$K_{\widetilde g}=K_g$, \eqref{eq:automatic-amplitude-density} and
Proposition~\ref{prop:normalized-case} that
\begin{align}
  \delta\Is(f,g)
  &=\delta\Is(f,\widetilde g)-\psi(o)\Is(f) \nonumber \\
  &=2\int_{\operatorname{int}K_f}
    \big[\psi^*(\nabla\varphi(x))+\psi(o)\big]f(x)I_s(f,x)\,dx
    \nonumber \\
  &\quad+\int_{\partial K_f}h_{K_g}(\nu_{K_f}(x))b_s(f,x)\,
    d\mathcal H^{n-1}(x)-\psi(o)\Is(f) \nonumber \\
  &=2\int_{\operatorname{int}K_f}
    \psi^*(\nabla\varphi(x))f(x)I_s(f,x)\,dx
    +\int_{\partial K_f}h_{K_g}(\nu_{K_f}(x))b_s(f,x)\,
    d\mathcal H^{n-1}(x). \label{derive-d-s-f-g}
\end{align} This proves \eqref{eq:general-main}. We now prove that the two integrals in \eqref{eq:general-main} converge absolutely. Indeed,
$h_{K_g}(\nu_{K_f}(x))b_s(f,x)\ge0$ for $x\in\partial K_f$, and for $x\in\operatorname{int}K_f$,
$$
 |\psi^*(\nabla\varphi(x))|f(x)I_s(f,x)
 \le\big[\psi^*(\nabla\varphi(x))+\psi(o)\big]f(x)I_s(f,x)
 +|\psi(o)|f(x)I_s(f,x).
$$ Note that both terms on the right-hand
side are integrable due to Proposition~\ref{prop:normalized-case} and
\eqref{eq:automatic-amplitude-density}. Finally, $I_s(f,\cdot)$ is
finite almost everywhere on $\operatorname{int}K_f$ by part iii) of
Proposition~\ref{prop:density-is-level-curvature}, and $b_s(f,\cdot)$
is finite $\mathcal H^{n-1}$-almost everywhere on $\partial K_f$ by
Proposition~\ref{prop:density-moment-centroid}. This completes the
proof.\end{proof}

\section{The nonlocal energy Minkowski problem: necessary and sufficient conditions}
\label{sec:minkowski}
In this section, we will pose the Minkowski problem related to the
nonlocal energy of log-concave functions, and establish necessary and
sufficient conditions for the existence of solutions to this problem. In fact, \eqref{eq:general-main} suggests two Borel measures, one
defined on $\Rn$ and the other defined on $\sphere$. Their
definitions are given below.

\begin{definition}\label{def:nonlocal-energy-measure}
Let $f=e^{-\varphi}\in\LC$. Define $\mathcal F_s(f,\cdot)$, the
Euclidean nonlocal energy measure of $f$, to be the Borel measure on
$\Rn$ such that
\begin{equation}\label{eq:nonlocal-energy-measure}
 \int_{\Rn}h(z)\,d\mathcal F_s(f,z)
   = 2\int_{\operatorname{int}K_f}h(\nabla\varphi(x))f(x)I_s(f,x)\,dx
\end{equation}
holds for every Borel function $h:\Rn\to[0,\infty]$. Define
$\mathcal B_s(f,\cdot)$, the spherical nonlocal energy measure of
$f$, to be the Borel measure on $\sphere$ such that
\begin{equation}\label{eq:level-boundary-measure}
 \mathcal B_s(f,\eta)
 =\int_{\{x\in\partial K_f:\ \nu_{K_f}(x)\in \eta\}} b_s(f, x)\,
 d\mathcal H^{n-1} (x)
\end{equation}
holds for every Borel set $\eta\subset\sphere$. In particular,
$\mathcal B_s(f,\cdot)=0$ if $K_f=\Rn$.
\end{definition}

Clearly, both $\mathcal F_s(f,\cdot)$ and $\mathcal B_s(f,\cdot)$ are
Borel measures: the first one is the push-forward of the measure
$2f(x)I_s(f,x)\,dx$ on $\operatorname{int}K_f$ under $\nabla\varphi$,
and the second one is the push-forward of the measure
$b_s(f,x)\,d\mathcal H^{n-1}(x)$ on $\partial K_f$ under $\nu_{K_f}$.
They are well-defined for every $f\in\LC$, as $\nabla\varphi$
exists almost everywhere on $\operatorname{int}K_f$ and $\nu_{K_f}$
exists $\mathcal H^{n-1}$-almost everywhere on $\partial K_f$. Clearly, for
every $x_0\in\Rn$ and $c>0$, one has
\begin{equation}\label{eq:measure-scaling}
  \mathcal F_s(cf(\cdot+x_0),\cdot)=c\,\mathcal F_s(f,\cdot)
  \ \ \mathrm{and}\ \
  \mathcal B_s(cf(\cdot+x_0),\cdot)=c\,\mathcal B_s(f,\cdot).
\end{equation} Moreover, it follows from
\eqref{eq:automatic-amplitude-density} and \eqref{eq:nonlocal-energy-measure} with $h=1$
that \begin{equation}\label{eq:measure-total-mass}
  \mathcal F_s(f,\Rn)
  =2\int_{\operatorname{int}K_f}f(x)I_s(f,x)\,dx
  =\Is(f).
\end{equation} By parts i) and ii) of
Proposition~\ref{prop:density-is-level-curvature},  for every Borel
function $h:\Rn\to[0,\infty)$, one has,
\begin{align}\label{eq:positive-measure-level-form}
  \int_{\Rn}h(z)\,d\mathcal F_s(f,z)
  =2\int_{\operatorname{int}(K_f)\setminus P_f}
    h(\nabla\varphi(x))f(x)H_s(\{f\geq f(x)\},x)\,dx+2h(o)e^{-r_f}\Is(P_f).
\end{align} In particular, if $P_f$ has positive Lebesgue measure, then
$\mathcal F_s(f,\cdot)$ has an atom at $o$ of mass
$2e^{-r_f}\Is(P_f)$.  Moreover, formula \eqref{eq:general-main} can be rewritten in
terms of these two measures.

\begin{corollary}\label{cor:variation-two-measures}
Let $f=e^{-\varphi},g=e^{-\psi}\in\LC$ satisfy
\eqref{Riesz-condition}. Then
\begin{equation}\label{eq:two-measure-level-variation}
 \delta\Is(f,g)
 =\int_{\Rn}\psi^*(z)\,d\mathcal F_s(f,z)
  +\int_{\sphere}h_{K_g}(u)\,d\mathcal B_s(f,u).
\end{equation}
\end{corollary}

\begin{proof}
By \eqref{eq:level-boundary-measure}, for every Borel function
$\vartheta:\sphere\to[0,\infty]$, one has
\begin{equation}\label{eq:spherical-measure-functions}
 \int_{\sphere}\vartheta(u)\,d\mathcal B_s(f,u)
 =\int_{\partial K_f}\vartheta(\nu_{K_f}(x))b_s(f,x)\,
 d\mathcal H^{n-1}(x).
\end{equation}
It follows from \eqref{eq:general-main},
\eqref{eq:nonlocal-energy-measure} and
\eqref{eq:spherical-measure-functions} that
\begin{align*}
 \delta\Is(f,g)
 &=2\int_{\operatorname{int}K_f}
 \psi^*(\nabla\varphi(x))f(x)I_s(f,x)\,dx
 +\int_{\partial K_f}h_{K_g}(\nu_{K_f}(x))b_s(f,x)\,
 d\mathcal H^{n-1}(x)\\
 &=\int_{\Rn}\psi^*(z)\,d\mathcal F_s(f,z)
  +\int_{\sphere}h_{K_g}(u)\,d\mathcal B_s(f,u),
\end{align*}
where \eqref{eq:nonlocal-energy-measure} is applied to the positive
and the negative parts of $\psi^*$, which is allowed by the absolute
convergence in Theorem~\ref{thm:general-variation}. This completes
the proof.
\end{proof}

In view of Corollary \ref{cor:variation-two-measures}, we pose the following Minkowski problem.

\begin{problem}[The nonlocal energy Minkowski problem]
\label{prob:nonlocal-minkowski-2}
Let $\mu$ be a nonzero finite Borel measure on $\Rn$, and let $\nu$ be
a finite Borel measure on $\sphere$. Find necessary and sufficient
conditions on $\mu$ and $\nu$ for the existence of $f\in\LC$ satisfying
\[  \mathcal F_s(f,\cdot)=\mu  \ \ \text{and}\ \
  \mathcal B_s(f,\cdot)=\nu.\]
\end{problem}

Assume that $\varphi$ and the boundary of
$K_f$ are smooth enough. Then \eqref{eq:nonlocal-energy-measure} and
$z=\nabla\varphi(x)$ imply
\begin{equation}\label{eq:nonlocal-ma-density}
  \frac{d\mathcal F_s(f,z)}{dz}
  =2I_s(f,\nabla\varphi^*(z))
  f(\nabla\varphi^*(z))
  \det(\nabla^2\varphi^*(z)),
\end{equation}
while \eqref{eq:level-boundary-measure} and $u=\nu_{K_f}(x)$ imply
\begin{equation}\label{eq:nonlocal-ma-density-sphere}
  \frac{d\mathcal B_s(f,u)}{du}
  =b_s\bigl(f,\nu_{K_f}^{-1}(u)\bigr)
  \det\bigl(\nabla_S^2h_{K_f}(u)+h_{K_f}(u)\operatorname{Id}\bigr),
\end{equation}
where $\nabla_S^2$ denotes the Hessian on $\sphere$,
$\operatorname{Id}$ is the identity map, and
$\nu_{K_f}^{-1}(u)=\nabla h_{K_f}(u)$ is the inverse of the Gauss map
$\nu_{K_f}$. If the measures $\mu$ and $\nu$ have sufficiently smooth
density functions $h$ on $\Rn$ and $\varpi$ on $\sphere$,
respectively, then Problem~\ref{prob:nonlocal-minkowski-2} reduces to
the following Monge-Amp\`ere type partial differential equations:
\begin{equation}\label{eq:nonlocal-ma}
\left\{
\begin{aligned}
  h(z)
  &=2I_s(f,\nabla\varphi^*(z))
  f(\nabla\varphi^*(z))
  \det(\nabla^2\varphi^*(z)) \\
  \varpi(u)
  &=b_s\bigl(f,\nu_{K_f}^{-1}(u)\bigr)
  \det\bigl(\nabla_S^2h_{K_f}(u)+h_{K_f}(u)\operatorname{Id}\bigr),
\end{aligned}
\right.
\end{equation}
where $f=e^{-\varphi}$ is the unknown function. Note that, by
\eqref{eq:density-level-curvature}, for $z\ne o$,
$$
 I_s(f,\nabla\varphi^*(z))
 =H_s\bigl(\{f\ge f(\nabla\varphi^*(z))\},\nabla\varphi^*(z)\bigr).
$$
Hence, the first equation in \eqref{eq:nonlocal-ma} involves the
fractional mean curvature of the level sets of $f$.

\begin{proposition}\label{prop:mass-centroid}
Let $f\in\LC$. Then
\begin{equation}\label{eq:pair-necessary-moment}
 \int_{\Rn}|z|\,d\mathcal F_s(f,z)
 +\mathcal B_s(f,\sphere)<\infty
 \ \ \mathrm{and}\ \
 \int_{\Rn}z\,d\mathcal F_s(f,z)
 +\int_{\sphere}u\,d\mathcal B_s(f,u)=o.
\end{equation}
Moreover, $\mathcal F_s(f,\cdot)$ and $\mathcal B_s(f,\cdot)$ are not
both concentrated on $v^\perp$ for any $v\in\sphere$, i.e.,
\begin{equation}\label{eq:pair-necessary-direction}
 \int_{\Rn}|\langle z,v\rangle|\,d\mathcal F_s(f,z)
 +\int_{\sphere}|\langle u,v\rangle|\,d\mathcal B_s(f,u)>0
 \ \ \text{for all }v\in\sphere.
\end{equation}
If, in addition, $f$ is even, then both $\mathcal F_s(f,\cdot)$ and
$\mathcal B_s(f,\cdot)$ are even. In particular,
\begin{equation}\label{eq:centroid-obstruction}
 \int_{\Rn}z\,d\mathcal F_s(f,z)=o
 \ \ \mathrm{and}\ \
 \int_{\sphere}u\,d\mathcal B_s(f,u)=o.
\end{equation}
\end{proposition}

\begin{proof}
Let $f=e^{-\varphi}$ and $v\in\sphere$. We first prove
\eqref{eq:pair-necessary-moment}. Formula \eqref{eq:density-moment}
becomes the first one in \eqref{eq:pair-necessary-moment} if we let
$h(z)=|z|$ in \eqref{eq:nonlocal-energy-measure} and $\vartheta=1$ in
\eqref{eq:spherical-measure-functions}. Note that
$|\langle z,v\rangle|\le|z|$ for $z\in\Rn$ and
$|\langle u,v\rangle|\le1$ for $u\in\sphere$. It follows from the
first formula in \eqref{eq:pair-necessary-moment},
\eqref{eq:nonlocal-energy-measure} with $h(z)=\langle z,v\rangle$,
\eqref{eq:spherical-measure-functions} with
$\vartheta(u)=\langle u,v\rangle$, and \eqref{eq:density-centroid} that
\begin{align*}
 &\Big\langle\int_{\Rn}z\,d\mathcal F_s(f,z)
 +\int_{\sphere}u\,d\mathcal B_s(f,u),\,v\Big\rangle
 =\int_{\Rn}\langle z,v\rangle\,d\mathcal F_s(f,z)
 +\int_{\sphere}\langle u,v\rangle\,d\mathcal B_s(f,u)\\
 &\quad=2\int_{\operatorname{int}K_f}
 \langle\nabla\varphi(x),v\rangle f(x)I_s(f,x)\,dx
 +\int_{\partial K_f}\langle\nu_{K_f}(x),v\rangle b_s(f,x)\,
 d\mathcal H^{n-1}(x)=0.
\end{align*}
 The second formula in
\eqref{eq:pair-necessary-moment} follows from the  arbitrariness   of  $v\in\sphere$.

We now prove \eqref{eq:pair-necessary-direction}. It follows from
\eqref{eq:nonlocal-energy-measure},
\eqref{eq:spherical-measure-functions} and
\eqref{eq:level-form-homogeneous} with $h(z)=|\langle z,v\rangle|$ that
\begin{align}\label{eq:pair-directional-level-identity}
 &\int_{\Rn}|\langle z,v\rangle|\,d\mathcal F_s(f,z)
 +\int_{\sphere}|\langle u,v\rangle|\,d\mathcal B_s(f,u)\nonumber\\
 &\quad=2\int_{r_f}^\infty e^{-r}
   \int_{\partial E_r}|\langle\nu_{E_r}(x),v\rangle|
       H_s(E_r,x)\,d\mathcal H^{n-1}(x)\,dr.
\end{align}
Note that $E_{r_f+1}$ and $E_{r_f+2}$ are convex bodies. Hence, there
exist $x_1\in\Rn$ and $\rho_1>0$ such that
$x_1+\rho_1B_2^n\subset E_{r_f+1}$. Let $D>0$ be larger than the
diameter of $E_{r_f+2}$. For $r\in(r_f+1,r_f+2)$ and
$x\in\partial E_r$ such that $\nu_{E_r}(x)$ is unique, one has
$E_r\subset B_D(x)$. Denote by $\mathbb{H}^{-}$ the supporting
halfspace of $E_r$ at $x$. It follows from
\eqref{eq:convex-curvature-positive} and \eqref{eq:kernel-tail} that
$$
 H_s(E_r,x)
 =2\int_{\mathbb{H}^{-}\setminus E_r}\frac{dy}{|x-y|^{n+s}}
 \ge2\int_{\mathbb{H}^{-}\setminus B_D(x)}\frac{dy}{|x-y|^{n+s}}
 =\frac{n\omega_n}{sD^s}.
$$
Due to Cauchy's projection formula (see e.g.,
\cite[(5.80)]{Schneider}) and $x_1+\rho_1B_2^n\subset E_r$,  we have
$$ \int_{\partial E_r}|\langle\nu_{E_r}(x),v\rangle|\,
       d\mathcal H^{n-1}(x)
 =2\mathcal H^{n-1}(E_r|v^\perp)
 \ge2\omega_{n-1}\rho_1^{n-1}.$$
Together with \eqref{eq:pair-directional-level-identity}, one gets
\begin{align*}
 \int_{\Rn}|\langle z,v\rangle|\,d\mathcal F_s(f,z)
 +\int_{\sphere}|\langle u,v\rangle|\,d\mathcal B_s(f,u)
 &\ge\frac{4n\omega_n\omega_{n-1}\rho_1^{n-1}}{sD^s}
 \int_{r_f+1}^{r_f+2}e^{-r}\,dr\\
 &=\frac{4n\omega_n\omega_{n-1}\rho_1^{n-1}(e-1)}{sD^s\,e^{r_f+2}}>0.
\end{align*}

Finally, if $f$ is even, it can be easily checked from
\eqref{eq:nonlocal-energy-measure} and
\eqref{eq:level-boundary-measure} that both $\mathcal F_s(f,\cdot)$
and $\mathcal B_s(f,\cdot)$ are even. Then
\eqref{eq:centroid-obstruction} follows from the first formula in
\eqref{eq:pair-necessary-moment}. This completes the proof.
\end{proof}

In fact, Proposition~\ref{prop:mass-centroid} provides necessary
conditions for the nonlocal energy Minkowski problem, i.e.,
Problem~\ref{prob:nonlocal-minkowski-2}. The main goal of the rest of
this paper is to show that these conditions are also sufficient. To
this end, let $\mathcal M_2$ be the class of pairs $(\mu,\nu)$, where
$\mu$ is a nonzero finite Borel measure on $\Rn$ and $\nu$ is a finite
Borel measure on $\sphere$ (possibly zero), such that \eqref{centered}
and \eqref{eq:pair-nondegeneracy} hold, namely,
\begin{align*}
 &\int_{\Rn}|z|\,d\mu(z)<\infty
 \ \ \mathrm{and}\ \
 \int_{\Rn}z\,d\mu(z)+\int_{\sphere}u\,d\nu(u)=o,\\
 &c_{\mu,\nu}=\min_{v\in\sphere}
 \left\{
  \int_{\Rn}|\langle z,v\rangle|\,d\mu(z)
  +\int_{\sphere}|\langle u,v\rangle|\,d\nu(u)
 \right\}>0.
\end{align*}
Note that \eqref{eq:pair-nondegeneracy} is equivalent to the fact that
$\mu$ and $\nu$ are not both concentrated on $v^\perp$ for any
$v\in\sphere$, due to the continuity in $v\in\sphere$ of the integrals
in \eqref{eq:pair-nondegeneracy}. It follows from
\eqref{eq:measure-total-mass}, \eqref{eq:pair-necessary-moment} and
\eqref{eq:pair-necessary-direction} that
\begin{equation}\label{eq:necessity-M2}
 \bigl(\mathcal F_s(f,\cdot),\mathcal B_s(f,\cdot)\bigr)\in\mathcal M_2
 \ \ \text{for all }f\in\LC.
\end{equation}
With this notation, Theorem~\ref{thm:weak-two-measure-existence} asserts that
there exists $f\in\LC$ satisfying \eqref{eq:weak-two-measure-solution}
if and only if $(\mu,\nu)\in\mathcal M_2$.

The necessity in Theorem~\ref{thm:weak-two-measure-existence} follows
from \eqref{eq:necessity-M2}, and $\Is(f)=|\mu|$ follows from
\eqref{eq:measure-total-mass}. Hence, it remains to prove the
sufficiency. To this end, we shall study an optimization problem, for
which some notations are needed. Recall that $\mathcal C(\Rn)$ denotes
the set of proper lower semicontinuous convex functions from $\Rn$ to
$\R\cup\{+\infty\}$. For $\phi\in\mathcal C(\Rn)$, $z_0\in\operatorname{dom}\phi$, and $u\in\sphere$, let
\begin{equation}\label{eq:horizon-function}
 \phi^\infty(u)
 =\lim_{t\to\infty}\frac{\phi(z_0+tu)-\phi(z_0)}{t}.
\end{equation}
Note that the quotient in \eqref{eq:horizon-function} is increasing in
$t>0$ due to the convexity of $\phi$, and hence the limit exists.
Moreover, the limit is independent of $z_0$, and
\begin{equation}\label{eq:horizon-support-domain}
 \phi^\infty(u)
 =h_{\overline{\operatorname{dom}\phi^*}}(u)
 \ \ \text{for all }u\in\sphere
\end{equation}
(see e.g., \cite[Theorems~8.5 and 13.3]{Roc70}). In particular, $\phi^\infty=h_{K_g}$ on $\sphere$ if $g=e^{-\phi^*}$.
It follows from \eqref{eq:horizon-function} that, for $c\in\R$ and
$x_0\in\Rn$,
\begin{equation}\label{eq:horizon-constant-linear}
 (\phi+c+\langle x_0,\cdot\rangle)^\infty(u)
 =\phi^\infty(u)+\langle x_0,u\rangle
 \ \ \text{for all }u\in\sphere.
\end{equation}
For $(\mu,\nu)\in\mathcal M_2$, let
\begin{equation}\label{eq:pair-linear-functional}
 \mathcal L_{\mu,\nu}(\phi)
 =\int_{\Rn}\phi(z)\,d\mu(z)
  +\int_{\sphere}\phi^\infty(u)\,d\nu(u).
\end{equation} Let $x_0\in\operatorname{dom}\phi^*$. It follows from
\eqref{eq:prelim-fenchel} and \eqref{centered} that
$$ \int_{\Rn}\phi(z)\,d\mu(z)
 \ge\int_{\Rn}\bigl(\langle x_0,z\rangle-\phi^*(x_0)\bigr)\,d\mu(z)
 \ge-|x_0|\int_{\Rn}|z|\,d\mu(z)-\phi^*(x_0)|\mu|>-\infty,$$
where $|\mu|=\mu(\Rn)$. On the other hand,
\eqref{eq:horizon-support-domain} implies that
$$ \int_{\sphere}\phi^\infty(u)\,d\nu(u)
 \ge\int_{\sphere}\langle x_0,u\rangle\,d\nu(u)
 \ge-|x_0||\nu|>-\infty,$$
where $|\nu|=\nu(\sphere)$. Hence,
$\mathcal L_{\mu,\nu}(\phi)\in\R\cup\{+\infty\}$ is well-defined. Let $c\in\R$, $x_0\in\Rn$ and
$\widetilde\phi=\phi+c+\langle x_0,\cdot\rangle$. Then
$\widetilde\phi^*(x)=\phi^*(x-x_0)-c$, and hence
$\Is(e^{-\widetilde\phi^*})=e^c\,\Is(e^{-\phi^*})$ due to
\eqref{scal}. It follows from \eqref{centered},
\eqref{eq:horizon-constant-linear} and
\eqref{eq:pair-linear-functional} that
$$ \mathcal L_{\mu,\nu}(\widetilde\phi)
 =\mathcal L_{\mu,\nu}(\phi)+c|\mu|
 +\Big\langle x_0,\int_{\Rn}z\,d\mu(z)+\int_{\sphere}u\,d\nu(u)\Big\rangle
 =\mathcal L_{\mu,\nu}(\phi)+c|\mu|.$$

A function $\phi\in\mathcal C(\Rn)$ is said to be admissible if
$e^{-\phi^*}\in\LC$ and $\mathcal L_{\mu,\nu}(\phi)<\infty$. For
$(\mu,\nu)\in\mathcal M_2$ and an admissible function $\phi$, let
\begin{equation}\label{eq:pair-scale-invariant-functional}
 \mathcal G_{\mu,\nu}(\phi)
 =\mathcal L_{\mu,\nu}(\phi)-|\mu|\log\Is(e^{-\phi^*}).
\end{equation} Clearly,
if $\phi$ is admissible, then so is $\widetilde\phi$.
It can be checked that
\begin{equation}\label{eq:pair-affine-invariance}
 \mathcal G_{\mu,\nu}(\widetilde\phi)
 =\mathcal L_{\mu,\nu}(\phi)+c|\mu|
 -|\mu|\log\bigl(e^c\,\Is(e^{-\phi^*})\bigr)
 =\mathcal G_{\mu,\nu}(\phi).
\end{equation}

We now consider the following optimization problem:
\begin{equation}\label{eq:pair-optimization}
 \inf\Big\{\mathcal G_{\mu,\nu}(\phi):\ \phi\ \text{is admissible}\Big\}.
\end{equation}
To find a minimizer, we shall need three lemmas. In their proofs, the
following fact will be often used: if $\phi\in\mathcal C(\Rn)$ and
$\phi(o)=0$, then
\begin{equation}\label{eq:convex-scaling} \phi(\lambda z)\le\lambda\phi(z)+(1-\lambda)\phi(o)=\lambda\phi(z)
 \ \ \text{for all }z\in\Rn\ \text{and}\ \lambda\in[0,1].
\end{equation}

\begin{lemma}\label{lem:pair-pointwise-coercivity}
Let $(\mu,\nu)\in\mathcal M_2$ and $\Phi\in\mathcal C(\Rn)$ be such
that $\min\Phi=\Phi(o)=0$ and
$\mathcal L_{\mu,\nu}(\Phi^*)<\infty$. Then, for all $x\in\Rn$,
\begin{equation}\label{eq:pair-primal-linear-lower-bound}
 \Phi(x)\geq\frac1{|\mu|}\left(\frac{c_{\mu,\nu}}2|x|
 -\mathcal L_{\mu,\nu}(\Phi^*)\right).
\end{equation}
\end{lemma}

\begin{proof} Clearly,
\eqref{eq:pair-primal-linear-lower-bound} holds if
$x\notin\operatorname{dom}\Phi$.  Assume that
$x\in\operatorname{dom}\Phi$. By \eqref{eq:convex-scaling}, one has
$\Phi(tx)\le t\Phi(x)$ for all $t\in[0,1]$.
Let $\phi=\Phi^*$ and $a_+=\max\{a,0\}$ for $a\in\R$. Then,
$$ \phi(z)\ge\sup_{t\in[0,1]}\{\langle tx,z\rangle-\Phi(tx)\}
 \ge\sup_{t\in[0,1]}t\big(\langle x,z\rangle-\Phi(x)\big)
 =\big[\langle x,z\rangle-\Phi(x)\big]_+
 \ge\langle x,z\rangle_+-\Phi(x)$$ holds for all
$z\in\Rn$, where we have also used $\Phi(x)\ge0$ in the last inequality. Similarly, by
$o,x\in\operatorname{dom}\Phi$ and
\eqref{eq:horizon-support-domain}, one has
$\phi^\infty(u)\ge\langle x,u\rangle_+$ for all $u\in\sphere$.
Therefore,
\begin{align*}
 \mathcal L_{\mu,\nu}(\phi)
 &\geq\int_{\Rn}\langle x,z\rangle_+\,d\mu(z)
 +\int_{\sphere}\langle x,u\rangle_+\,d\nu(u)
 -|\mu|\Phi(x)\\
 &=\frac12\int_{\Rn}|\langle x,z\rangle|\,d\mu(z)
 +\frac12\int_{\sphere}|\langle x,u\rangle|\,d\nu(u)
 -|\mu|\Phi(x)\\
 &\geq\frac{c_{\mu,\nu}}2|x|-|\mu|\Phi(x),
\end{align*}
where we have used $a_+=\frac{|a|+a}{2}$, \eqref{centered},
\eqref{eq:pair-nondegeneracy}, and \eqref{eq:pair-linear-functional}. The desired result follows from a
rearrangement of the above inequality.
\end{proof}

\begin{lemma}\label{lem:pair-coercivity}
Let $(\mu,\nu)\in\mathcal M_2$ and $\phi\in\mathcal C(\Rn)$ be such
that $\phi\ge\phi(o)=0$. If $\Is(e^{-\phi^*})>0$, then
\begin{equation}\label{eq:pair-coercive-estimate}
 \mathcal L_{\mu,\nu}(\phi)
 \geq\frac{c_{\mu,\nu}}2
 \left(\frac{\Is(e^{-\phi^*})}{e\,\Is(e^{-|\cdot|})}
 \right)^{\frac{1}{n-s}}-|\mu|.
\end{equation}
\end{lemma}

\begin{proof} Without loss of generality, we assume that
$\mathcal L_{\mu,\nu}(\phi)<\infty$, as
\eqref{eq:pair-coercive-estimate} holds trivially if
$\mathcal L_{\mu,\nu}(\phi)=+\infty$. We now claim that
$o\in\operatorname{int}(\operatorname{dom}\phi)$. Otherwise,
$o\in\partial(\operatorname{dom}\phi)$, and hence there exists
$v\in\sphere$ such that $\langle z,v\rangle\ge0$ for all
$z\in\operatorname{dom}\phi$. As $\phi\ge\phi(o)=0$, one has
$\phi^*(o)=-\min\phi=0$, and hence $o\in\operatorname{dom}\phi^*$.
Together with \eqref{eq:horizon-support-domain}, one gets
$$
 \phi^\infty(u)=h_{\overline{\operatorname{dom}\phi^*}}(u)
 \ge\langle o,u\rangle=0
 \ \ \text{for all }u\in\sphere.
$$
It follows from \eqref{eq:pair-linear-functional} that
$$
 0\le\int_{\Rn}\phi(z)\,d\mu(z)\le\mathcal L_{\mu,\nu}(\phi)<\infty
 \ \ \mathrm{and}\ \
 0\le\int_{\sphere}\phi^\infty(u)\,d\nu(u)
 \le\mathcal L_{\mu,\nu}(\phi)<\infty.
$$
This further implies that $\phi(z)<\infty$ for $\mu$-almost every
$z\in\Rn$, i.e., $\mu$ is concentrated on $\operatorname{dom}\phi$,
and $\phi^\infty(u)<\infty$ for $\nu$-almost every $u\in\sphere$. For
such $u$, by \eqref{eq:horizon-function} with $z_0=o$, one has
$tu\in\operatorname{dom}\phi$ for all $t>0$. Hence,
$\langle tu,v\rangle\ge0$ for all $t>0$, i.e.,
$\langle u,v\rangle\ge0$. By \eqref{centered}, one gets
$$
 \int_{\Rn}|\langle z,v\rangle|\,d\mu(z)
 +\int_{\sphere}|\langle u,v\rangle|\,d\nu(u)
 =\int_{\Rn}\langle z,v\rangle\,d\mu(z)
 +\int_{\sphere}\langle u,v\rangle\,d\nu(u)=0,
$$
which contradicts \eqref{eq:pair-nondegeneracy}. This concludes that
$o\in\operatorname{int}(\operatorname{dom}\phi)$.

Let $K_\phi=\{z\in\Rn:\phi(z)\le1\}$ and
$r_\phi=\min_{v\in\sphere}h_{K_\phi}(v)$. Note that $\phi$ is
continuous on $\operatorname{int}(\operatorname{dom}\phi)$, $o\in\operatorname{int}(\operatorname{dom}\phi)$,  and
$\phi(o)=0$. Consequently,  $r_\phi>0$ and $r_\phi B_2^n\subseteq K_\phi$. Moreover,
$r_\phi<\infty$. Indeed, if $r_\phi=\infty$, then $K_\phi=\Rn$, i.e., $0\le\phi\le1$ on
$\Rn$. By \eqref{eq:convex-scaling} with $\lambda=\frac1t$, one has
$$\phi(z)\le\frac1t\phi(tz)\le\frac1t \ \ \ \mathrm{for\ all\ } z\in\Rn  \ \ \mathrm{and} \ \ t>1.$$ This implies $\phi=0$, and hence $e^{-\phi^*}=\mathbf1_{\{o\}}$, which contradicts $\Is(e^{-\phi^*})>0$. That is, we have shown that  $0<r_\phi<\infty$. By $r_\phi B_2^n\subseteq K_\phi$, one has
$$ \phi^*(x)\ge\sup_{z\in r_\phi B_2^n}\Big \{\langle x,z\rangle-\phi(z)\Big\}
 \ge r_\phi|x|-1  \ \ \text{for all }x\in\Rn.$$
Therefore, $e^{-\phi^*}$ is integrable. Together with
$\Is(e^{-\phi^*})>0$, the set $\operatorname{dom}\phi^*$ has nonempty
interior, and hence $e^{-\phi^*}\in\LC$. By Lemma~\ref{mon} and
\eqref{scal}, one gets
\begin{equation}\label{eq:pair-r-phi-bound}
 \Is(e^{-\phi^*})\le e\,\Is(e^{-r_\phi|\cdot|})
 =e\,r_\phi^{-(n-s)}\Is(e^{-|\cdot|}).
\end{equation}

Let $v_0\in\sphere$ be such that $h_{K_\phi}(v_0)=r_\phi$. For
$z\in\operatorname{dom}\phi$, by \eqref{eq:convex-scaling} with
$\lambda=\frac{1}{1+\phi(z)}$, one has
$$
 \frac{z}{1+\phi(z)}\in K_\phi
 \ \ \mathrm{and}\ \
 \langle z,v_0\rangle_+\le r_\phi\bigl(1+\phi(z)\bigr).
$$
Clearly, the above inequality also holds if
$z\notin\operatorname{dom}\phi$. Letting $z=tu$ for $u\in\sphere$ and
$t>0$, by \eqref{eq:horizon-function} with $z_0=o$ and $\phi(o)=0$,
one gets
$$
 \langle u,v_0\rangle_+
 =\lim_{t\to\infty}\frac{\langle tu,v_0\rangle_+}{t}
 \le r_\phi\lim_{t\to\infty}\frac{1+\phi(tu)}{t}
 =r_\phi\,\phi^\infty(u)
 \ \ \text{for all }u\in\sphere.
$$ Together with \eqref{centered}, \eqref{eq:pair-nondegeneracy} and
\eqref{eq:pair-linear-functional}, one gets
\begin{align*}
 \frac{c_{\mu,\nu}}2
 &\le\frac12\left(
  \int_{\Rn}|\langle z,v_0\rangle|\,d\mu(z)
  +\int_{\sphere}|\langle u,v_0\rangle|\,d\nu(u)\right)\\
 &=\int_{\Rn}\langle z,v_0\rangle_+\,d\mu(z)
  +\int_{\sphere}\langle u,v_0\rangle_+\,d\nu(u)\\
 &\le r_\phi\int_{\Rn}\bigl(1+\phi(z)\bigr)\,d\mu(z)
  +r_\phi\int_{\sphere}\phi^\infty(u)\,d\nu(u)
 =r_\phi\bigl(|\mu|+\mathcal L_{\mu,\nu}(\phi)\bigr),
\end{align*}
where we have used $a_+=\frac{|a|+a}{2}$. This further implies that
$$r_\phi^{-1}\le \frac{2\bigl(|\mu|+\mathcal L_{\mu,\nu}(\phi)\bigr)}{c_{\mu,\nu}}.$$
By \eqref{eq:pair-r-phi-bound} and $n-s>0$, one gets
$$
 \Is(e^{-\phi^*})
 \le e\,r_\phi^{-(n-s)}\,\Is(e^{-|\cdot|})
 \le e\,\Is(e^{-|\cdot|})
 \left(\frac{2\bigl(|\mu|+\mathcal L_{\mu,\nu}(\phi)\bigr)}
 {c_{\mu,\nu}}\right)^{n-s},
$$
which is exactly \eqref{eq:pair-coercive-estimate}. This completes the
proof.\end{proof}

\begin{lemma}\label{lem:pair-functional-compactness}
Let $(\mu,\nu)\in\mathcal M_2$ and $\phi_j\in\mathcal C(\Rn)$ be such
that $\phi_j(o)=\min\phi_j=0$ for all $j\ge1$. Assume that
$$
 \inf_{j\ge1}\Is(e^{-\phi_j^*})>0
 \ \ \mathrm{and}\ \
 \sup_{j\ge1}\mathcal L_{\mu,\nu}(\phi_j)<\infty.
$$
Then there exist a subsequence, still denoted by $\phi_j$, and
$\phi\in\mathcal C(\Rn)$ with $\phi(o)=\min\phi=0$ and
$e^{-\phi^*}\in\LC$, such that
\begin{equation}\label{eq:pair-energy-usc}
 \mathcal L_{\mu,\nu}(\phi)
 \leq\liminf_{j\to\infty}\mathcal L_{\mu,\nu}(\phi_j)
 \ \ \mathrm{and}\ \
 \Is(e^{-\phi^*})
 =\lim_{j\to\infty}\Is(e^{-\phi_j^*}).
\end{equation}
\end{lemma}

\begin{proof} By $\phi_j(o)=\min\phi_j=0$, one has $\min\phi_j^*=\phi_j^*(o)=0$. It
follows from Lemma~\ref{lem:pair-pointwise-coercivity} that, for all
$j\ge1$ and $x\in\Rn$,
\begin{equation}\label{eq:pair-uniform-primal-coercivity}
 \phi_j^*(x)\geq a_0|x|-b_0
 \ \ \mathrm{with}\ \
 a_0=\frac{c_{\mu,\nu}}{2|\mu|}>0
 \ \ \mathrm{and}\ \
 b_0=\frac{1}{|\mu|}\sup_{j\ge1}\mathcal L_{\mu,\nu}(\phi_j).
\end{equation} Together with $\min\phi_j^*=0$ and
\cite[Theorem~2.15]{LiMussnig}, there exist a subsequence,
still denoted by $\phi_j$, and $\phi\in\mathcal C(\Rn)$, such that
$\phi_j^*\to\phi^*$ in the following sense: for all $x\in\Rn$,
\begin{equation}\label{eq:pair-liminf-recovery}
 \phi^*(x)\le\liminf_{j\to\infty}\phi_j^*(x_j)
 \ \ \text{for all }x_j\to x
 \ \ \mathrm{and}\ \
 \phi^*(x)=\lim_{j\to\infty}\phi_j^*(x_j)
 \ \ \text{for some }x_j\to x.
\end{equation} Moreover, $\phi_j\to\phi$ in the same sense, due to
\cite[Theorem~11.34]{RockafellarWets}.
By \eqref{eq:pair-uniform-primal-coercivity} and
\eqref{eq:pair-liminf-recovery}, one has
\begin{equation}\label{eq:pair-limit-coercivity}
 \phi^*(x)\ge a_0|x|-b_0\ \ \text{for all }x\in\Rn
 \ \ \mathrm{and}\ \
 \min\phi^*=\phi^*(o)=0.
\end{equation}
Hence, $\phi(o)=\min\phi=0$.

We now prove the inequality in \eqref{eq:pair-energy-usc}. By
\eqref{eq:pair-liminf-recovery} for $\phi_j$ and $\phi$, one has
\begin{equation}\label{eq:pair-pointwise-liminf-finite}
 \phi(z)\leq\liminf_{j\to\infty}\phi_j(z)
 \ \ \text{for all }z\in\Rn.
\end{equation}
Let $x\in\operatorname{dom}\phi^*$. By
\eqref{eq:pair-liminf-recovery}, there exists $x_j\to x$ such that
$\phi_j^*(x_j)\to\phi^*(x)<\infty$. In particular,
$x_j\in\operatorname{dom}\phi_j^*$ for large $j$. Together with
\eqref{eq:horizon-support-domain}, one gets
$\phi_j^\infty(u)\geq\langle x_j,u\rangle$ for all $u\in\sphere$. Letting $j\to\infty$, one gets $$ \liminf_{j\to\infty}\phi_j^\infty(u)
 \ge\lim_{j\to\infty}\langle x_j,u\rangle
 =\langle x,u\rangle
 \ \ \text{for all }x\in\operatorname{dom}\phi^*
 \ \text{and}\ u\in\sphere.$$
Taking the supremum over $x\in\operatorname{dom}\phi^*$, it follows
from \eqref{eq:horizon-support-domain} that
\begin{equation}\label{eq:pair-pointwise-liminf-horizon}
 \phi^\infty(u)
 =\sup_{x\in\operatorname{dom}\phi^*}\langle x,u\rangle
 \leq\liminf_{j\to\infty}\phi_j^\infty(u)
 \ \ \text{for all }u\in\sphere.
\end{equation} Note that all functions in \eqref{eq:pair-pointwise-liminf-finite} and
\eqref{eq:pair-pointwise-liminf-horizon} are nonnegative. By Fatou's
lemma, one gets
$$ \mathcal L_{\mu,\nu}(\phi)
 \leq\liminf_{j\to\infty}\mathcal L_{\mu,\nu}(\phi_j)<\infty.$$

Finally, we prove the equality in \eqref{eq:pair-energy-usc} and
$e^{-\phi^*}\in\LC$. For $\tau\in(0,1)$, let
$$
 K_{j,\tau}=\big\{e^{-\phi_j^*}\geq\tau\big\}
 =\big\{\phi_j^*\leq-\log\tau\big\}
 \ \ \mathrm{and}\ \
 K_\tau=\big\{e^{-\phi^*}\geq\tau\big\}
 =\big\{\phi^*\leq-\log\tau\big\}.
$$ Note that $-\log\tau>0=\min\phi^*$. It follows from
\eqref{eq:pair-liminf-recovery} and \cite[Lemma~2.4]{LiMussnig} that
$K_{j,\tau}\to K_\tau$ in the Hausdorff metric as $j\to\infty$ for all
$\tau\in(0,1)$. As $\Is$ is continuous with respect to the Hausdorff
metric, one has
\begin{equation}\label{eq:pair-level-energy-pointwise}
 \lim_{j\to\infty}\Is(K_{j,\tau})=\Is(K_\tau)
 \ \ \text{for all }\tau\in(0,1).
\end{equation}
On the other hand, by \eqref{eq:pair-uniform-primal-coercivity}, one
has $a_0|x|-b_0\le\phi_j^*(x)\le-\log\tau$ for $x\in K_{j,\tau}$.
Together with \eqref{eq:perimeter-monotone}, one gets, for all $j\ge1$
and $\tau\in(0,1)$,
$$
 K_{j,\tau}\subseteq R(\tau)B_2^n
 \ \ \mathrm{and}\ \
 0\leq\Is(K_{j,\tau})\leq R(\tau)^{n-s}\Is(B_2^n)
 \ \ \mathrm{with}\ \
 R(\tau)=\frac{b_0+|\log\tau|}{a_0}.
$$
Note that $R(\tau)^{n-s}$ is integrable on $(0,1)$, as
$$
 \int_0^1R(\tau)^{n-s}\,d\tau
 =\frac{1}{a_0^{n-s}}\int_0^\infty(b_0+r)^{n-s}e^{-r}\,dr<\infty,
$$
where we have used the substitution $\tau=e^{-r}$. Therefore,
$$
 \lim_{j\to\infty}\Is(e^{-\phi_j^*})
 =2\lim_{j\to\infty}\int_0^1\Is(K_{j,\tau})\,d\tau
 =2\int_0^1\Is(K_\tau)\,d\tau
 =\Is(e^{-\phi^*}),
$$
where we have used \eqref{co-area} in the first and the last
equalities, and \eqref{eq:pair-level-energy-pointwise} and the
dominated convergence theorem in the second one. Note that
\eqref{co-area} also holds for $e^{-\phi^*}$, as its proof only uses the
layer-cake representation. Together with
$\inf_{j\ge1}\Is(e^{-\phi_j^*})>0$, one gets $\Is(e^{-\phi^*})>0$, and
hence $\operatorname{dom}\phi^*$ has nonempty interior. By
\eqref{eq:pair-limit-coercivity}, one gets that $e^{-\phi^*}$ has
positive finite integral, i.e., $e^{-\phi^*}\in\LC$. This completes the
proof.
\end{proof}

We are now in a position to show the following proposition.

\begin{proposition}\label{prop:pair-minimizer}
Let $(\mu,\nu)\in\mathcal M_2$. Then the optimization problem
\eqref{eq:pair-optimization} has a minimizer $\phi_0$ with
$\phi_0(o)=\min\phi_0=0$.
\end{proposition}

 \begin{proof} Let $\phi$ be admissible. As $e^{-\phi^*}\in\LC$, it follows from
\eqref{In.CF13-11} that $\phi^*$ is coercive, and hence $\phi^*$
attains its minimum at some $x_\phi\in\Rn$. Let
$$\widetilde\phi=\phi+\phi^*(x_\phi)-\langle x_\phi,\cdot\rangle.$$ Then
$\widetilde\phi$ is admissible, and
$$
 \widetilde\phi^*(x)=\phi^*(x+x_\phi)-\phi^*(x_\phi)\ge0
 =\widetilde\phi^*(o)
 \ \ \text{for all }x\in\Rn.
$$
Hence, $\widetilde\phi(o)=\min\widetilde\phi=0$. Moreover,
$\mathcal G_{\mu,\nu}(\widetilde\phi)=\mathcal G_{\mu,\nu}(\phi)$ due
to \eqref{eq:pair-affine-invariance}. Therefore, it is enough to
consider admissible functions $\phi$ with $\phi(o)=\min\phi=0$. For
such $\phi$, it follows from
\eqref{eq:pair-scale-invariant-functional} and
Lemma~\ref{lem:pair-coercivity} that
\begin{equation}\label{eq:pair-functional-energy-lower}
 \mathcal G_{\mu,\nu}(\phi)
 \geq A\,\Is(e^{-\phi^*})^{\frac{1}{n-s}}
 -|\mu|-|\mu|\log\Is(e^{-\phi^*})
 \ \ \mathrm{with}\ \
 A=\frac{c_{\mu,\nu}}2\bigl(e\,\Is(e^{-|\cdot|})\bigr)^{-\frac{1}{n-s}}.
\end{equation}
Note that the function $\tau\mapsto A\tau^{\frac{1}{n-s}}-|\mu|\log\tau$ is continuous
on $(0,\infty)$, and tends to $+\infty$ as $\tau\to0^+$ and as
$\tau\to\infty$. Hence, it is bounded from below, and the infimum in
\eqref{eq:pair-optimization} is greater than $-\infty$. On the other
hand, let $\phi_1(z)=|z|$. Then $e^{-\phi_1^*}=\mathbf1_{B_2^n}\in\LC$
and
$$
 \mathcal L_{\mu,\nu}(\phi_1)
 =\int_{\Rn}|z|\,d\mu(z)+|\nu|<\infty.
$$ Hence, $\phi_1$ is admissible and the infimum in
\eqref{eq:pair-optimization} is finite.

Let $\phi_j$ be a minimizing sequence of admissible functions with
$\phi_j(o)=\min\phi_j=0$. Clearly, $\mathcal G_{\mu,\nu}(\phi_j)$
is bounded from above. By \eqref{eq:pair-functional-energy-lower}, one
has $$ \sup_{j\ge1}\Big[A\,\Is(e^{-\phi_j^*})^{\frac{1}{n-s}}
 -|\mu|-|\mu|\log\Is(e^{-\phi_j^*})\Big]
 \le\sup_{j\ge1}\mathcal G_{\mu,\nu}(\phi_j)<\infty.$$
Recall that the function
$\tau\mapsto A\tau^{\frac{1}{n-s}}-|\mu|\log\tau$ tends to
$+\infty$ as $\tau\to0^+$ and as $\tau\to\infty$. Hence,
\begin{equation}\label{eq:pair-minimizer-energy-window}
 0<\inf_{j\ge1}\Is(e^{-\phi_j^*})
 \le\sup_{j\ge1}\Is(e^{-\phi_j^*})<\infty.
\end{equation} It follows from \eqref{eq:pair-scale-invariant-functional} that
$$\sup_{j\ge1}\mathcal L_{\mu,\nu}(\phi_j)
 =\sup_{j\ge1}\big[\mathcal G_{\mu,\nu}(\phi_j)
 +|\mu|\log\Is(e^{-\phi_j^*})\big]<\infty.$$
Together with \eqref{eq:pair-minimizer-energy-window}, the assumptions
of Lemma~\ref{lem:pair-functional-compactness} hold for $\phi_j$.
Hence, there exist a subsequence, still denoted by $\phi_j$, and
$\phi_0\in\mathcal C(\Rn)$ with $\phi_0(o)=\min\phi_0=0$ and
$e^{-\phi_0^*}\in\LC$, such that
$$
 \mathcal L_{\mu,\nu}(\phi_0)
 \le\liminf_{j\to\infty}\mathcal L_{\mu,\nu}(\phi_j)<\infty
 \ \ \mathrm{and}\ \
 \Is(e^{-\phi_0^*})=\lim_{j\to\infty}\Is(e^{-\phi_j^*}).
$$ In particular, $\phi_0$ is admissible. It follows from
\eqref{eq:pair-scale-invariant-functional} that
\begin{align*}
 \mathcal G_{\mu,\nu}(\phi_0)
 &=\mathcal L_{\mu,\nu}(\phi_0)-|\mu|\log\Is(e^{-\phi_0^*})\\
 &\le\liminf_{j\to\infty}\mathcal L_{\mu,\nu}(\phi_j)
 -|\mu|\lim_{j\to\infty}\log\Is(e^{-\phi_j^*})\\
 &=\liminf_{j\to\infty}
 \big[\mathcal L_{\mu,\nu}(\phi_j)-|\mu|\log\Is(e^{-\phi_j^*})\big]\\
 &=\lim_{j\to\infty}\mathcal G_{\mu,\nu}(\phi_j)
 \leq\mathcal G_{\mu,\nu}(\phi_0),
\end{align*}
where the last inequality follows from the facts that $\phi_j$ is a
minimizing sequence and $\phi_0$ is admissible. Hence, all inequalities
above are equalities, and $\phi_0$ is a minimizer, as desired.  \end{proof}

To show that the minimizer in Proposition~\ref{prop:pair-minimizer}
yields a solution to Problem~\ref{prob:nonlocal-minkowski-2}, we shall
need two lemmas on the variation of $\Is$. The first one will be used
to identify the measure $\mu$.

\begin{lemma}\label{prop:weak-classical-consistency}
Let $f=e^{-\varphi}\in\LC$ and $\eta:\Rn\to\R$ be a bounded continuous
function. If $f_t=e^{-(\varphi^*+t\eta)^*}$, then
\begin{equation}\label{eq:bounded-test-lower-bound}
 \liminf_{t\to0^{+}}\frac{\Is(f_t)-\Is(f)}t
 \ge\int_{\Rn}\eta(z)\,d\mathcal F_s(f,z).
\end{equation}
\end{lemma}

\begin{proof}
Let $C_1>0$ be a constant such that $|\eta|\le C_1$ on $\Rn$. Clearly,
\begin{equation}\label{eq:bounded-dual-sandwich}
 \varphi-|t|C_1\le(\varphi^*+t\eta)^*\le\varphi+|t|C_1
 \ \ \text{and}\ \
 |f_t-f|\le(e^{|t|C_1}-1)f.
\end{equation}
In particular, $f_t\in\LC$ and $f_t=f=0$ outside $K_f$. Let
$\varepsilon>0$, and $\mathcal I_{s,\varepsilon}$ and
$I_{s,\varepsilon}$ be given in \eqref{eq:truncated-densities}.
It can be easily checked that, for $x,y\in\Rn$,
$$ |f_t(x)-f_t(y)|-|f(x)-f(y)|
 \ge\operatorname{sgn}(f(x)-f(y))
 \big[(f_t-f)(x)-(f_t-f)(y)\big].$$ Together with \eqref{eq:truncated-densities}, one gets
\begin{align}
 \mathcal I_{s,\varepsilon}(f_t)-\mathcal I_{s,\varepsilon}(f)
 &\ge\iint_{\{|x-y|>\varepsilon\}}
 \frac{\operatorname{sgn}(f(x)-f(y))
 \big[(f_t-f)(x)-(f_t-f)(y)\big]}{|x-y|^{n+s}}\,dx\,dy
 \nonumber\\
 &=2\iint_{\{|x-y|>\varepsilon\}}
 \frac{\operatorname{sgn}(f(x)-f(y))\,(f_t-f)(x)}{|x-y|^{n+s}}
 \,dy\,dx
 \nonumber\\
 &=2\int_{\Rn}(f_t(x)-f(x))I_{s,\varepsilon}(f,x)\,dx,
 \label{eq:truncated-convex-lower-bound}
\end{align}
where we have used the symmetry in $x$ and $y$ in the first equality.
Note that all integrals above converge absolutely, due to
\eqref{eq:kernel-tail} and the integrability of
$f_t-f$. Recall that $0\le I_{s,\varepsilon}(f,x)\le I_s(f,x)$ for almost every  
$x\in\operatorname{int}K_f$, and that $fI_s(f,\cdot)$ is integrable on
$\operatorname{int}K_f$ due to \eqref{eq:automatic-amplitude-density}.
Letting $\varepsilon\to0^+$ in \eqref{eq:truncated-convex-lower-bound},
by \eqref{eq:bounded-dual-sandwich} and the dominated convergence
theorem, one gets
\begin{equation}\label{eq:untruncated-convex-lower-bound}
 \Is(f_t)-\Is(f)
 \ge2\int_{\operatorname{int}K_f}(f_t(x)-f(x))I_s(f,x)\,dx.
\end{equation} On the other hand, by
Lemma~\ref{rotem}, one has, for almost every
$x\in\operatorname{int}K_f$,
$$ \lim_{t\to0^+}\frac{f_t(x)-f(x)}{t}=\eta(\nabla\varphi(x))f(x).$$ Dividing \eqref{eq:untruncated-convex-lower-bound} by $t>0$ and
letting $t\to0^+$, by \eqref{eq:nonlocal-energy-measure}, \eqref{eq:bounded-dual-sandwich}, and the dominated convergence
theorem, one gets the desired inequality as follows: $$
 \liminf_{t\to0^{+}}\frac{\Is(f_t)-\Is(f)}t
 \ge2\int_{\operatorname{int}K_f}
 \eta(\nabla\varphi(x))f(x)I_s(f,x)\,dx
 =\int_{\Rn}\eta(z)\,d\mathcal F_s(f,z).$$
This completes the proof.
\end{proof}

The second one is a two-sided variation for support functions, which
will be used to identify the measure $\nu$.

\begin{lemma}\label{lem:convexbodies}
Let $f=e^{-\varphi}\in\LC$ and $L\subset\Rn$ be a convex body. If
$f_t=e^{-(\varphi^*+th_L)^*}$, then $f_t\in\LC$ for all sufficiently
small $|t|$, and
\begin{align}\label{eq:wulff-two-sided}
 \frac{d}{dt}\Is(f_t)\Big|_{t=0}
 =\int_{\Rn}h_L(z)\,d\mathcal F_s(f,z)
 +\int_{\sphere}h_L(u)\,d\mathcal B_s(f,u),
\end{align}
where the two integrals converge absolutely.
\end{lemma}

\begin{proof} We first show that it is enough to consider the case
$o\in\operatorname{int}K_f$ and $o\in L$. Let
$x_0\in\operatorname{int}K_f$ and $y_0\in L$. If $f$ and $L$ are
replaced by $f(\cdot+x_0)$ and $L-y_0$, then $\varphi^*$ and $h_L$ are
replaced by $\varphi^*-\langle x_0,\cdot\rangle$ and
$h_L-\langle y_0,\cdot\rangle$. Hence, $f_t$ is replaced by
$f_t(\cdot+x_0+ty_0)$, due to
$$ \big(\varphi^*-\langle x_0,\cdot\rangle
 +t(h_L-\langle y_0,\cdot\rangle)\big)^*(x)
 =\big(\varphi^*+th_L-\langle x_0+ty_0,\cdot\rangle\big)^*(x)
 =(\varphi^*+th_L)^*(x+x_0+ty_0).$$
Together with \eqref{scal}, the left-hand side of
\eqref{eq:wulff-two-sided} is unchanged. So is the right-hand side, as
it follows from \eqref{eq:measure-scaling} and the second formula in
\eqref{eq:pair-necessary-moment} that
\begin{align*}
 &\int_{\Rn}h_{L-y_0}(z)\,d\mathcal F_s(f(\cdot+x_0),z)
 +\int_{\sphere}h_{L-y_0}(u)\,d\mathcal B_s(f(\cdot+x_0),u)\\
 &\quad=\int_{\Rn}h_L(z)\,d\mathcal F_s(f,z)
 +\int_{\sphere}h_L(u)\,d\mathcal B_s(f,u)
 -\Big\langle y_0,\int_{\Rn}z\,d\mathcal F_s(f,z)
 +\int_{\sphere}u\,d\mathcal B_s(f,u)\Big\rangle\\
 &\quad=\int_{\Rn}h_L(z)\,d\mathcal F_s(f,z)
 +\int_{\sphere}h_L(u)\,d\mathcal B_s(f,u).
\end{align*}

From now on, assume that $o\in\operatorname{int}K_f$ and $o\in L$. Let
$\rho_0>0$ and $R>0$ be such that
$\rho_0B_2^n\subset\operatorname{int}K_f$ and $L\subset RB_2^n$, and
$C_0=\sup_{\rho_0B_2^n}\varphi<\infty$. Then, for all $z\in\Rn$,
\begin{equation}\label{eq:wulff-linear-growth}
 \varphi^*(z)\geq\rho_0|z|-C_0
 \ \ \mathrm{and}\ \
 0\le h_L(z)\leq R|z|
 \leq\frac R{\rho_0}\varphi^*(z)+\frac{RC_0}{\rho_0}.
\end{equation}
In particular, the two integrals in \eqref{eq:wulff-two-sided}
converge absolutely due to the first formula in
\eqref{eq:pair-necessary-moment}. For $t\ge0$, one has
$f_t=f\oplus t\bullet\mathbf1_L\in\LC$. By
\eqref{eq:wulff-linear-growth}, condition \eqref{Riesz-condition}
holds for $g=\mathbf1_L$. It follows from
\eqref{eq:nonlocal-energy-measure},
\eqref{eq:two-measure-level-variation},
\eqref{eq:spherical-measure-functions} and
\eqref{eq:level-form-homogeneous} with $h=h_L$ that
\begin{align}
 \frac{d}{dt}\Is(f_t)\Big|_{t=0^{+}}
 &=\int_{\Rn}h_L(z) \,d\mathcal F_s(f,z)
 +\int_{\sphere}h_L(u)\,d\mathcal B_s(f,u)
 \nonumber\\
 &=2\int_{r_f}^\infty e^{-r}
 \int_{\partial E_r}h_L(\nu_{E_r})H_s(E_r,\cdot)
 \,d\mathcal H^{n-1}\,dr.
 \label{eq:wulff-functional-right}
\end{align}

We now compute the left derivative. To this end, let $\tau>0$ be such
that $\tau R<\frac{\rho_0}{2}$. Note that
$f_{-\tau}=e^{-(\varphi^*-\tau h_L)^*}$ and
\begin{align}\label{varphi-h-L---1}
 (\varphi^*-\tau h_L)^*(x)
 =\sup_{z\in\Rn}\sup_{y\in L}
   \{\langle x+\tau y,z\rangle-\varphi^*(z)\}
 =\sup_{y\in L}\varphi(x+\tau y),
\end{align}
which is convex and lower semicontinuous. Moreover, $f_{-\tau}\le f$
due to $o\in L$. If $|x|\le\frac{\rho_0}{2}$, then
$x+\tau L\subset\rho_0B_2^n$, and hence
$\sup_{y\in L}\varphi(x+\tau y)\le C_0$, i.e.,
$f_{-\tau}(x)\ge e^{-C_0}$. Therefore, $f_{-\tau}$ has positive finite
integral, and $f_{-\tau}\in\LC$. For $r\in\R$, one has
\begin{equation}\label{eq:wulff-functional-levels}
 \big\{f_{-\tau}\geq e^{-r}\big\}
 =\big\{x\in\Rn:x+\tau L\subset E_r\big\}
 =E_r\ominus\tau L,
\end{equation}
where $E_r\ominus\tau L$ is defined in \eqref{eq:inner-parallel}. For $r>r_f$, $E_r$ is a convex body, and $E_r\ominus\tau L$ is the
Wulff shape of $h_{E_r}-\tau h_L$. It follows from \eqref{eq:perimeter-chord-identity}, \eqref{eq:nonsmooth-ray-curvature}, and \cite[Lemma~5.3 and Theorem~5.5]{LXYZ} (for $q=1-s$ and $g=-h_L$) that
\begin{equation}\label{eq:wulff-functional-level-derivative}
 \lim_{\tau\to0^{+}}
 \frac{\Is(E_r)-\Is(E_r\ominus\tau L)}{\tau}
 =\int_{\partial E_r}h_L(\nu_{E_r}(x))H_s(E_r,x)
    \,d\mathcal H^{n-1}(x).
\end{equation}
If $n=1$,
\eqref{eq:wulff-functional-level-derivative} follows from a direct
computation for intervals.

We now estimate the quotient in
\eqref{eq:wulff-functional-level-derivative}. For a convex body $K$,
let $\rho(K)$ be its inradius and
$S(K)=\mathcal H^{n-1}(\partial K)$. In the following, $C_{n,s}>0$
denotes a constant depending only on $n$ and $s$, which may change
from line to line. Recall that
$\int_{\mathcal A(n,1)}|K\cap\ell|\,d\ell=|K|$ and the measure of the
lines meeting $K$ is $\frac{\omega_{n-1}}{n\omega_n}S(K)$ (see e.g.,
\cite[(1.12)]{LXYZ}). By H\"older's inequality, one has
$$
 \int_{\mathcal A(n,1)}|K\cap\ell|^{1-s}\,d\ell
 \le
 \left(\int_{\mathcal A(n,1)}|K\cap\ell|\,d\ell\right)^{1-s}
 \left(\frac{\omega_{n-1}}{n\omega_n}S(K)\right)^s
 =\left(\frac{\omega_{n-1}}{n\omega_n}\right)^s
 |K|^{1-s}S(K)^s.
$$
For $x\in K$, let $d(x)=\operatorname{dist}(x,\partial K)$. Note that
$d$ is a Lipschitz function with $|\nabla d|=1$ almost everywhere in
$K$, and $\max_K d=\rho(K)$. Moreover, for $a\in[0,\rho(K))$, one has
$$\big \{x\in K:d(x)\ge a\big\}
 =\big\{x\in\Rn:x+aB_2^n\subset K\big\}
 =K\ominus aB_2^n\subseteq K,$$
and hence $\{x\in K:d(x)=a\}=\partial(K\ominus aB_2^n)$. It follows
from the coarea formula that
$$ |K| =\!\! \int_K|\nabla d(x)|\,dx =\! \int_0^{\rho(K)}\!\!
     \mathcal H^{n-1}\bigl(\{x\in K:d(x)=a\}\bigr)\,da
 =\!\int_0^{\rho(K)}\!\! S(K\ominus aB_2^n)\,da
 \le\rho(K)S(K), $$
where we have used $S(K\ominus aB_2^n)\le S(K)$. Together with \eqref{eq:perimeter-chord-identity}, one gets \begin{equation}\label{eq:wulff-perimeter-inradius}
 \Is(K)  =\frac{n\omega_n}{s(1-s)}
   \int_{\mathcal A(n,1)}|K\cap\ell|^{1-s}\,d\ell
 \le C_{n,s}|K|^{1-s}S(K)^s
 \le C_{n,s}S(K)\rho(K)^{1-s}.
\end{equation} Let $x_K\in K$ be such that $x_K+\rho(K)B_2^n\subset K$. Assume that
$\tau R\le\rho(K)$. As $h_L\le R\le\frac{R}{\rho(K)}h_{K-x_K}$ on
$\sphere$, it follows from the proof of \cite[Lemma~5.4]{LXYZ} that
$$
 x_K+\left(1-\frac{\tau R}{\rho(K)}\right)(K-x_K)
 \subset K\ominus\tau L\subset K.
$$ Together with \eqref{eq:perimeter-monotone}, the homogeneity of $\Is$, and
$1-(1-a)^{n-s}\le na$ for $a\in[0,1]$, one gets
$$
 0\le\Is(K)-\Is(K\ominus\tau L)
 \le\left[1-\left(1-\frac{\tau R}{\rho(K)}\right)^{n-s}\right]\Is(K)
 \le\frac{n\tau R}{\rho(K)}\Is(K)\ \ \mathrm{for}\ \ \tau R\le\rho(K).
$$
If $\tau R>\rho(K)$, then
$$0\le\Is(K)-\Is(K\ominus\tau L)\le\Is(K)<\frac{\tau R}{\rho(K)}\Is(K),$$
where $\Is(K\ominus\tau L)=0$ if $K\ominus\tau L=\emptyset.$
In both cases, by \eqref{eq:wulff-perimeter-inradius}, one gets, for
all $\tau>0$,
\begin{equation}\label{eq:wulff-erosion-difference-bound}
 0\leq\frac{\Is(K)-\Is(K\ominus\tau L)}{\tau}
 \leq\frac{nR}{\rho(K)}\Is(K)
 \leq C_{n,s}R\,S(K)\rho(K)^{-s}.
\end{equation} We now apply \eqref{eq:wulff-erosion-difference-bound} to $K=E_r$ for
$r>r_f$. Let $x_1+\rho_1B_2^n\subset E_{r_f+1}$ and $\bar x\in P_f$. By the convexity of $\varphi$, one has
$(1-a)\bar x+aE_{r_f+1}\subset E_{r_f+a}$ for $a\in(0,1]$. Hence,
$E_r$ contains a ball of radius $\rho_1(r-r_f)$ if $r\in(r_f,r_f+1]$,
and $E_r\supset E_{r_f+1}$ contains a ball of radius $\rho_1$ if
$r>r_f+1$, i.e.,
$$\rho(E_r)\geq\rho_1\min\{r-r_f,1\}.$$ By \eqref{In.CF13-11}, $E_r$ is
contained in a ball of radius $C(1+r-r_f)$, and hence
$S(E_r)\leq C(1+r-r_f)^{n-1}$. Therefore, for all $r>r_f$ and
$\tau>0$, one has
\begin{equation}\label{eq:wulff-level-integrable-majorant}
 0\leq2e^{-r}\times \bigg(
 \frac{\Is(E_r)-\Is(E_r\ominus\tau L)}{\tau}\bigg)
 \leq Ce^{-r}(1+r-r_f)^{n-1}\min\{r-r_f,1\}^{-s},
\end{equation}
where $C>0$ is a constant independent of $r$ and $\tau$. Note that the
right-hand side is integrable on $(r_f,\infty)$ due to $s\in(0,1)$.

Finally, it follows from \eqref{co-area},
\eqref{eq:wulff-functional-levels},
\eqref{eq:wulff-functional-level-derivative},
\eqref{eq:wulff-level-integrable-majorant} and the dominated
convergence theorem that
\begin{align*}
 \frac{d}{dt}\Is(f_t)\Big|_{t=0^{-}}
 &=\lim_{\tau\to0^{+}}\frac{\Is(f)-\Is(f_{-\tau})}{\tau}\\ &
 =\lim_{\tau\to0^{+}}2\int_{r_f}^\infty e^{-r}\,
 \frac{\Is(E_r)-\Is(E_r\ominus\tau L)}{\tau}\,dr\\
 &=2\int_{r_f}^\infty e^{-r} \int_{\partial E_r}h_L(\nu_{E_r}(x))H_s(E_r,x)\,d\mathcal H^{n-1}(x)\,dr. \end{align*}
Together with \eqref{eq:wulff-functional-right}, one gets
\eqref{eq:wulff-two-sided}. This completes the proof.
\end{proof}

We are now in a position to prove the sufficiency in
Theorem~\ref{thm:weak-two-measure-existence} (see also
\cite{FalahRotem} for the surface area measures of log-concave
functions).

 \begin{proof}[Proof of Theorem~\ref{thm:weak-two-measure-existence}]
Let $(\mu,\nu)\in\mathcal M_2$, $\phi_0$ be the minimizer in
Proposition~\ref{prop:pair-minimizer}, and
$x_0\in\operatorname{int}(\operatorname{dom}\phi_0^*)$. Let
$$
 \phi=\phi_0+\log\bigg(\frac{|\mu|}{\Is(e^{-\phi_0^*})}\bigg)
 -\langle x_0,\cdot\rangle
 \ \ \mathrm{and}\ \
 f=e^{-\phi^*}.
$$
By \eqref{eq:pair-affine-invariance}, $\phi$ is also a minimizer.
Moreover, it follows from \eqref{scal} that $f\in\LC$ and
$\Is(f)=|\mu|$. Note that $o\in\operatorname{int}K_f$, and hence
$\rho B_2^n\subset\operatorname{int}K_f$ for some $\rho>0$. By
\eqref{eq:prelim-fenchel}, one gets
\begin{equation}\label{eq:pair-dual-linear-growth}
 \phi(z)\ge\sup_{x\in\rho B_2^n}\big\{\langle x,z\rangle-\phi^*(x)\big\}
 \ge\rho|z|-C\ \ \text{for all }z\in\Rn,
\end{equation}
where $C=\sup_{\rho B_2^n}\phi^*<\infty$.

Let $\eta$ be either a bounded continuous function on $\Rn$ or
$\eta=h_L$ for a convex body $L$, and
\begin{align}\label{def-A-eta-1}
  A_\eta=\left\{
 \begin{array}{l}
  \displaystyle\int_{\Rn}\eta(z)\,d\mu(z)
  \ \ \ \text{if }\eta\text{ is bounded and continuous},\\[4mm]
  \displaystyle\int_{\Rn}h_L(z)\,d\mu(z)+\int_{\sphere}h_L(u)\,d\nu(u)
  \ \ \ \text{if }\eta=h_L.  \end{array} \right.
\end{align}   Let $\phi_t=(\phi+t\eta)^{**}$ and $
 f_t=e^{-\phi_t^*}=e^{-(\phi+t\eta)^*}.$ We claim that, for all sufficiently small $|t|$, the
function $\phi_t$ is admissible and
\begin{equation}\label{eq:pair-perturbed-L}
 \mathcal L_{\mu,\nu}(\phi_t)
 \le\mathcal L_{\mu,\nu}(\phi)+tA_\eta.
\end{equation}
Assume first that $\eta$ is bounded and continuous, and let $C_1>0$
be such that $|\eta|\le C_1$ on $\Rn$. It follows from
\eqref{eq:bounded-dual-sandwich} that  $f_t\in\LC$ and
$\operatorname{dom}\phi_t^*=\operatorname{dom}\phi^*$. Due to \eqref{eq:horizon-support-domain}, one gets
$$ \phi-C_1|t|\le\phi_t\le\phi+t\eta
 \ \ \mathrm{and}\ \  \phi_t^\infty=\phi^\infty.$$ This, together with
\eqref{eq:pair-linear-functional}, implies \eqref{eq:pair-perturbed-L}. Assume now that $\eta=h_L$ and $L\subset RB_2^n$, and hence
$|h_L(z)|\le R|z|$ for all $z\in\Rn$. By
\eqref{eq:pair-dual-linear-growth}, one has
$$
 \phi(z)+th_L(z)\ge\rho|z|-C-|t|R|z|=\big(\rho-|t|R\big)|z|-C
 \ \ \text{for all }z\in\Rn.
$$
Let $|t|<\frac{\rho}{R}$. Then the function $(\rho-|t|R)|\cdot|-C$ is
convex and continuous, and hence
$$ \big(\rho-|t|R\big)|z|-C\le\phi_t(z)=\big(\phi+th_L\big)^{**}(z)\le\phi(z)+th_L(z)
 \ \ \text{for all }z\in\Rn.$$  In particular, $\phi_t$ is proper if $|t|<\frac{\rho}{R}$. Moreover,
$f_t\in\LC$ for all sufficiently small $|t|$ due to
Lemma~\ref{lem:convexbodies}. If $t\ge0$, then $\phi+th_L\in\mathcal C(\Rn)$, and hence
$\phi_t=\phi+th_L$. By \eqref{eq:horizon-function} and the homogeneity
of $h_L$, one has $\phi_t^\infty=\phi^\infty+th_L$ on $\sphere$. It
follows from \eqref{eq:pair-linear-functional} that
$$
 \mathcal L_{\mu,\nu}(\phi_t)
 =\int_{\Rn}\big(\phi(z)+th_L(z)\big)\,d\mu(z)
 +\int_{\sphere}\big(\phi^\infty(u)+th_L(u)\big)\,d\nu(u)
 =\mathcal L_{\mu,\nu}(\phi)+tA_\eta.
$$ If $t=-\tau<0$, then
$\phi_{-\tau}^*(x)=\sup_{y\in L}\phi^*(x+\tau y)$ due to
\eqref{varphi-h-L---1} with $\varphi=\phi^*$. Hence, $$x+\tau L\subset\operatorname{dom}\phi^* \ \ \mathrm{for\ all\ } x\in\operatorname{dom}\phi_{-\tau}^*.$$ That is, $\overline{\operatorname{dom}\phi_{-\tau}^*}+\tau L\subset K_f$. By
\eqref{eq:horizon-support-domain}, one has
$\phi_{-\tau}^\infty+\tau h_L\le\phi^\infty$ on $\sphere$. Together with $\phi_{-\tau}=(\phi-\tau h_L)^{**}\le\phi-\tau h_L$, one  gets
$$ \mathcal L_{\mu,\nu}(\phi_{-\tau})
 \le\int_{\Rn}\big(\phi(z)-\tau h_L(z)\big)\,d\mu(z)
 +\int_{\sphere}\big(\phi^\infty(u)-\tau h_L(u)\big)\,d\nu(u)
 =\mathcal L_{\mu,\nu}(\phi)-\tau A_\eta.$$
In both cases, \eqref{eq:pair-perturbed-L} holds. In particular,
$\mathcal L_{\mu,\nu}(\phi_t)<\infty$, and hence $\phi_t$ is
admissible. As $\phi$ is a minimizer and $\phi_t$ is admissible, it follows from
\eqref{eq:pair-scale-invariant-functional} and
\eqref{eq:pair-perturbed-L} that, for all sufficiently small $|t|$,
\begin{equation}\label{eq:pair-test-minimality}
 0\le\mathcal G_{\mu,\nu}(\phi_t)-\mathcal G_{\mu,\nu}(\phi)
 \le tA_\eta-|\mu|\log \bigg(\frac{\Is(f_t)}{\Is(f)}\bigg).
\end{equation}

We now prove $\mathcal F_s(f,\cdot)=\mu$. To this end, let $\eta$ be
bounded and continuous. By \eqref{def-A-eta-1}, \eqref{eq:pair-test-minimality} and
$\Is(f)=|\mu|$, one has, for all sufficiently small $t>0$,
$$ \Is(f_t)\le|\mu|
 \exp\bigg(\frac{t}{|\mu|}\int_{\Rn}\eta(z)\,d\mu(z)\bigg).$$
Together with \eqref{eq:bounded-test-lower-bound}, one gets
\begin{align*}
    \int_{\Rn}\eta(z)\,d\mathcal F_s(f,z)
 &\le\liminf_{t\to0^+}\frac{\Is(f_t)-\Is(f)}t\\
& \le\lim_{t\to0^+}\frac{|\mu|}{t}
 \bigg[\exp\bigg(\frac{t}{|\mu|}\int_{\Rn}\eta(z)\,d\mu(z)\bigg)-1\bigg]\\&
 =\int_{\Rn}\eta(z)\,d\mu(z).
\end{align*} As $\eta$ is an arbitrary bounded continuous function, the above
inequality also holds for $-\eta$, i.e.,
$$-\int_{\Rn}\eta\,d\mathcal F_s(f,\cdot)\le-\int_{\Rn}\eta\,d\mu.$$
Hence,
$\int_{\Rn}\eta\,d\mathcal F_s(f,\cdot)=\int_{\Rn}\eta\,d\mu$ for
every bounded continuous function $\eta$, i.e.,
\begin{equation}\label{eq:pair-general-interior-identification}
 \mathcal F_s(f,\cdot)=\mu.
\end{equation}

Finally, we prove $\mathcal B_s(f,\cdot)=\nu$. To this end, let
$\eta=h_L$. By Lemma~\ref{lem:convexbodies}, the right-hand side of
\eqref{eq:pair-test-minimality} is differentiable at $t=0$, is nonnegative for all sufficiently small $|t|$, and vanishes at
$t=0$. Hence, it attains a local minimum at $t=0$, and its derivative
at $t=0$ is zero. Together with $\Is(f)=|\mu|$ and
\eqref{eq:wulff-two-sided}, one gets
$$
 \int_{\Rn}h_L(z)\,d\mu(z)+\int_{\sphere}h_L(u)\,d\nu(u)
 =\frac{d}{dt}\Is(f_t)\Big|_{t=0}
 =\int_{\Rn}h_L(z)\,d\mathcal F_s(f,z)
  +\int_{\sphere}h_L(u)\,d\mathcal B_s(f,u).
$$
Note that $\int_{\Rn}h_L\,d\mu$ is finite due to \eqref{centered}. It
follows from \eqref{eq:pair-general-interior-identification} that, for
every convex body $L$,
\begin{equation}\label{nu}
 \int_{\sphere}h_L(u)\,d\nu(u)
 =\int_{\sphere}h_L(u)\,d\mathcal B_s(f,u).
\end{equation}
If $n=1$, then $\sphere$ has only two points, and
$\mathcal B_s(f,\cdot)=\nu$ follows directly from \eqref{nu}. Assume
that $n\ge2$, and let $\vartheta:\sphere\to\R$ be a twice continuously
differentiable function. Note that, for sufficiently large $c>0$, the
function $\vartheta+c$ is the support function of a convex body $L_c$
(see e.g., \cite[Lemma~1.7.8]{Schneider}). Applying \eqref{nu} to
$L_c$ and $cB_2^n$, one gets
\begin{align*}
 \int_{\sphere}\vartheta\,d\nu
 &=\int_{\sphere}h_{L_c}\,d\nu-\int_{\sphere}h_{cB_2^n}\,d\nu\\
 &=\int_{\sphere}h_{L_c}\,d\mathcal B_s(f,\cdot)
 -\int_{\sphere}h_{cB_2^n}\,d\mathcal B_s(f,\cdot)
 =\int_{\sphere}\vartheta\,d\mathcal B_s(f,\cdot).
\end{align*}
As such functions are dense in $C(\sphere)$, the above formula holds
for all $\vartheta\in C(\sphere)$, and hence
$\mathcal B_s(f,\cdot)=\nu$. This completes the proof. \end{proof}

We now consider the case $\nu=0$. Let $\mathcal M_1$ be the class of
nonzero finite Borel measures $\mu$ on $\Rn$ such that
$$
 \int_{\Rn}|z|\,d\mu(z)<\infty,\ \
 \int_{\Rn}z\,d\mu(z)=o,
 \ \ \mathrm{and}\ \
 \int_{\Rn}|\langle z,v\rangle|\,d\mu(z)>0
 \ \ \text{for all }v\in\sphere.
$$
Note that the last condition is equivalent to the fact that $\mu$ is
not concentrated on $v^\perp$ for any $v\in\sphere$. It follows from
\eqref{centered} and \eqref{eq:pair-nondegeneracy} that
$\mu\in\mathcal M_1$ if and only if $(\mu,0)\in\mathcal M_2$. Hence,
the following result is a direct consequence of
Theorem~\ref{thm:weak-two-measure-existence} with $\nu=0$.

\begin{corollary}\label{cor:zero-boundary-minimizer}
Let $\mu$ be a nonzero finite Borel measure on $\Rn$. Then there
exists $f\in\LC$ such that
\begin{equation}\label{eq:weak-one-measure-solution}
 \mathcal F_s(f,\cdot)=\mu
 \ \ \mathrm{and}\ \
 \mathcal B_s(f,\cdot)=0
\end{equation}
if and only if $\mu\in\mathcal M_1$. Moreover, every such $f$ satisfies
$\Is(f)=|\mu|$.
\end{corollary}

Corollary~\ref{cor:zero-boundary-minimizer} solves
Problem~\ref{prob:nonlocal-minkowski-2} with $\nu=0$, and the
conditions in $\mathcal M_1$ are due to the requirement
$\mathcal B_s(f,\cdot)=0$. If the measure $\nu$ is dropped, we are led
to the following Minkowski problem for the single measure
$\mathcal F_s(f,\cdot)$.

\begin{problem}\label{prob:nonlocal-minkowski-1}
Let $\mu$ be a nonzero finite Borel measure on $\Rn$. Find necessary
and sufficient conditions on $\mu$ for the existence of $f\in\LC$
satisfying
\[
 \mathcal F_s(f,\cdot)=\mu.
\]
\end{problem}

The following result solves Problem~\ref{prob:nonlocal-minkowski-1}.

\begin{corollary}\label{cor:single-measure-existence}
Let $\mu$ be a nonzero finite Borel measure on $\Rn$. Then there
exists $f\in\LC$ such that $\mathcal F_s(f,\cdot)=\mu$ if and only if
$\int_{\Rn}|z|\,d\mu(z)<\infty$. Moreover, every such $f$ satisfies
$\Is(f)=|\mu|$.
\end{corollary}

\begin{proof}
The necessity follows from the first formula in
\eqref{eq:pair-necessary-moment}, and $\Is(f)=|\mu|$ follows from
\eqref{eq:measure-total-mass}. For the sufficiency, let
$b=-\int_{\Rn}z\,d\mu(z)$. Let $\nu$ be the finite Borel measure on
$\sphere$ given by
$$
 \int_{\sphere}\vartheta(u)\,d\nu(u)
 =\int_{\sphere}\vartheta(u)\,du+|b|\,\vartheta\bigg(\frac{b}{|b|}\bigg)
 \ \ \text{for all }\vartheta\in C(\sphere),
$$
where the last term is understood as $0$ if $b=o$ and $du$ denotes the spherical measure on $\sphere$. By the symmetry of
$\sphere$, one has $\int_{\sphere}u\,du=o$, and hence
\begin{align*}
 &\int_{\Rn}z\,d\mu(z)+\int_{\sphere}u\,d\nu(u)=-b+b=o,\\
  &\int_{\sphere}|\langle u,v\rangle|\,d\nu(u)
 \ge\int_{\sphere}|\langle u,v\rangle|\,du=2\omega_{n-1}>0
 \ \ \text{for all }v\in\sphere,
\end{align*}
where the last equality is Cauchy's projection formula for $B_2^n$
(see e.g., \cite[(5.80)]{Schneider}).
Therefore, $(\mu,\nu)\in\mathcal M_2$, and the desired result follows
from Theorem~\ref{thm:weak-two-measure-existence}.
\end{proof}

\begin{remark}\label{rem:even-uniqueness}
If $\mu$ and $\nu$ are even, then there exists an even function
$f\in\LC$ satisfying \eqref{eq:weak-two-measure-solution}. Indeed, the
proof of Theorem~\ref{thm:weak-two-measure-existence} can be repeated
for even admissible functions $\phi$, even bounded continuous functions
$\eta$ and origin-symmetric convex bodies $L$, as both
$\mathcal F_s(f,\cdot)$ and $\mathcal B_s(f,\cdot)$ are even if $f$ is
even (see Proposition~\ref{prop:mass-centroid}). On the other hand, we
do not know whether the solution in
Theorem~\ref{thm:weak-two-measure-existence} is unique up to
translations, as it is not clear whether the functional
$\mathcal G_{\mu,\nu}$ is convex. This is left for future
investigation.
\end{remark}

It follows from Corollary~\ref{cor:zero-boundary-minimizer} that
$\mathcal F_s(f,\cdot)\in\mathcal M_1$ if $\mathcal B_s(f,\cdot)=0$.
The following example shows that $\mathcal F_s(f,\cdot)$ may not belong
to $\mathcal M_1$ if $\mathcal B_s(f,\cdot)\neq0$. Let
$f=\mathbf1_{B_2^n}$, i.e., $\varphi=\chi_{B_2^n}$. Then
$$
 K_f=P_f=B_2^n,\ \ r_f=0
 \ \ \mathrm{and}\ \
 \{f\ge\tau\}=B_2^n\ \ \text{for all }\tau\in(0,1].
$$
As $\operatorname{int}(K_f)\setminus P_f=\emptyset$, it follows from
\eqref{eq:positive-measure-level-form} that, for every Borel function
$h:\Rn\to[0,\infty)$,
$$
 \int_{\Rn}h(z)\,d\mathcal F_s(\mathbf1_{B_2^n},z)
 =2h(o)e^{-r_f}\Is(P_f)=2\Is(B_2^n)\,h(o),
 \ \ \text{i.e.,}\ \
 \mathcal F_s(\mathbf1_{B_2^n},\cdot)=2\Is(B_2^n)\,\delta_o.
$$
In particular, $\mathcal F_s(\mathbf1_{B_2^n},\cdot)$ is concentrated
on $v^\perp$ for all $v\in\sphere$, and hence
$\mathcal F_s(\mathbf1_{B_2^n},\cdot)\notin\mathcal M_1$. On the other
hand, $H_s(B_2^n,\cdot)$ is constant on $\sphere$ due to the rotation
invariance of $B_2^n$. By \eqref{eq:nonsmooth-minkowski-identity} with
$K=B_2^n$ and $z_0=o$, one has
$$
 (n-s)\Is(B_2^n)
 =\int_{\sphere}H_s(B_2^n,x)\,d\mathcal H^{n-1}(x)
 =n\omega_nH_s(B_2^n,x)
 \ \ \text{for all }x\in\sphere.
$$
Together with \eqref{eq:level-boundary-density} and $f=1$ on
$\sphere$, one gets
$$
 b_s(\mathbf1_{B_2^n},x)
 =2\int_0^{1}H_s(B_2^n,x)\,d\tau
 =\frac{2(n-s)\Is(B_2^n)}{n\omega_n}
 \ \ \text{for all }x\in\sphere.
$$
Recall that $\partial K_f=\sphere$ and $\nu_{B_2^n}(x)=x$ for
$x\in\sphere$. It follows from \eqref{eq:level-boundary-measure} that,
for every Borel set $\eta\subset\sphere$,
$$
 \mathcal B_s(\mathbf1_{B_2^n},\eta)
 =\int_{\eta}b_s(\mathbf1_{B_2^n},x)\,d\mathcal H^{n-1}(x)
 =\frac{2(n-s)\Is(B_2^n)}{n\omega_n}\,\mathcal H^{n-1}(\eta).
$$
That is, $\mathcal B_s(\mathbf1_{B_2^n},\cdot)$ is a multiple of the
Lebesgue measure on $\sphere$, and
$$
 \mathcal B_s(\mathbf1_{B_2^n},\sphere)=2(n-s)\Is(B_2^n)>0.
$$
In this case, \eqref{eq:pair-necessary-direction} holds only due to
$\mathcal B_s(\mathbf1_{B_2^n},\cdot)$, i.e., the conditions in
$\mathcal M_2$ cannot be replaced by conditions on $\mu$ alone.

\vskip 2mm \noindent {\bf Acknowledgement.} The research of NF was
supported by NSFC (No. 12671063). The research of DY was supported by
an NSERC grant, Canada. The research of ZZ was supported by NSFC
(No. 12301071) and the Science and Technology Research Program of
Chongqing Municipal Education Commission (No. KJQN202201339).

\vskip 2mm \noindent {\bf Declaration on the use of AI.} The authors developed the main ideas and obtained the main results. In preparing the manuscript, they used ChatGPT and Claude to help check the proofs, simplify some arguments, and polish the language. The authors have carefully reviewed and verified the entire manuscript and take full responsibility for its content.

\vskip 2mm
\noindent Niufa Fang,   \href{mailto:fangniufa@hnu.edu.cn}{fangniufa@hnu.edu.cn}\\
School of Mathematics, Hunan University,
Changsha, Hunan 410082, China
\vskip 2mm 
\noindent Deping Ye,  \href{mailto:deping.ye@mun.ca}{deping.ye@mun.ca} \\
Department of Mathematics and Statistics,
Memorial University of Newfoundland,
St. John's, Newfoundland and Labrador A1C 5S7, Canada
\vskip 2mm 
\noindent Zengle Zhang, \href{mailto:zhangzengle128@163.com}{zhangzengle128@163.com}\\
Chongqing Key Laboratory of Group and Graph Theories and Applications,
Chongqing University of Arts and Sciences,
Chongqing 402160, China


\vskip 0.2 cm
\begin{thebibliography}{99}

\bibitem{BCAffine} F. M. Ba\^eta and X. Cai, \emph{Affine chord
Sobolev inequalities and radial mean bodies for functions},
arXiv:2511.12866, 2025.

\bibitem{BCChord} F. M. Ba\^eta and X. Cai, \emph{Chord Sobolev
inequalities}, arXiv:2602.15160, 2026.

\bibitem{BHL} K. J. B\"or\"oczky, J. Hu and J. Liu,
\emph{Centro-sectional measures for log-concave functions},
arXiv:2609.18553, 2026.

\bibitem{BBM} J. Bourgain, H. Brezis and P. Mironescu, \emph{Another
look at Sobolev spaces}, in: Optimal Control and Partial Differential
Equations, IOS Press, Amsterdam, 2001, pp. 439--455.

\bibitem{CCC} X. Cabr\'e, M. Cozzi and G. Csat\'o, \emph{A fractional
Michael-Simon Sobolev inequality on convex hypersurfaces}, Ann. Inst.
H. Poincar\'e Anal. Non Lin\'eaire \textbf{40} (2023), 185--214.

\bibitem{CFSW18} X. Cabr\'e, M. M. Fall, J. Sol\`a-Morales and
T. Weth, \emph{Curves and surfaces with constant nonlocal mean
curvature: meeting Alexandrov and Delaunay}, J. Reine Angew. Math.
\textbf{745} (2018), 253--280.

\bibitem{CR10} L. Caffarelli, J.-M. Roquejoffre and O. Savin,
\emph{Nonlocal minimal surfaces}, Comm. Pure Appl. Math. \textbf{63}
(2010), 1111--1144.

\bibitem{CV11} L. Caffarelli and E. Valdinoci, \emph{Uniform estimates
and limiting arguments for nonlocal minimal surfaces}, Calc. Var.
Partial Differential Equations \textbf{41} (2011), 203--240.

\bibitem{CKW} U. Caglar, A. V. Kolesnikov and E. M. Werner,
\emph{Pinsker inequalities and related Monge-Amp\`ere equations for
log-concave functions}, Indiana Univ. Math. J. \textbf{71} (2022), no. 6, 2309--2333.

\bibitem{Cai} X. Cai, \emph{Anisotropic fractional area measures},
arXiv:2510.05279, 2025.

\bibitem{CLL} S. Chen, Q.-R. Li and Y. Li, \emph{The $L_p$ chord
Minkowski problem for super-critical exponent}, Adv. Math.
\textbf{502} (2026), Paper No. 111134.

\bibitem{CFMN18} G. Ciraolo, A. Figalli, F. Maggi and M. Novaga,
\emph{Rigidity and sharp stability estimates for hypersurfaces with
constant and almost-constant nonlocal mean curvature}, J. Reine Angew.
Math. \textbf{741} (2018), 275--294.

\bibitem{CF13} A. Colesanti and I. Fragal\`a, \emph{The first
variation of the total mass of log-concave functions and related
inequalities}, Adv. Math. \textbf{244} (2013), 708--749.

\bibitem{CK15} D. Cordero-Erausquin and B. Klartag, \emph{Moment
measures}, J. Funct. Anal. \textbf{268} (2015), 3834--3866.

\bibitem{Davila} J. D\'avila, \emph{On an open question about
functions of bounded variation}, Calc. Var. Partial Differential
Equations \textbf{15} (2002), 519--527.

\bibitem{DPV12} E. Di Nezza, G. Palatucci and E. Valdinoci,
\emph{Hitchhiker's guide to the fractional Sobolev spaces}, Bull. Sci.
Math. \textbf{136} (2012), 521--573.

\bibitem{FalahRotem} T. Falah and L. Rotem, \emph{On the functional
Minkowski problem}, Calc. Var. Partial Differential Equations
\textbf{65} (2026), Paper No. 77, 32 pp.

\bibitem{Fang24} N. Fang, \emph{The discrete $L_p$ Minkowski problem
for log-concave functions}, J. Geom. Anal. \textbf{34} (2024), no. 9, Paper No. 292, 20 pp.

\bibitem{FXY22} N. Fang, S. Xing and D. Ye, \emph{Geometry of
log-concave functions: the $L_p$ Asplund sum and the $L_{p}$
Minkowski problem}, Calc. Var. Partial Differential Equations
\textbf{61} (2022), Paper No. 45, 37 pp.

\bibitem{FYZ} N. Fang, D. Ye and Z. Zhang, \emph{The Riesz
$\alpha$-energy of log-concave functions and related Minkowski
problem}, arXiv:2408.16141, 2024.

\bibitem{FYZZ} N. Fang, D. Ye, Z. Zhang and Y. Zhao, \emph{Dual
Orlicz curvature measures for log-concave functions and their
Minkowski problems}, Calc. Var. Partial Differential Equations
\textbf{64} (2025), Paper No. 44, 31 pp.

\bibitem{FZ21} N. Fang and J. Zhou, \emph{Dual curvature measures on
convex functions and associated Minkowski problems}, arXiv:2105.01250,
2021.

\bibitem{FFMMM15} A. Figalli, N. Fusco, F. Maggi, V. Millot and
M. Morini, \emph{Isoperimetry and stability properties of balls with
respect to nonlocal energies}, Comm. Math. Phys. \textbf{336} (2015),
441--507.

\bibitem{FS08} R. L. Frank and R. Seiringer, \emph{Non-linear ground
state representations and sharp Hardy inequalities}, J. Funct. Anal.
\textbf{255} (2008), 3407--3430.

\bibitem{FMM11} N. Fusco, V. Millot and M. Morini, \emph{A
quantitative isoperimetric inequality for fractional perimeters},
J. Funct. Anal. \textbf{261} (2011), 697--715.

\bibitem{GR25} A. Goswami and B. V. Rao, \emph{Measure Theory for
Analysis and Probability}, Springer, Singapore, 2025.

\bibitem{GXZ} L. Guo, D. Xi and Y. Zhao, \emph{The $L_p$ chord
Minkowski problem in a critical interval}, Math. Ann. \textbf{389}
(2024), 3123--3162.

\bibitem{HL24} J. Haddad and M. Ludwig, \emph{Affine fractional
$L^p$ Sobolev inequalities}, Math. Ann. \textbf{388} (2024),
1091--1115.

\bibitem{HL25} J. Haddad and M. Ludwig, \emph{Affine fractional
Sobolev and isoperimetric inequalities}, J. Differential Geom.
\textbf{129} (2025), 695--724.

\bibitem{HL25+} J. Haddad and M. Ludwig, \emph{Affine
Hardy-Littlewood-Sobolev inequalities}, J. Eur. Math. Soc.
(2025), published online first.

\bibitem{HHL} J. Hu, Y. Huang and J. Lu, \emph{Smooth solutions to
the chord log-Minkowski problem}, arXiv:2304.14220v7, 2026.

\bibitem{HHLW} J. Hu, Y. Huang, J. Lu and S. Wang, \emph{The chord
Gauss curvature flow and its $L_p$ chord Minkowski problem}, Acta
Math. Sci. Ser. B (Engl. Ed.) \textbf{45} (2025), 161--179.

\bibitem{HLXZ} Y. Huang, J. Liu, D. Xi and Y. Zhao, \emph{Dual
curvature measures for log-concave functions}, J. Differential Geom.
\textbf{128} (2024), 815--860.

\bibitem{HQ} Y. Huang and L. Qin, \emph{The Gaussian chord Minkowski
problem}, Discrete Contin. Dyn. Syst. Ser. S \textbf{17} (2024),
930--944.

\bibitem{HWXY26} Y. Huang, S. Wang, K. Xin and X. Yi,
\emph{Variational characterization of hypersurfaces with prescribed
nonlocal mean curvature}, Adv. Math. \textbf{499} (2026), Paper No.
111052.

\bibitem{HS21} H. N. Huynh and F. Santambrogio, \emph{$q$-moment
measures and applications: a new approach via optimal transport},
J. Convex Anal. \textbf{28} (2021), 1033--1052.

\bibitem{Klartag14} B. Klartag, \emph{Logarithmically-concave moment
measures I}, in: Geometric Aspects of Functional Analysis, Lecture
Notes in Mathematics 2116, Springer, Cham, 2014, pp. 231--260.

\bibitem{Kol20} A. V. Kolesnikov, \emph{Mass transportation
functionals on the sphere with applications to the logarithmic
Minkowski problem}, Mosc. Math. J. \textbf{20} (2020), 67--91.

\bibitem{KK17} A. V. Kolesnikov and E. D. Kosov, \emph{Moment measures
and stability for Gaussian inequalities}, Theory Stoch. Process.
\textbf{22} (2017), no. 2, 47--61.

\bibitem{Leo} G. Leoni, \emph{A First Course in Fractional Sobolev
Spaces}, Graduate Studies in Mathematics 229, American Mathematical
Society, Providence, RI, 2023.

 \bibitem{YLi24-1} Y. Li, \emph{The $L_p$ chord Minkowski problem for
negative $p$}, J. Geom. Anal. \textbf{34} (2024), Paper No. 82,
23 pp.

\bibitem{YLi24-2} Y. Li, \emph{Nonuniqueness of solutions to the
$L_p$ chord Minkowski problem}, Calc. Var. Partial Differential
Equations \textbf{63} (2024), Paper No. 83, 22 pp.

\bibitem{LiMussnig} B. Li and F. Mussnig, \emph{Metrics and
isometries for convex functions}, Int. Math. Res. Not. IMRN
\textbf{2022}, no. 18, 14496--14563.

\bibitem{LNY} X. Li, N. Nguyen and D. Ye, \emph{A Minkowski problem
for $\alpha$-concave functions via optimal transport},
arXiv:2506.14735, 2025.

\bibitem{LWZ} H. Li, Y. Wan and Y. Zhang, \emph{Brunn-Minkowski
inequalities for chord integrals}, arXiv:2611.34385, 2026.

\bibitem{LY} X. Li and D. Ye, \emph{The Gaussian Minkowski problem
for epigraphs of convex functions}, Int. Math. Res. Not. IMRN
\textbf{2026}, no. 8, Paper No. rnag075.

\bibitem{LLS} Y. Liu, X. Lu and Q. Sun, \emph{Brunn-Minkowski
inequalities for chord integrals and fractional perimeters},
arXiv:2611.36482, 2026.

\bibitem{LudwigPerimeter} M. Ludwig, \emph{Anisotropic fractional
perimeters}, J. Differential Geom. \textbf{96} (2014), 77--93.

\bibitem{LudwigSobolev} M. Ludwig, \emph{Anisotropic fractional
Sobolev norms}, Adv. Math. \textbf{252} (2014), 150--157.

\bibitem{LXYZ} E. Lutwak, D. Xi, D. Yang and G. Zhang, \emph{Chord
measures in integral geometry and their Minkowski problems}, Comm.
Pure Appl. Math. \textbf{77} (2024), 3277--3330.

\bibitem{MS02} V. Maz'ya and T. Shaposhnikova, \emph{On the Bourgain,
Brezis, and Mironescu theorem concerning limiting embeddings of
fractional Sobolev spaces}, J. Funct. Anal. \textbf{195} (2002),
230--238.

\bibitem{Min1897} H. Minkowski, \emph{Allgemeine Lehrs\"atze \"uber
die convexen Polyeder}, Nachr. Ges. Wiss. G\"ottingen (1897), 198--219.

\bibitem{Min1903} H. Minkowski, \emph{Volumen und Oberfl\"ache},
Math. Ann. \textbf{57} (1903), 447--495.

\bibitem{Qin} L. Qin, \emph{Nonlocal energies of convex bodies and
their log-Minkowski problems}, Adv. Math. \textbf{427} (2023), Paper
No. 109132, 19 pp.

\bibitem{Roc70} R. T. Rockafellar, \emph{Convex Analysis}, Princeton
University Press, Princeton, NJ, 1970.

\bibitem{RockafellarWets} R. T. Rockafellar and R. J.-B. Wets,
\emph{Variational Analysis}, Grundlehren der mathematischen
Wissenschaften 317, Springer, Berlin, 1998.

\bibitem{Rotem} L. Rotem, \emph{Surface area measures of log-concave
functions}, J. Anal. Math. \textbf{147} (2022), 373--400.

\bibitem{Rot21} L. Rotem, \emph{A Riesz representation theorem for  functionals  on
log-concave functions}, J. Funct. Anal. {\bf 282} (2022), no. 8, Paper No. 109396, 27 pp.

\bibitem{Rot22} L. Rotem, \emph{The anisotropic total variation and
surface area measures}, in: Geometric Aspects of Functional Analysis,
Lecture Notes in Mathematics 2327, Springer, Cham, 2023, pp. 297--312.

\bibitem{San16} F. Santambrogio, \emph{Dealing with moment measures
via entropy and optimal transport}, J. Funct. Anal. \textbf{271}
(2016), 418--436.

\bibitem{Sch47} H. Scheff\'e, \emph{A useful convergence theorem for
probability distributions}, Ann. Math. Statist. \textbf{18} (1947),
434--438.

\bibitem{Schneider} R. Schneider, \emph{Convex Bodies: The
Brunn-Minkowski Theory}, 2nd ed., Cambridge University Press,
Cambridge, 2014.

\bibitem{SZ} X. Sun and A. Zhu, \emph{A note on the first variation of
the total mass}, arXiv:2607.07094, 2026.

\bibitem{Ulivelli} J. Ulivelli, \emph{First variation of functional
Wulff shapes}, Adv. Math. \textbf{480} (2025), Paper No. 110529,
36 pp.

\bibitem{Vis90} A. Visintin, \emph{Nonconvex functionals related to
multiphase systems}, SIAM J. Math. Anal. \textbf{21} (1990),
1281--1304.

\bibitem{XYZZ} D. Xi, D. Yang, G. Zhang and Y. Zhao, \emph{The $L_p$
chord Minkowski problem}, Adv. Nonlinear Stud. \textbf{23} (2023),
no. 1, Paper No. 20220041, 22 pp.

\bibitem{Zhang26} L. Zhang, \emph{On the nonlocal $r$-perimeter
Minkowski problem}, J. Geom. Anal. \textbf{36} (2026), no. 8, Paper No. 262, 23 pp.

\end{thebibliography}
\end{document}